\documentclass[10pt]{article}

\input{src/project-preamble}

\usepackage[display-counters=section]{declare-style-notes}
\usepackage{declare-maths}
\usepackage{declare-text}
\usepackage{declare-tables-figures}
\usepackage[numbering-within=section]{declare-theorems-notes}
\usepackage{declare-bibliography}

\hypersetup{
	pdfauthor = {Nikita Nikolaev},
	pdftitle = {Geometric Convolution},
	pdfsubject = {},
	pdfkeywords = {geometric convolution product, holomorphic Lie groupoids, fibrewise first homology, Riemann surfaces, convolution central charge, period integrals, analytic continuation, convolution of singularities, endless Riemann surfaces, resurgence},
}

\newcommand{\MSCSubjectCode}[1]{\href{https://zbmath.org/classification/?q=cc\%3A#1}{#1}}
\usepackage{tocloft}

\newcommand{\circast}{\mathbin{\mathring{\ast}}}
\usepackage{quiver}

\usetikzlibrary{arrows.meta, decorations.markings}
\definecolor{gcgreen}{RGB}{0, 88, 55}
\definecolor{gcred}{RGB}{175, 32, 45}

\tikzset{
  gc contour/.style={
    color=gcgreen, line width=0.85pt,
    postaction={decorate},
    decoration={
      markings,
      mark=at position 0.53 with
        {\arrow[gcgreen]{Stealth[length=4.3pt, width=3.5pt]}}
    }
  },
  gc puncture/.style={draw=gcred, fill=white, line width=0.85pt},
  gc component/.style={draw=black!35, fill=black!3, thin}
}

\counterwithout{figure}{section}

\title{\Large\bfseries Geometric Convolution Product}
\author{Nikita Nikolaev}
\affil{School of Mathematics, University of Edinburgh, United Kingdom}
\date{4 December 2026}

\begin{document}

\maketitle

\begin{abstract}
\noindent
We give a geometric construction of the convolution product for Riemann surfaces and holomorphic functions, providing a global and invariant formulation and generalisation of the ordinary convolution product.
A pair of Riemann surfaces $\X_1, \X_2$ over the complex plane determines a natural three-dimensional holomorphic Lie groupoid, called their \textit{convolution groupoid} $\G$.
Choosing origins on the two surfaces singles out their \textit{convolution curve} $\X_1 \ast \X_2$ inside $\G$.
A pair of holomorphic functions $f, g$ on $\X_1, \X_2$ determines a holomorphic groupoid cocycle $Z_{f,g}$ on $\G$ called the \textit{convolution central charge}, and the ordinary convolution product formula for $f \ast g$ is recovered simply by restricting the central charge $Z_{f,g}$ to a neighbourhood of a distinguished point on the convolution curve $\X_1 \ast \X_2$.

This construction is functorial and symmetric but, surprisingly, not associative.
Indeed, the convolution of any Riemann surface $\X$ with the complex plane is the universal abelian cover: $\CC \ast \X \cong \tilde{\X}^\rm{ab}$.
Furthermore, the convolution curve satisfies an analytic universal property: the distinguished connected component $(\X_1 \ast \X_2)^o \subset \X_1 \ast \X_2$ is the maximal Riemann surface of simultaneous analytic continuation of the convolution products of germs of all global holomorphic functions on $\X_1, \X_2$.
As a consequence, we prove that convolution defines a commutative associative product $\ast : \cal{O} (\X) \times \cal{O} (\X) \to \cal{O} (\X)$ if and only if the canonical projection $(\X \ast \X)^o \to \X$ is an isomorphism, in which case $\X$ is necessarily simply connected.
We also describe the convolution of singularities $\Gamma_1 \ast \Gamma_2$ for multivalued functions with prescribed singularities $\Gamma_i \subset \X_i$ as the bifurcation locus of a canonical map to the fibre product $\X_1 \times_\CC \X_2$.
Finally, we prove that the classes of endless and uniformly endless Riemann surfaces are both closed under convolution, thereby recovering and generalising classical results on endless analytic continuation in the theory of resurgence.

Underlying this construction is a general theory of fibrewise first homology groupoids, in which we prove in particular that both the fibrewise fundamental groupoid and the fibrewise first homology groupoid of a holomorphic family of complex curves with Stein total space are Hausdorff and holomorphically separable.
\end{abstract}

{\footnotesize

\textbf{2020 MSC:}
\MSCSubjectCode{58H05} (primary),	
\MSCSubjectCode{30B40},				
\MSCSubjectCode{53C12},				
\MSCSubjectCode{44A35},				
\MSCSubjectCode{30F25}				
}

\clearpage
\tableofcontents

\clearpage
\setcounter{section}{-1}
\section{Introduction}

For a pair of holomorphic functions $f, g$ defined near the origin in the complex plane, the \dfn{convolution product} is given by the integral
\begin{eqntag}
\label{261110.120108.672}
	(f \ast g)(z) \coleq \int_0^z f(u) \, g(z - u) \d{u}
\fullstop
\tag{$\ast$}
\end{eqntag}
Suppose that $f$ and $g$ admit analytic continuations to some Riemann surfaces $\X_1$ and $\X_2$.
In general, to analytically continue $f \ast g$, we must deform the integration contour $[0,z]$ as $z$ varies in such a way that the paths traced out by $u$ and $z - u$ can be lifted to the Riemann surfaces $\X_1$ and $\X_2$.
The difficulty is that, in addition to the singularities inherited from $f$ and $g$, new singularities of $f \ast g$ can emerge when singularities of the integrand collide and pinch the integration contour.
Keeping track of these singularities is a surprisingly difficult problem that sits at the heart of the theory of resurgence, where control over the analytic continuation of convolution products is essential for virtually all applications.

To get a sense of the basic mechanism behind this difficulty, consider the rational function $f(z) = 1/(1-z)$.
Its self-convolution is
\begin{eqn}
	(f \ast f)(z) = \frac{2 \log (1-z)}{z-2}
\fullstop
\end{eqn}
Thus a single-valued rational function with just one simple pole at $z = 1$ gives rise under self-convolution to a multivalued function with logarithmic branching at $z = 1$ and a new pole at $z = 2$.
The emergence of the new pole can be seen directly from the integral \eqref{261110.120108.672}: the integrand has two different poles in the $u$-plane, one pole at $u = 1$ is fixed and the other pole at $u = z - 1$ is moving with $z$.
They collide when $z = 2$; see \autoref{261203.160824.675}.
The appearance of the logarithm illustrates another fundamental feature of the convolution integral: two integration contours with the same endpoints can give different values of the integral depending on how they wind around the singularities of the integrand.

\begin{figure}[htbp]
\centering
\begin{tikzpicture}[x=1.25cm, y=1cm, font=\small]
  \foreach \panel/\zvalue/\heading in
    {0/0.5/{z = 0.5}, 1/1.5/{z = 1.5}, 2/1.9/{z = 1.9}} {
    \begin{scope}[shift={({3.05*\panel}, 0)}]
      \node at (0.72, 0.90) {$\heading$};
      \draw[gray!55, thin] (-0.72, 0) -- (2.12, 0);

      \ifcase\panel
        \draw[gc contour] (0, 0) -- (0.5, 0);
      \or
        \draw[gc contour] (0, 0)
          .. controls (0.18, 0) and (0.35, -0.40) .. (0.5, -0.40)
          .. controls (0.73, -0.40) and (0.77, 0.40) .. (1, 0.40)
          .. controls (1.20, 0.40) and (1.35, 0) .. (1.5, 0);
      \or
        \draw[gc contour] (0, 0)
          .. controls (0.40, 0) and (0.78, -0.44) .. (0.89, -0.44)
          .. controls (0.95, -0.44) and (0.95, 0.44) .. (1.01, 0.44)
          .. controls (1.15, 0.44) and (1.64, 0) .. (1.9, 0);
      \fi

      \fill (0, 0) circle (1.3pt) node[below=2pt] {$0$};
      \fill (\zvalue, 0) circle (1.3pt) node[below=2pt] {$z$};
      \draw[gc puncture] ({\zvalue-1}, 0) circle (1.4pt);
      \draw[gcred, line width=0.7pt] (1, 0) ++(-1.4pt, -1.4pt) -- ++(2.8pt, 2.8pt);
      \draw[gcred, line width=0.7pt] (1, 0) ++(-1.4pt, 1.4pt) -- ++(2.8pt, -2.8pt);
    \end{scope}
  }

  \node at (3.77, -0.94)
    {\textcolor{gcred}{$\times$}\enspace fixed pole at $u = 1$\qqqquad
     \textcolor{gcred}{$\circ$}\enspace moving pole at $u = z - 1$};
\end{tikzpicture}
\caption{Continuation of the integration contour for the self-convolution of $f(z) = 1/(1-z)$.
After $z$ passes above $1$, the contour passes below the moving pole and above the fixed pole.
The poles pinch this contour as $z \to 2$.}
\label{261203.160824.675}
\end{figure}
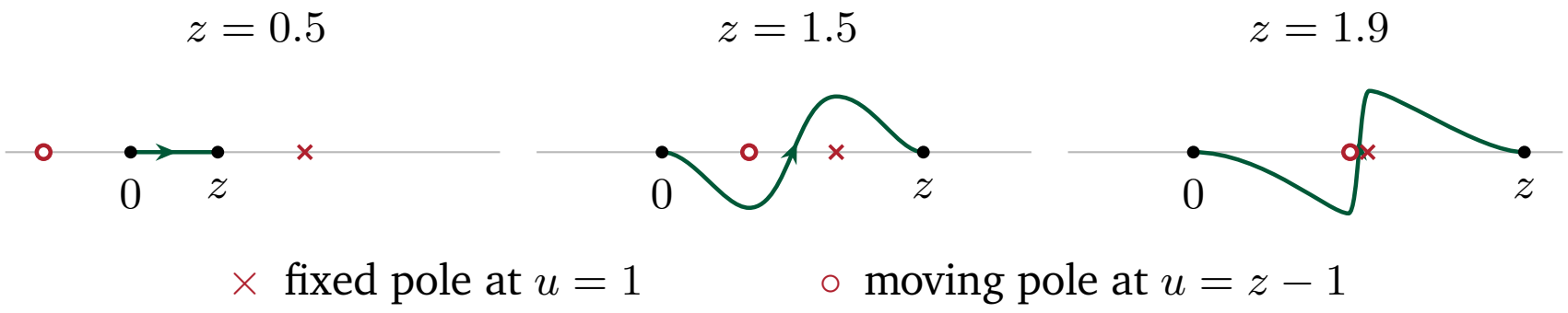

We approach the problem of analytic continuation of the convolution product from a purely geometric point of view.
Given two Riemann surfaces $\X_1, \X_2$ over $\CC$, we ask for the smallest natural Riemann surface on which the ordinary convolution products of germs of \textit{all} pairs of global holomorphic functions on $\X_1$ and $\X_2$ admit maximal simultaneous analytic continuation.
The purpose of this paper is to construct this surface directly from $\X_1$ and $\X_2$, study its geometric and topological properties, describe its singularities, and use its geometry to draw conclusions about the global structure of the convolution product.

The construction begins with a simple observation about the integral formula \eqref{261110.120108.672}.
If we write $v = z - u$, the integration contour becomes a path from $(0, z)$ to $(z, 0)$ in the complex line $u + v = z$.
As $z$ varies, we get a one-dimensional family of such complex lines, and the problem of deforming the integration contour becomes a problem of transporting contours in a family of complex curves.

More generally, on two Riemann surfaces $\X_1, \X_2$ with projections $\pi_i : \X_i \to \CC$ and distinguished origins $o_i \in \X_i$ lying over $0$, the same relation defines a curve inside $\X_1 \times \X_2$,
\begin{eqntag}
\label{261203.122457.988}
	\pi_1 (u_1) + \pi_2 (u_2) = z
\fullstop
\tag{$\ast\ast$}
\end{eqntag}
To specify the endpoints of the integration contour, choose points $x_1 \in \X_1$ and $x_2 \in \X_2$ lying over $z$.
Such pairs form the fibre product curve $\Y \coleq \X_1 \times_\CC \X_2$.
Over each pair $y = (x_1, x_2)$ we take a copy of the curve \eqref{261203.122457.988}, and this results in a one-dimensional holomorphic family $q : \M \to \Y$ of curves.
In each fibre $\M_y$, we then consider integration contours running from $(o_1, x_2)$ to $(x_1, o_2)$.
Integrating a holomorphic one-form along this contour depends only on its fixed-endpoint homology class.
As we vary $y$, all such classes form the \dfn{convolution curve} $\X_1 \ast \X_2$.
The constant contour at $(o_1, o_2)$ gives it a distinguished origin $o \in \X_1 \ast \X_2$.

To understand why the convolution product is naturally recovered on this curve, it is useful to observe that a larger and more natural geometric object comes into view if we allow the two endpoints of the integration contour to vary freely in the same fibre.
We regard the fixed-endpoint homology classes of $1$-chains in each fibre $\M_y$ with boundary $[m_2] - [m_1]$ as arrows from $m_1$ to $m_2$, with composition given by addition of chains whenever their endpoints match.
As $y$ varies, these arrows form a three-dimensional holomorphic Lie groupoid, called the \dfn{convolution groupoid}:
\begin{eqn}
	\G (\X_1, \X_2) \rightrightarrows \M
\fullstop
\end{eqn}

Integrating the relative holomorphic differential form $\omega_{f,g} \coleq f(u_1) g(u_2) \d{\pi_1 (u_1)}$ defines a holomorphic function on the convolution groupoid called the \dfn{convolution central charge}:
\begin{eqn}
	Z_{f,g} : \G (\X_1, \X_2) \too \CC
\qqtext{defined by}
	Z_{f,g}(c) \coleq \int_c \omega_{f,g}
\fullstop
\end{eqn}
This is a groupoid $1$-cocycle because integration is additive under composition of arrows.

Neither the convolution groupoid nor the central charge depends on the chosen origins $o_i \in \X_i$.
Instead, these origins determine two holomorphic sections of $q : \M \to \Y$ and thereby single out the convolution curve $\X_1 \ast \X_2 \subset \G (\X_1, \X_2)$ as the subspace of fixed-endpoint homology classes of contours running from one section to the other.
Finally, the restriction of the central charge $Z_{f,g}$ to the convolution curve defines the \dfn{convolution product}:
\begin{eqn}
	f \ast g \coleq Z_{f,g} \big|_{\X_1 \ast \X_2} \in \cal{O} (\X_1 \ast \X_2)
\fullstop
\end{eqn}
Its germ at the distinguished origin $o$ is precisely the ordinary convolution integral \eqref{261110.120108.672}.

\subsubsection*{Main Results}

Our first main result is the geometric construction of the convolution product sketched above: we recover the ordinary convolution product by restricting the convolution central charge from the convolution groupoid to a neighbourhood of the origin in the convolution curve (\autoref{261111.135129.369}).
We then prove that the convolution groupoid $\G (\X_1, \X_2)$ and hence the convolution curve $\X_1 \ast \X_2$ are functorial and symmetric in the two curves $\X_1, \X_2$ (\autoref{261130.110201.101} and \autoref{261110.155524.109}).
Surprisingly, the convolution of Riemann surfaces is not associative (\autoref{261110.161649.017}).
Indeed, the convolution of a Riemann surface $\X$ with the complex plane $\CC$ is the universal abelian cover of $\X$ (\autoref{261110.164901.768}):
\begin{eqn}
	\CC \ast \X \cong \tilde{\X}^\rm{ab}
\fullstop
\end{eqn}
Furthermore, the convolution groupoid $\G = \G (\X_1, \X_2)$ satisfies an analytic universal property: every simultaneous analytic continuation of germs of all its convolution central charges with prescribed endpoints is obtained by pullback from $\G$ along a unique holomorphic map (\autoref{261130.153427.433}).
This in turn yields the following analytic universal property of the convolution curve $\X_1 \ast \X_2$: the distinguished connected component $(\X_1 \ast \X_2)^o$ of the origin is the maximal Riemann surface of simultaneous analytic continuation of \textit{all} the ordinary convolution products $\hat{f} \ast \hat{g}$ of germs of $f$ and $g$ at the origins $o_i \in \X_i$ as $f$ and $g$ range over all global holomorphic functions on $\X_1$ and $\X_2$ respectively (\autoref{261125.154413.031}).

\clearpage

For a single Riemann surface $\X$, we prove that convolution defines a commutative associative product on the vector space $\cal{O} (\X)$ of global holomorphic functions,
\begin{eqn}
	\ast : \cal{O} (\X) \times \cal{O} (\X) \to \cal{O} (\X)	
\fullstop{,}
\end{eqn}
if and only if the canonical projection $\X \ast \X \to \X$ restricts to an isomorphism $(\X \ast \X)^o \cong \X$ (\autoref{261203.102448.227}).
In this case, $\X$ is necessarily simply connected.

We also study the convolution product of multivalued functions with prescribed singularities along closed discrete subsets $\Gamma_i \subset \X_i$; i.e., functions which extend holomorphically to the universal covers $\tilde{\X}_i \to \X_i \setminus \Gamma_i$.
We define the convolution of singularities $\Gamma_1 \ast \Gamma_2$ as the smallest closed subset of the fibre product $\Y = \X_1 \times_\CC \X_2$ such that every branch of every convolution product $f \ast g$ admits analytic continuation along every path in its complement.
We prove that it is precisely the \textit{bifurcation locus} of the natural projection $\Theta : \tilde{\X}_1 \ast \tilde{\X}_2 \to \Y$; i.e., the locus over which $\Theta$ fails to be a covering (\autoref{261203.013945.649}):
\begin{eqn}
	\Gamma_1 \ast \Gamma_2 = \sfop{Bif} (\Theta)
\fullstop
\end{eqn}
We also obtain a bound on this locus in terms of the prescribed singularities and the bifurcation loci of the projections $\pi_i$ (\autoref{261203.102503.172}).
In the planar case, we recover the exact formula (\autoref{261204.155404.966}):
\begin{equation*}
	\Gamma_1 \ast \Gamma_2 = \Gamma_1 \cup \Gamma_2 \cup \overline{\Gamma_1 + \Gamma_2} \fullstop
\end{equation*}
Finally, we prove that the classes of endless and uniformly endless Riemann surfaces are both closed under convolution (\autoref{261202.124014.416}).
The notion of a uniformly endless Riemann surface is our intrinsic geometric reformulation of the notion of an $\Omega$-endless Riemann surface for some discrete filtered set $\Omega$ (\autoref{261202.141617.736}).
Consequently, we deduce that if $\X_1$ is $\Omega_1$-endless and $\X_2$ is $\Omega_2$-endless, then $(\X_1 \ast \X_2)^o$ is $(\Omega_1 \ast \Omega_2)$-endless (\autoref{261202.141633.614}).

Underlying our geometric constructions is a general theory of the fibrewise first homology groupoid of holomorphic families of complex curves, which we develop in \autoref{261124.224947.189}.
In particular, we prove that if the total space of such a family is Stein, then both its fibrewise fundamental groupoid and its fibrewise first homology groupoid are Hausdorff holomorphic Lie groupoids whose arrow manifolds are holomorphically separable (\autoref{261110.122004.935}).

\vspace{-2.5pt}
\enlargethispage{10pt}

\subsubsection*{Context}

The analytic continuation of convolution products is a fundamental problem in the theory of resurgence \cite{Ecalle1981, CandelpergherNosmasPham1993} because the Borel transform takes products of formal power series to convolutions of their Borel transforms.
For example, the Borel transform of a singularly perturbed Riccati equation leads to a nonlinear equation involving convolution \cite[equation~(49)]{Nikolaev2023Riccati}.
In the WKB analysis of a Schrödinger equation, the quadratic term gives a self-convolution, while the paths of continuation of the Borel transform are described by the geometry of the spectral curve \cite[§4]{Nikolaev2024WKB}.
A related construction occurs for the deformed Painlevé I equation \cite{AlameddineMarchalNikolaevOrantin2025}.

A classical question is which conditions on analytic continuation are preserved under convolution.
For a closed discrete subset $\Omega \subset \CC$ of forbidden values, Sauzin proved that stability under convolution is equivalent to closure of the set under addition \cite{Sauzin2013}, extending an earlier result of Ou for a lattice \cite{Ou2010}.
Delabaere and Ou proved stability of the class of endlessly continuable germs using discrete filtered sets \cite{DelabaereOu2014}, and Kamimoto and Sauzin obtained estimates for iterated convolutions on the associated endless Riemann surfaces \cite{KamimotoSauzin2020}.

A common feature of these approaches is that the conditions on analytic continuation are formulated in terms of subsets of the complex plane rather than intrinsically on Riemann surfaces.
In contrast, our approach is intrinsic and formulated in terms of the geometry of the Riemann surfaces themselves.
For example, when investigating the convolution of singularities $\Gamma_1 \ast \Gamma_2$, the prescribed singularities are given by closed discrete subsets $\Gamma_i \subset \X_i$ of the Riemann surfaces themselves, whose projections to the complex plane need not be closed or discrete and may even be dense somewhere or everywhere.
This allows us not only to recover the classical results within a common geometric framework but also to extend them to situations that are not captured by conditions imposed solely in the complex plane.

A geometric construction of convolution surfaces was previously given by van der Hoeven in the context of effective analytic continuation \cite[§4.8]{VanDerHoeven2007}.
His construction is embedded in an elaborate framework of computable analysis and relies on substantial machinery developed for the study of effective analytic continuation, involving computable numbers, digital Riemann surfaces, computable coverings, organic Riemann surfaces, and digital foldings.
In contrast, our approach proceeds directly from the intrinsic geometry and topology of Riemann surfaces, without any computability assumptions.

There is also a fundamental mathematical difference between the two constructions: van der Hoeven's convolution surfaces are necessarily simply connected, whereas ours are governed by homology rather than homotopy.
This difference can already be seen by convolving the twice-punctured plane $\X = \CC \setminus \set{1, 2}$ with $\CC$.
If $a$ and $b$ are loops around the two punctures, their commutator lifts to a path with distinct endpoints on van der Hoeven's surface, even though analytic continuation along this loop returns every convolution germ to its original branch.
In contrast, on the convolution surface constructed here, the lift of this commutator closes because $\X \ast \CC$ is canonically the universal abelian cover of $\X$ (\autoref{261110.164901.768}).
The analytic universal property of the convolution curve shows that this is a manifestation of a more general phenomenon: the convolution Riemann surface contains no redundant branches and captures precisely the information necessary for the simultaneous analytic continuation of all convolution products.

\vspace{-2.5pt}
\enlargethispage{20pt}

\subsubsection*{Narrative Outline of the Paper}

In \ref{261110.172550.596}, we carry out the geometric construction of the convolution product sketched above in three stages.
After introducing the relevant categories of curves over the complex plane (\autoref{261109.175725.033} and \autoref{261110.194639.843}), we construct the holomorphic family of curves $q : \M \to \Y$ associated with two unramified curves $(\X_1, \pi_1)$ and $(\X_2, \pi_2)$ and define their convolution groupoid $\G (\X_1, \X_2)$ as the fibrewise first homology groupoid of this family (\autoref{261110.205508.574}).
We prove that it is a Hausdorff holomorphic Lie groupoid of dimension three whose groupoid anchor map is a local biholomorphism (\autoref{261111.092813.673}).
We also give a canonical fibre product description of the convolution groupoid in terms of the fibrewise first homology groupoid of the addition map $\X_1 \times \X_2 \to \CC$ (\autoref{261130.103233.127}).

Next, for each pair of holomorphic functions $f, g$, we construct the relative convolution differential $\omega_{f,g}$ and show that its integral over the arrows of $\G (\X_1, \X_2)$ defines the holomorphic groupoid cocycle $Z_{f,g}$, whose differential is a multiplicative holomorphic one-form (\autoref{261110.144656.820}).
Finally, choosing origins determines two sections $A, B : \Y \to \M$ of $q$ and thereby singles out the convolution curve $\X_1 \ast \X_2$ as the preimage of their joint section under the groupoid anchor map (\autoref{261109.191226.245} and \autoref{261110.104338.925}).
Restricting $Z_{f,g}$ to this curve gives $f \ast g$, and evaluating it on short straight contours near the distinguished origin recovers the ordinary convolution integral (\autoref{261111.135129.369}).
We follow two examples through all three stages of the construction: the complex plane convolved with itself (\autoref{261111.142448.774}), and the complex plane convolved with a once-punctured plane (\autoref{261111.202307.930}).

In \ref{261113.102128.382}, we work out the construction for several familiar functions and surfaces.
We begin with constants, monomials, and exponentials (\autoref{261111.193441.648}), and show that the usual formula for convolving two monomials holds globally for powers of the projections $\pi_1$ and $\pi_2$ (\autoref{261111.195142.658}).
We next compute the convolution of two discs and obtain the coefficient formula for the convolution of two convergent power series (\autoref{261111.162905.552}).
More generally, the convolution of any two planar domains star-shaped about $0$ is canonically their intersection (\autoref{261111.201034.323}).
Convolving an arbitrary pointed unramified Riemann surface $\X$ with the complex plane gives a rather different answer: it is the universal abelian cover of $\X$ (\autoref{261110.164901.768}).
Correspondingly, convolution with the constant function $1$ gives the global primitive of $f \d{\pi}$ on the universal abelian cover, normalised to vanish at the chosen lift of the origin (\autoref{261125.143506.327}).

The remainder of \ref{261113.102128.382} describes the fibres and connected components of the convolution curve.
The fibre over $y \in \Y$ is empty precisely when $A(y)$ and $B(y)$ lie in different connected components of $\M_y$, and otherwise it is canonically a torsor for the first homology group $\H_1 (\M_y; \ZZ)$ (\autoref{261112.104315.743}).
Thus, different branches of a convolution product over the same pair of endpoints differ by periods of the relative convolution differential $\omega_{f,g}$ (\autoref{261204.155057.092}).
A chain joining the prescribed endpoints can even carry cycles in other connected components of the fibre (\autoref{261125.131706.500}).
We show how such cycles contribute to the convolution curve and prove that its distinguished component depends only on the components of the two origins (\autoref{261112.162641.352}).
Disconnected convolution curves also arise when both surfaces are connected and even simply connected: the self-convolution of the exponential projection $w \mapsto e^w - 1$ has infinitely many connected components (\autoref{261112.164427.836}).

In \ref{261110.172646.519}, we first prove functoriality and symmetry at the level of the convolution groupoid (\autoref{261130.110201.101}).
Maps of curves push forward chain classes, and pulling back the corresponding central charges amounts to pulling back the two functions before convolving them.
For pointed curves this gives functoriality of the convolution curve and of the convolution product of functions (\autoref{261110.155524.109}).
Among the consequences of functoriality, we establish compatibility of convolution with pullbacks of entire functions (\autoref{261113.102255.792}), compare different choices of origins related by automorphisms of the curves (\autoref{261113.144219.899} and \autoref{261113.155956.665}), and lift the two canonical projections of the convolution curve to the universal abelian covers of the factors (\autoref{261130.160431.414}).
Convolution with the complex plane also gives an explicit failure of associativity for convolution curves, which reflects the distinction between taking the universal abelian cover of a Riemann surface once and taking it twice (\autoref{261110.161649.017}).
Nevertheless, the two ways of convolving three functions still give the same germ at the distinguished origin (\autoref{261125.140741.737}).

We then establish the analytic universal properties of the convolution groupoid and the convolution curve.
The main problem is to recover the analytic continuation of a homology class with prescribed moving endpoints from the analytic continuation of its convolution central charges.
The proof first uses functional-analytic arguments to pass from convolution differentials to arbitrary relative holomorphic one-forms.
We then use the Stein geometry of the product $\X_1 \times \X_2$ and the relation between periods and homology to obtain geometric control over representatives of the homology class (\autoref{261125.182205.461}), allowing it to be continued across a putative obstruction (\autoref{261130.153427.433}).
Prescribing the endpoints by means of the chosen origins gives the corresponding analytic universal property of the convolution Riemann surface $\X_1 \circast \X_2$ (\autoref{261125.154413.031}).
We also prove that convolution products separate the points of the convolution curve (\autoref{261130.160645.808}) and investigate the relationship between the convolution Riemann surface and the maximal analytic continuation surface of a single convolution germ (\autoref{261125.171330.069} and \autoref{261125.174633.769}).

Returning to the opening example $f(z) = 1/(1 - z)$ on the once-punctured plane, we find that the single convolution product $f \ast f$ already detects the entire convolution Riemann surface (\autoref{261204.155141.116}).
This surface has no point over $z = 2$, although the convolution curve has points over $2$ on other connected components, where $f \ast f$ takes the value $2$.
We conclude the section with the criterion for stability under self-convolution (\autoref{261203.102448.227}).
When the canonical projection $\X \circast \X \to \X$ is an isomorphism, convolution makes $\cal{O} (\X)$ into a commutative associative algebra without identity, and $\X$ is necessarily simply connected.

In \ref{261204.155219.123}, we turn to multivalued functions with prescribed singularities along closed subsets $\Gamma_i \subset \X_i$ avoiding the origins.
Such functions become single-valued on the universal covers $\tilde{\X}_i$ of $\X_i \setminus \Gamma_i$.
Projecting their convolution curve to the fibre product $\Y$ gives a local biholomorphism $\Theta$, whose restriction to the convolution Riemann surface we denote by $\theta$.
The bifurcation loci of these two maps define two notions of convolution of singularities, $\Gamma_1 \ast \Gamma_2$ and $\Gamma_1 \circast \Gamma_2$ (\autoref{261204.155241.981}).
We give an analytic characterisation of these sets in terms of simultaneous analytic continuation of all branches of all convolution products (\autoref{261203.013945.649}).
Examples illustrate both the importance of prescribing singularities intrinsically upstairs (\autoref{261204.155304.264}) and the distinction between the two bifurcation loci (\autoref{261204.155330.370}).
We relate these bifurcation loci to the failure of topological local triviality of the underlying family of curves (\autoref{261204.155347.391}).
Under suitable discreteness hypotheses on the projected singularities and the bifurcation loci of the projections $\pi_i$, we obtain bounds on both convolutions of singularities (\autoref{261203.102503.172}).

We then specialise to $\X_1 = \X_2 = \CC$.
Here the two bifurcation loci coincide, and the general bound becomes the exact formula (\autoref{261204.155404.966})
\begin{eqn}
	\Gamma_1 \ast \Gamma_2 = \Gamma_1 \cup \Gamma_2 \cup \overline{\Gamma_1 + \Gamma_2}
\fullstop
\end{eqn}
We deduce a pathwise continuation result (\autoref{261204.155428.543}) and show that the universal cover of $\CC \setminus \Gamma$ is stable under convolution precisely when $\Gamma + \Gamma \subset \Gamma$ (\autoref{261204.155448.396}).

The section closes by returning to the integration contours themselves and interpreting their classical deformation theory in terms of the geometry of the convolution curve.
A continuous deformation of an admissible integration contour gives a lift of its endpoint path to the convolution curve (\autoref{261204.155500.170}).
For self-convolution, interchanging the factors and reversing the path gives the convolution symmetry, which fixes every point of the convolution Riemann surface.
The symmetric contours of \'Ecalle and Sauzin exhibit this symmetry at the level of the representatives of the homology classes themselves: interchanging the two coordinates traverses the same lifted path in reverse (\autoref{261204.155515.247}).
Finally, we consider the transport of arbitrary finite chains, including those carrying cycles in different connected components of the fibres (\autoref{261204.155529.162}).

The final section, \ref{261203.155849.186}, studies convolution from the point of view of the flat metric induced by the projection to $\CC$.
We introduce two classes of Riemann surfaces defined intrinsically in terms of their metric completions: endless Riemann surfaces, whose metric boundaries are discrete, and uniformly endless Riemann surfaces, for which the boundary points in each bounded subset of the metric completion project to only finitely many values (\autoref{261202.123211.158}).
We prove that every uniformly endless Riemann surface is endless and give an example showing that the converse can fail (\autoref{261202.123725.218} and \autoref{261202.131832.081}).

To prove that convolution preserves both properties, we develop a transport argument for finite chains in which the motion of each point of a chain is distributed between its two coordinates according to their distances from the respective metric boundaries and origins (\autoref{261202.135630.881}).
The transport preserves the prescribed endpoint conditions, and the sum of the lengths travelled by the two coordinates equals the length travelled by the convolution parameter (\eqref{261202.135211.380}).
This gives both geometric control over the metric boundaries of the connected components of the convolution curve and a bound on their projected singular values: each finite-time singular value of the convolution curve belongs to $\Xi_1 \cup \Xi_2 \cup (\Xi_1 + \Xi_2)$, where $\Xi_i$ is the set of finite-time singular values of $\pi_i$ (\autoref{261202.124014.416}).

On the convolution Riemann surface, the same argument also keeps track of the distance travelled from the distinguished origin, giving a length-filtered version of this bound (\autoref{261202.154641.164}).
We prove that uniform endlessness is equivalent to $\Omega$-endlessness for some discrete filtered set $\Omega$ (\autoref{261202.141617.736}) and thereby recover the filtered convolution bound of Kamimoto and Sauzin (\autoref{261202.141633.614}).

We finally return to prescribed singularities.
If $\X$ is endless and $\Gamma \subset \X$ is closed and discrete in the metric completion $\bar{\X}$, then the universal cover of $\X \setminus \Gamma$ is again endless (\autoref{261204.155616.395}).
Consequently, ordinary convolution germs with singularities prescribed in this way admit endless analytic continuation on the associated convolution Riemann surface (\autoref{261204.155629.362}).
For two closed discrete subsets of the plane, we identify the finite-time singular values of this surface exactly as $\Gamma_1 \cup \Gamma_2 \cup (\Gamma_1 + \Gamma_2)$ (\autoref{261204.155645.568}).
This explains the appearance of the closure in the planar formula for the convolution of singularities: the bifurcation locus is the closure of the set of finite-time singular values (\autoref{261204.155604.217}).
Even when these values are dense in $\CC$, only finitely many can be approached from the distinguished origin within any prescribed length (\autoref{261204.155702.759}).

The \hyperref[261124.224947.189]{Appendix} develops the general theory of the first homology groupoid underlying our geometric construction of convolution.
We begin with the first homology groupoid of a single complex curve (\autoref{261116.122250.005}), describe its holomorphic Lie groupoid structure and its source fibres (\autoref{261124.164640.788} and \autoref{261124.165132.066}), and investigate its relationship with the fundamental groupoid via the abelianisation functor (\autoref{261124.165419.237}).
We introduce the central charge associated with a holomorphic one-form (\autoref{261116.184627.290}) and study its differential as a multiplicative holomorphic one-form on the groupoid (\autoref{261116.181133.102}).

We then develop the corresponding theory for holomorphic families of complex curves (\autoref{261116.185420.186}).
The construction of the holomorphic structures on the fibrewise fundamental groupoid and the fibrewise first homology groupoid (\autoref{261124.192451.929}) requires a local continuation theory for finite chains in the fibres (\autoref{261124.194311.741}).
Examples illustrate several phenomena that have no counterpart in the absolute case, including the possible failure of the Hausdorff property (\autoref{261124.202119.314} and \autoref{261124.202128.128}).
We extend the construction of the central charge to relative holomorphic one-forms (\autoref{261117.163419.869} and \autoref{261117.163426.766}) and conclude by proving that both fibrewise groupoids are Hausdorff and holomorphically separable when the total space of the family is Stein (\autoref{261110.122004.935}).
The proof brings out a fundamental distinction between the two groupoids: ordinary integrals of relative holomorphic one-forms suffice to distinguish homology classes with the same endpoints (\autoref{261117.164923.473}), whereas iterated integrals suffice to distinguish homotopy classes with the same endpoints (see \autoref{261124.215503.224} and \autoref{261123.124111.515}).
It is this theorem that guarantees the Hausdorff property of the convolution groupoid constructed in \ref{261110.172550.596}.

\paragraph*{AI Declaration}
OpenAI Codex (GPT-6.1, model identifier \texttt{gpt-6.1-sol}) was used during the preparation of this article.
Its use was strictly limited to editorial feedback, suggestions for wording, bibliographic assistance, and proofreading.
The conceptual framework and mathematical proofs are almost entirely the author's own work, with the author retaining full accountability for the final content.

\paragraph*{Acknowledgements}
The author wishes to thank Marco Gualtieri for helpful discussions during various stages of this project.
This research was partially funded by the European Union's Horizon 2020 Research and Innovation Programme under the Marie Skłodowska-Curie Grant Agreement No.\,101026083 (\href{https://cordis.europa.eu/project/id/101026083}{\texttt{AbQuantumSpec}}), as well as the Leverhulme Trust through the Leverhulme Research Project grant \textit{Extended Riemann-Hilbert Correspondence, Quantum Curves and Mirror Symmetry}.

\enlargethispage{10pt}

\section{The Geometric Convolution Product}
\label{261110.172550.596}

This section introduces the main geometric construction of this paper: namely, a global and invariant formulation of the convolution product of holomorphic functions on Riemann surfaces.
Recall that for a pair of germs of holomorphic functions $f, g$ at the origin in $\CC$, the ordinary convolution product is defined by the formula
\begin{eqntag}
\label{261202.213518.201}
	(f \ast g) (z) \coleq \int_0^z f(u) \, g(z-u) \d{u}
\fullstop
\end{eqntag}
This formula involves two kinds of geometric data.
Namely, if we write the integrand as $f(u) g(v)$ where $v = z - u$, then we can interpret the relation $u + v = z$ geometrically as describing a family of complex curves parameterised by $z$ which constrain the integration contour for each $z$.
Each curve in this family has two distinguished points determined by the conditions $u = 0$ and $v = 0$, which serve as the endpoints of the integration contour.
The idea is to approach these two components of the convolution formula in stages.

First, given two complex curves over $\CC$, we construct the relevant family of curves and study its fibrewise first homology groupoid.
Then a pair of holomorphic functions on these two curves determines a relative holomorphic one-form on this family.
Integrating this form over finite integral chains in the fibres defines a holomorphic groupoid $1$-cocycle, which we call the \textit{convolution central charge}.

Finally, choosing origins on the given complex curves determines two endpoint sections of this family of curves.
The space of all possible chains going from the first endpoint section to the second form a complex curve which we call the \textit{convolution curve}, and the restriction of the central charge to this curve gives the \textit{geometric convolution product}.
Its germ at the distinguished origin recovers the ordinary convolution product.

\subsection{Riemann Surfaces Over the Complex Plane}

By a \textit{smooth complex curve}, or simply \textit{curve} or \textit{complex curve} from now on, we mean any one-dimensional complex manifold.
Then a \textit{Riemann surface} is a connected complex curve.

\begin{definition}[curve and Riemann surface over $\CC$]
\label{261109.175725.033}
A \dfn{curve over the complex plane} is a pair $(\X, \pi)$ consisting of a complex curve $\X$ and a holomorphic map $\pi : \X \to \CC$ that is nonconstant on every connected component of $\X$.
The map $\pi$ is called the \dfn{projection}.
If $\X$ is connected, we call $(\X, \pi)$ a \dfn{Riemann surface over the complex plane}.
A morphism $f : (\X, \pi) \to (\X', \pi')$ of two curves over $\CC$ is a holomorphic map $f : \X \to \X'$ such that $\pi' \circ f = \pi$.
We denote the category of curves over $\CC$ and the full subcategory of Riemann surfaces over $\CC$ respectively by
\begin{eqns}
	\mathbf{Curve}_\CC
&\qquad:\qquad
	\set[\Big]{ (\X, \pi) \quad \text{complex curves over $\CC$} }
\fullstop{,}
\\
	\mathbf{Riem}_\CC
&\qquad:\qquad
	\set[\Big]{ (\X, \pi) \quad \text{Riemann surfaces over $\CC$} }
\fullstop
\end{eqns}
If $\pi$ is a local biholomorphism, then we say that $(\X, \pi)$ is \dfn{unramified}.
Unramified curves and Riemann surfaces form full subcategories denoted by
\begin{eqn}
	\mathbf{Curve}_\CC^\rm{ur}
\qtext{and}
	\mathbf{Riem}_\CC^\rm{ur}
\fullstop
\end{eqn}
\end{definition}

By the Open Mapping Theorem, the projection $\pi$ is always an open map and its fibres are closed discrete subsets of $\X$.
However, we stress that $\pi$ is not required to be surjective, proper, unramified, or a covering map over its image.
Also note that every morphism $f : \X \to \X'$ is necessarily a holomorphic map that is nonconstant on every connected component of $\X$, hence is an open map with closed discrete fibres.

If $(\X, \pi)$ is a curve over $\CC$, then every connected component of $\X$ is necessarily a noncompact Riemann surface because it has a global nonconstant holomorphic function.
In particular, $\X$ is a Stein manifold by the Behnke–Stein Theorem~\cite[Corollary~26.8]{Forster1981}.

\begin{definition}[pointed curve over $\CC$]
\label{261110.194639.843}
A \dfn{pointed curve over the complex plane} is a triple $(\X, o, \pi)$ consisting of a curve $(\X, \pi)$ over the complex plane together with a distinguished point $o \in \X$, called the \dfn{origin}, such that $\pi (o) = 0$.
A morphism $f : (\X, o, \pi) \to (\X', o', \pi')$ of pointed curves over $\CC$ is a holomorphic map $f : \X \to \X'$ such that $f(o) = o'$ and $\pi' \circ f = \pi$.
We denote the category of pointed curves over $\CC$ and the full subcategory of pointed Riemann surfaces over $\CC$ respectively by
\begin{eqns}
	\mathbf{Curve}_\CC^{\ast}
&\qquad:\qquad
	\set[\Big]{ (\X, o, \pi) \quad \text{pointed complex curves over $\CC$} }
\fullstop{,}
\\
	\mathbf{Riem}_\CC^{\ast}
&\qquad:\qquad
	\set[\Big]{ (\X, o, \pi) \quad \text{pointed Riemann surfaces over $\CC$} }
\fullstop
\end{eqns}
\end{definition}

A curve $(\X, \pi)$ over $\CC$ with any distinguished point $o \in \X$ not necessarily lying over the origin in $\CC$ can always be \textit{normalised} by replacing $\pi$ by $\pi' \coleq \pi - \pi (o)$, yielding a pointed curve $(\X, o, \pi')$ over $\CC$.

We often refer to $\X$ itself as a (pointed) curve or Riemann surface over the complex plane when its projection and origin are understood from the context.
For brevity, we also refer to points and subsets of $\X$ as lying \textit{upstairs} and those of $\CC$ as lying \textit{downstairs}.

\subsection{The Convolution Groupoid}
\label{261110.190711.652}

Let $(\X_1, \pi_1)$ and $(\X_2, \pi_2)$ be two unramified curves over the complex plane.
The parameter $z \in \CC$ plays two roles in the convolution integral.
First, it is the common projected value of the pair $(x_1, x_2) \in \X_1 \times \X_2$ specifying the endpoints.
Second, it is the sum of the projected coordinates of every point along the contour.
To record the first of these conditions, consider the fibre product over $\CC$:
\begin{eqntag}
\label{261109.185440.951}
	\Y \coleq \X_1 \times_\CC \X_2
	= \set[\big]{(x_1, x_2) \in \X_1 \times \X_2 ~\big|~ \pi_1 (x_1) = \pi_2 (x_2)}
\fullstop
\end{eqntag}
It is equipped with projections to $\X_i$ as well as the common projection to $\CC$:
\begin{eqns}
	\alpha_i &: \Y \too \X_i
\;
\qtext{given by}
	\alpha_i (x_1, x_2) = x_i
\fullstop{,}
\\
	\alpha &: \Y \too \CC
\qtext{given by}
	\alpha (x_1, x_2) = \pi_1 (x_1) = \pi_2 (x_2)
\fullstop
\end{eqns}
Both projections $\alpha_i : \Y \to \X_i$ are local biholomorphisms because they are the base change of local biholomorphisms.
Thus $\Y$ is a smooth complex curve, and its common projection $\alpha = \pi_1 \circ \alpha_1 = \pi_2 \circ \alpha_2$ makes it an unramified curve over $\CC$.

To impose the second condition, consider the holomorphic \dfn{addition map}
\begin{eqn}
	a : \X_1 \times \X_2 \too \CC
\qtext{given by}
	a (x_1, x_2) \coleq \pi_1 (x_1) + \pi_2 (x_2)
\fullstop
\end{eqn}
Then form the fibre product of $\Y$ with $\X_1 \times \X_2$ over $\CC$ using the maps $\alpha$ and $a$, respectively:
\begin{eqntag}
\label{261109.185448.012}
	\M \coleq \Y \times_\CC (\X_1 \times \X_2)
	= \set[\Big]{ (x_1, x_2; x'_1, x'_2) \in \Y \times (\X_1 \times \X_2) ~\Big|~ \alpha (x_1, x_2) = a (x'_1, x'_2) }
\fullstop
\end{eqntag}
This space comes equipped with natural projections
\begin{eqntag}
\label{261110.143158.041}
\begin{aligned}
	q &: \M \to \Y \;
\qtext{sending} (x_1, x_2; x'_1, x'_2) \mapsto (x_1, x_2)
\fullstop{,}
\\
	p_i &: \M \to \X_i
\qtext{sending} (x_1, x_2; x'_1, x'_2) \mapsto x'_i
\fullstop
\end{aligned}
\end{eqntag}
Let us summarise all the maps and spaces introduced so far into the following commutative diagram.
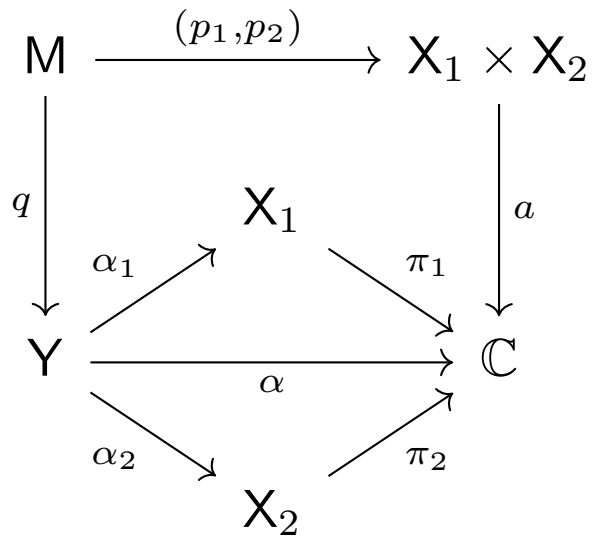
\begin{eqn}
\begin{tikzcd}[
	row sep = {1cm, between origins},
	column sep = {1.5cm, between origins}
]
	\M && \X_1 \times \X_2 \\
	& \X_1 \\
	\Y && \CC \\
	& \X_2
	\arrow["{(p_1,p_2)}", from=1-1, to=1-3]
	\arrow["q"', from=1-1, to=3-1]
	\arrow["a", from=1-3, to=3-3]
	\arrow["{\pi_1}", from=2-2, to=3-3]
	\arrow["{\alpha_1}", from=3-1, to=2-2]
	\arrow["\alpha"', from=3-1, to=3-3]
	\arrow["{\alpha_2}"', from=3-1, to=4-2]
	\arrow["{\pi_2}"', from=4-2, to=3-3]
\end{tikzcd}
\end{eqn}
\enlargethispage{20pt}
Since the addition map $a$ is a holomorphic submersion, $q$ is a holomorphic submersion.
In particular, $\M$ is a smooth complex surface, and every fibre $\M_y \coleq q^{-1} (y)$ is a smooth complex curve.
Moreover, $\M$ is a Stein manifold because it is a closed complex submanifold of the Stein manifold $\Y \times \X_1 \times \X_2$.

\begin{definition}[convolution groupoid]
\label{261110.205508.574}
The \dfn{convolution groupoid} of $(\X_1, \pi_1)$ and $(\X_2, \pi_2)$ is the fibrewise first homology groupoid of $\M$ over $\Y$:
\begin{eqntag}
\label{261110.205907.466}
	\G =
	\G (\X_1, \X_2)
	\coleq
	\rm{H}_1 (\M/\Y)
	\rightrightarrows
	\M
\fullstop
\end{eqntag}
We denote the source and target maps, as well as the common projection to $\Y$, by
\begin{eqn}
	s, t: \G \too \M
\qqtext{and}
	Q \coleq q \circ s = q \circ t : \G \too \Y
\fullstop
\end{eqn}
In particular, the source and target maps can be combined into the \dfn{groupoid anchor map}
\begin{eqn}
	(s,t) : \G \too \M \times_\Y \M
\fullstop
\end{eqn}
\end{definition}

Let us briefly recall the definition of the fibrewise first homology groupoid $\rm{H}_1 (\M/\Y) \rightrightarrows \M$; see \autoref{261124.224947.189} for full details.
First, the \textit{first homology groupoid} $\rm{H}_1 (\X) \rightrightarrows \X$ of a smooth complex curve $\X$ is the groupoid whose objects are the points of $\X$ and whose arrows from $x_1$ to $x_2$ are the chain classes
\vspace{-2pt}
\begin{eqn}
	\rm{H}_1 (\X) (x_1, x_2)
	\coleq
	\rm{Z}_1 (\X) (x_1, x_2) \big/ \B_1 (\X; \ZZ)
\fullstop{,}
\vspace{-2pt}
\end{eqn}
where $\rm{Z}_1 (\X) (x_1, x_2)$ is the set of finite integral singular $1$-chains $c$ on $\X$ with prescribed boundary $\del c = [x_2] - [x_1]$.
If $\X$ is connected, its first homology groupoid is canonically the abelianisation of its fundamental groupoid.
More generally, a chain with prescribed endpoints may also carry cycles supported in other connected components of $\X$.

The fibrewise first homology groupoid of the submersion $q : \M \to \Y$ is the groupoid
\begin{eqn}
	\rm{H}_1 (\M / \Y)
	\coleq
	\Coprod_{y \in \Y} \rm{H}_1 (\M_y)
	\rightrightarrows
	\M
\fullstop
\vspace{-2pt}
\end{eqn}
Thus, the objects of $\rm{H}_1 (\M/\Y)$ are the points of the complex surface $\M$.
An arrow from $m_1 \in \M$ to $m_2 \in \M$ exists precisely when $m_1, m_2$ belong to the same connected component of a fibre of $q$.
If $m_1, m_2$ belong to the fibre $\M_y \coleq q^{-1} (y)$ over $y \in \Y$, then an arrow from $m_1$ to $m_2$ is a chain class $[c] \in \rm{H}_1 (\M_y) (m_1, m_2)$.
Its representatives are finite integral chains $c \in \C_1 (\M_y; \ZZ)$ with prescribed boundary $\del c = [m_2] - [m_1]$.

\begin{proposition}
\label{261111.092813.673}
The convolution groupoid $\G (\X_1, \X_2)$ of any two unramified curves over $\CC$ is a Hausdorff holomorphic Lie groupoid of dimension $3$.
Moreover, its groupoid anchor map $(s,t)$ is a local biholomorphism, and its common projection $Q$ is a holomorphic submersion.
\end{proposition}

\begin{proof}
A finite chain in a fibre of $q$ can be continued into nearby fibres by subdividing its simplices into submersion charts and continuing them compatibly along their common faces.
The resulting local coordinates on $\G$ are the two endpoints in $\M \times_\Y \M$; see \autoref{261124.192451.929}.
Thus the anchor is a local biholomorphism, $\dim \G = 3$, and $Q$ is a holomorphic submersion.
Arrows with distinct endpoints are separated by the anchor.
Two distinct arrows with the same endpoints differ by a nonzero homology class in the fibre, which is detected by a period of a global relative holomorphic one-form because $\M$ is Stein; see \autoref{261110.122004.935}.
Its integral separates the two arrows, proving that $\G$ is Hausdorff.
\end{proof}

\vspace{-3pt}

The convolution groupoid also admits the following universal description.
Using the addition map $a : \X_1 \times \X_2 \to \CC$, we can form the fibrewise first homology groupoid $\rm{H}_1 ((\X_1 \times \X_2)/\CC)$.
It comes equipped with its own common projection
\vspace{-2pt}
\begin{eqn}
	Q_a = a \circ s = a \circ t : \rm{H}_1 \big( (\X_1 \times \X_2)/\CC \big) \to \CC
\fullstop
\end{eqn}

\vspace{-4pt}
\enlargethispage{20pt}
\begin{proposition}[convolution groupoid as fibre product]
\label{261130.103233.127}
There is a canonical isomorphism of holomorphic Lie groupoids
\vspace{-2pt}
\begin{eqn}
	\G (\X_1, \X_2)
	\cong
	\Y \times_\CC \rm{H}_1 \big( (\X_1 \times \X_2)/\CC \big)
\vspace{-2pt}
\end{eqn}
where $\Y$ and $\CC$ are regarded as trivial groupoids; i.e., groupoids with only identity arrows.
As a result, the convolution groupoid satisfies the following universal property.
Suppose a holomorphic Lie groupoid $\K$ is equipped with holomorphic functors $b_i : \K \to \X_i$, where $\X_i$ is regarded as a trivial groupoid, and a holomorphic functor $F : \K \to \rm{H}_1 ((\X_1 \times \X_2)/\CC)$ such that $\pi_1 \circ b_1 = \pi_2 \circ b_2 = Q_a \circ F$.
Then there is a unique holomorphic functor $\K \to \G (\X_1,\X_2)$ whose projections to $\X_1$, $\X_2$, and $\rm{H}_1 ((\X_1 \times \X_2)/\CC)$ are $b_1$, $b_2$, and $F$, respectively.
\end{proposition}

\begin{proof}
For each $y \in \Y$, the projection $(p_1,p_2)$ identifies $\M_y$ canonically with $a^{-1}(\alpha(y))$.
Thus an arrow of $\G (\X_1,\X_2)$ is equivalently a pair $(y,[c])$ consisting of a point $y \in \Y$ and a chain class in $a^{-1} (\alpha(y))$ with prescribed endpoints.
This identification respects composition and is biholomorphic in the local continuation charts of \autoref{261124.192451.929}.
The required functor is therefore given by $\big((b_1,b_2), F\big)$, and its three projections determine it uniquely.
\end{proof}

\begin{example}[the complex plane]
\label{261111.142448.774}
Consider the standard complex plane $\CC \coleq (\CC, \id)$ regarded as a curve over $\CC$ using the identity map $\id$.
The fibre product $\Y = \CC \times_\CC \CC$ is the diagonal
\begin{eqn}
	\Y = \set[\big]{ (z,z) ~\big|~ z \in \CC} \cong \CC_z
\fullstop
\end{eqn}
The projection $\alpha : \Y \to \CC$ is $\alpha (z,z) = z$.
The addition map $a : \CC \times \CC \to \CC$ is $(u,v) \mapsto u + v$.
The complex surface $\M = \Y \times_\CC (\CC \times \CC)$ is
\begin{eqn}
	\M = \set[\big]{(z, z; u, v) \in \CC^4 ~\big|~ u + v = z} \cong \CC^2_{u,v}
\qtext{via}
	(z, z; u, v) \mapsto (u,v)
\fullstop
\end{eqn}
In these coordinates, the structure maps are $q (u,v) = u+v$,~ $p_1 (u,v) = u$, and $p_2 (u,v) = v$.
Thus, the fibre of $\M$ over $z \in \CC$ is
\begin{eqn}
	\M_z 
		= \set[\big]{ (u, v) \in \CC^2 ~\big|~ u + v = z}
		\cong \set[\big]{ (u, z-u) ~\big|~ u \in \CC}
		\cong \CC_u
\fullstop
\end{eqn}
So every fibre is connected and simply connected, and so there is exactly one chain class between any two points.
Consequently, an arrow of $\G = \G (\CC, \CC)$ is uniquely determined by its source and target in a common fibre.
This means that the groupoid anchor map is an isomorphism
\begin{eqn}
	(s,t) : \G (\CC, \CC) \iso \M \times_\Y \M 
		= \set[\big]{ (u, v; u', v') \in \CC^4 ~\big|~ u + v = u' + v' }
		\cong \CC^3_{z, u_0, u_1}
\end{eqn}
via $(u, v; u', v') \mapsto (z, u_0, u_1) = (u + v, u, u')$.
Thus, $\G$ is the fibrewise pair groupoid.
Under this identification, a point $(z, u_0, u_1)$ represents the unique chain class in $\M_z$ from $(u_0, z - u_0)$ to $(u_1, z - u_1)$.
The source, target, and common projection are
\begin{eqn}
	s(z,u_0,u_1) = (u_0, z - u_0)
~, \qquad
	t(z,u_0,u_1) = (u_1, z - u_1)
~, \qquad
	Q(z,u_0,u_1) = z
\fullstop
\end{eqn}
The groupoid identity arrow at $(u,v) \in \M$ is $1_{(u,v)} = (u+v, u, u)$.
The groupoid inverse is $(z,u_0,u_1)^{-1} = (z,u_1,u_0)$.
The composition is $(z,u_1,u_2) \circ (z,u_0,u_1) = (z,u_0,u_2)$.
\end{example}

\begin{example}[the complex plane and the once-punctured plane]
\label{261111.202307.930}
Take again the standard complex plane $\CC$, and consider $\X \coleq \CC \setminus \set{1}$ with projection $\pi$ given by the inclusion $\CC \setminus \set{1} \inj \CC$.
Then $\Y = \CC \times_\CC \X = \set{ (z,z) ~|~ z \in \X } \cong \X$ and $\alpha (z) = z$.
Therefore,
\begin{eqn}
	\M
	= \set{ (z; u, v) \in \X \times \CC \times \X ~\big|~ z = u + v }
	\cong \X \times \X
\fullstop
\end{eqn}
In these coordinates, $q (z,v) = z$,~ $p_1 (z,v) = z - v$,~ $p_2 (z,v) = v$.
Thus, every fibre of $\M$ is a copy of $\X$.
An arrow in the fibre over $z$ is a chain class represented by a path $\gamma$ in $\X$ from some point $v_0$ to some $v_1$.
Let
\begin{eqn}
	\ell \coleq \int_\gamma \frac{\d{v}}{v - 1}
\fullstop
\end{eqn}
It satisfies $e^\ell = (1 - v_1)/(1 - v_0)$.
For fixed endpoints, the possible values of $\ell$ differ by an integer multiple of $2 \pi i$, and they distinguish all the relative chain classes.
Conversely, every such value is realised by a relative chain class.
Thus, an arrow is uniquely specified by a triple $(z, v_0, \ell)$.
The target of such an arrow is $v_1 = 1 - (1 - v_0) e^\ell$.
These coordinates define an isomorphism
\begin{eqn}
	\G (\CC, \X) \cong \X \times \X \times \CC
\fullstop
\end{eqn}
In these coordinates, the source, target, and common projection are
\begin{eqn}
	s (z, v, \ell) = (z,v)
~,\qquad
	t (z, v, \ell) = \big(z, 1 - (1 - v)e^\ell \big)
~,\qquad
	Q (z, v, \ell) = z
\fullstop
\end{eqn}
The identity arrow at $(z,v)$ is $(z,v,0)$, and the groupoid composition law is
\begin{eqn}
	(z, v_1, \ell_2) \circ (z, v_0, \ell_1) = 	(z, v_0, \ell_1 + \ell_2)
\fullstop{,}
\end{eqn}
provided $v_1 = 1 - (1 - v_0) e^{\ell_1}$.
In particular, the isotropy group at each object consists of the arrows with $\ell \in 2 \pi i \ZZ$.
\end{example}

\subsection{The Convolution Central Charge}
\label{261110.190727.024}

Let $(\X_1, \pi_1)$ and $(\X_2, \pi_2)$ be two unramified curves over $\CC$, and let $\G = \G (\X_1, \X_2) = \rm{H}_1 (\M / \Y)$ be the associated convolution groupoid.
Recall that the family $q : \M \to \Y$ comes equipped with two projections $p_i : \M \to \X_i$ as in \eqref{261110.143158.041}.

Suppose $f \in \cal{O} (\X_1)$ and $g \in \cal{O} (\X_2)$ are any pair of global holomorphic functions.
Consider the relative holomorphic one-form on $\M / \Y$ defined by
\begin{eqntag}
\label{261110.144549.416}
	\omega_{f,g}
	\coleq
	(p_1^\ast f) \, (p_2^\ast g) \, p_1^\ast (\d{\pi_1})
	= (f \circ p_1) (g \circ p_2) \d{(\pi_1 \circ p_1)}
	\in \H^0 (\M, \Omega^1_{\M/\Y})
\fullstop
\end{eqntag}
We call it the \dfn{relative convolution differential} associated with $f$ and $g$.
It need not be closed as an absolute one-form on $\M$, but its restriction to each fibre of $q$ is closed.
Indeed, since $q$ has one-dimensional fibres, every relative holomorphic one-form is relatively closed.
Consequently, integration of $\omega_{f,g}$ over a finite integral chain in a fibre depends only on its class with prescribed boundary.
It therefore defines a holomorphic function on the convolution groupoid $\G$ that respects the groupoid law; see \autoref{261117.163426.766}.

\begin{definition}[convolution central charge]
\label{261110.143748.307}
The \dfn{convolution central charge} associated with a pair of global holomorphic functions $f \in \cal{O} (\X_1)$ and $g \in \cal{O} (\X_2)$ is the function
\begin{eqn}
	Z_{f,g} : \G (\X_1, \X_2) \too \CC
\qqtext{by}
	Z_{f,g}([c]) \coleq \int_c \omega_{f,g}
\fullstop
\end{eqn}
\end{definition}

\begin{proposition}
\label{261110.144656.820}
The convolution central charge $Z_{f,g}$ is a holomorphic groupoid $1$-cocycle on $\G$; i.e., it is a holomorphic function that respects the groupoid law:
\begin{eqn}
	Z_{f,g} ([c_2 + c_1]) = Z_{f,g} ([c_2]) + Z_{f,g} ([c_1])
\end{eqn}
for every pair of composable chains $[c_1], [c_2] \in \G$.
Its relative differential is the multiplicative relative holomorphic one-form
\begin{eqn}
	\Theta_{f,g} \coleq \d_{\G / \Y} Z_{f,g} = t^\ast \omega_{f,g} - s^\ast \omega_{f,g}
\fullstop{,}
\end{eqn}
where $\d_{\G / \Y}$ is the relative de Rham differential for $Q : \G \to \Y$.
The absolute differential $\d{Z_{f,g}}$ is a multiplicative holomorphic one-form on $\G$ whose image in $\Omega^1_{\G / \Y}$ is $\Theta_{f,g}$.
Moreover, the assignment
\begin{eqn}
	Z : \cal{O} (\X_1) \times \cal{O} (\X_2) \too \Z^1 (\G, \CC)
\qtext{sending}
	(f,g) \mapstoo Z_{f,g}
\end{eqn}
is a $\CC$-bilinear map, where $\Z^1 (\G, \CC)$ is the vector space of holomorphic groupoid $1$-cocycles on $\G$.
\end{proposition}

\begin{proof}
In a submersion chart, $\omega_{f,g}$ has a relative primitive which depends holomorphically on the base parameter.
After subdivision, the integral is a finite sum of differences of such primitives at the subdivision points, so it varies holomorphically with the chain class.
Within a fixed fibre, differentiation leaves only the terminal and initial endpoint terms, giving the formula $t^\ast \omega_{f,g} - s^\ast \omega_{f,g}$; see \autoref{261117.163426.766}.
Additivity of integration under addition of chains gives the cocycle identity.
\end{proof}

\vspace{-5pt}
\enlargethispage{20pt}

\begin{example}[convolution central charge for entire functions]
\label{261111.180551.902}
Consider the standard complex plane $\CC$, regarded as a curve over $\CC$.
Its convolution groupoid $\G \cong \CC^3$ was constructed in \autoref{261111.142448.774}.
For any two entire functions $f,g \in \cal{O}(\CC)$, the relative convolution differential is the holomorphic one-form on $\M \cong \CC^2_{u,v}$ given by
\begin{eqn}
	\omega_{f,g} = f(u) g(v) \d{u}
	\in \H^0 (\M, \Omega^1_{\M/\Y}) \cong \H^0 (\CC^2_{u,v}, \Omega^1_{\CC^2/\CC})
\fullstop
\end{eqn}
On the fibre $\M_z \cong \CC_u$, this becomes $f(u) g(z-u) \d{u}$.
Hence, the convolution central charge on $\G \cong \CC^3_{z,u_0,u_1}$ is the entire function
\begin{eqn}
	Z_{f,g} (z,u_0,u_1) = \int_{u_0}^{u_1} f(u) g(z-u) \d{u}
\fullstop
\end{eqn}
The groupoid cocycle identity for $Z_{f,g}$ takes the explicit form
\begin{eqn}
	Z_{f,g} (z,u_0,u_2)
	=
	Z_{f,g} (z,u_0,u_1)
	+
	Z_{f,g} (z,u_1,u_2)
\fullstop
\end{eqn}
This equality is simply saying that integrating an entire function from $u_0$ to $u_2$ is the same as integrating it from $u_0$ to $u_1$ and then from $u_1$ to $u_2$:
\begin{eqn}
	\int_{u_0}^{u_2}f(u)g(z-u) \d{u}
	=
	\int_{u_0}^{u_1}f(u)g(z-u) \d{u}
	+
	\int_{u_1}^{u_2}f(u)g(z-u) \d{u}
\fullstop
\end{eqn}
The absolute differential of the central charge is
\begin{eqn}
	\d{Z_{f,g}}
	= f(u_1) g(z - u_1) \d{u_1} - f(u_0) g(z - u_0) \d{u_0}
	+ \bigg( \int_{u_0}^{u_1} f(u) g'(z - u) \d{u} \bigg) \d{z}
\fullstop
\end{eqn}
Its multiplicativity follows by differentiating the cocycle identity for $Z_{f,g}$.
Passing to the relative differential gives $\Theta_{f,g} = f(u_1) g(z - u_1) \d{u_1} - f(u_0) g(z - u_0) \d{u_0}$.
\end{example}

\begin{example}[the complex plane and the once-punctured plane]
\label{261111.205029.071}
Continuing \autoref{261111.202307.930}, for any $f \in \cal{O}(\CC)$ and $g \in \cal{O}(\X)$, the relative convolution differential in the coordinates $(z,v)$ on $\M \cong \X \times \X$ is $\omega_{f,g} = - f(z-v) g(v) \d{v}$.
Indeed, $\d{p_1} = - \d{v}$ as a relative one-form.
For an arrow $(z, v_0, \ell) \in \G (\CC, \X)$, put $v_s \coleq 1 - (1 - v_0)e^s$.
This arrow is represented by the path $s \mapsto v_s$, with $s$ traversing the segment from $0$ to $\ell$.
Consequently,
\begin{eqn}
	Z_{f,g} (z, v_0, \ell)
	=
	\int_0^\ell f(z - v_s) g(v_s) (1 - v_0) e^s \d{s}
\fullstop
\end{eqn}
For $f = 1$ and $g(v) = 1/(1-v)$, the convolution central charge becomes especially simple:
\begin{eqn}
	Z_{1,g} (z, v_0, \ell) = \ell
\fullstop
\qedhere
\end{eqn}
\end{example}

\enlargethispage{20pt}

\subsection{The Convolution Curve}
\label{261110.190859.117}

So far the two endpoints of an arrow of the convolution groupoid have been free to vary in the same fibre.
Choosing an origin on each curve now prescribes both endpoints over every $y \in \Y$ and singles out a distinguished subspace inside the convolution groupoid which we will call the \textit{convolution curve}.

Let $(\X_1, o_1, \pi_1)$ and $(\X_2, o_2, \pi_2)$ be two pointed unramified curves over the complex plane, and let $\G = \G (\X_1, \X_2) = \rm{H}_1 (\M / \Y)$ be the associated convolution groupoid.
The origins $o_i \in \X_i$ determine a distinguished point $(o_1, o_2) \in \Y$.
Clearly, $\alpha (o_1, o_2) = \pi_i (o_i) = 0$, so $\big(\Y, (o_1, o_2), \alpha \big)$ is also a pointed curve over $\CC$.

The origins $o_i \in \X_i$ also determine two canonical holomorphic sections of $q : \M \to \Y$:
\begin{eqn}
	A, B : \Y \too \M
\qqtext{given by}
\begin{cases}
	A (x_1, x_2) \coleq \big( (x_1, x_2), (o_1, x_2) \big)
\fullstop{,}
\\
	B (x_1, x_2) \coleq \big( (x_1, x_2), (x_1, o_2) \big)
\fullstop
\end{cases}
\end{eqn}
Indeed, they are well-defined maps to $\M$ because $a(o_1, x_2) = \pi_2 (x_2) = \alpha (x_1, x_2)$ and similarly $a(x_1, o_2) = \pi_1 (x_1) = \alpha (x_1, x_2)$ for all $(x_1, x_2) \in \Y$.
So their images define two holomorphic submanifolds of $\M$ which we denote by
\begin{eqn}
	\A \coleq A (\Y)
\qtext{and}
	\B \coleq B (\Y)
\fullstop
\end{eqn}
Furthermore, these sections agree at the origin $(o_1, o_2) \in \Y$ and therefore also determine a distinguished point on the complex surface $\M$:
\begin{eqn}
	O \coleq A (o_1, o_2) = B (o_1, o_2) = \big( (o_1, o_2), (o_1, o_2) \big) \in \M
\fullstop
\end{eqn}
Let $1_O \in \G$ be the zero chain class with both endpoints labelled by $O$.
Clearly, $Q (1_O) = q (O) = (o_1, o_2)$ and so $\alpha \circ Q (1_O) = 0$.

\begin{definition}[convolution curve]
\label{261109.191226.245}
The \dfn{convolution product} of $(\X_1, o_1, \pi_1)$ and $(\X_2, o_2, \pi_2)$ is the pointed unramified curve $(\X_1 \ast \X_2, o, \pi)$ over $\CC$ given by
\begin{eqntag}
\label{261109.191411.419}
	\X_1 \ast \X_2 \coleq s^{-1} (\A) \cap t^{-1} (\B) \subset \G (\X_1, \X_2)
\end{eqntag}
with origin $o \coleq 1_{O}$ and projection $\pi \coleq \alpha \circ Q : \X_1 \ast \X_2 \to \CC$, where $Q : \X_1 \ast \X_2 \to \Y$ is the restriction of the convolution groupoid's common projection $Q : \G (\X_1, \X_2) \to \Y$.
It has two canonical projections $\beta_i \coleq \alpha_i \circ Q: \X_1 \ast \X_2 \to \X_i$ and a distinguished connected component 
\begin{eqn}
	\X_1 \circast \X_2 \coleq ( \X_1 \ast \X_2 )^o \subset \X_1 \ast \X_2
\end{eqn}
containing the origin $o$ which we call the \dfn{convolution Riemann surface}.
\end{definition}

We summarise the maps and spaces just introduced into the following commutative diagram.
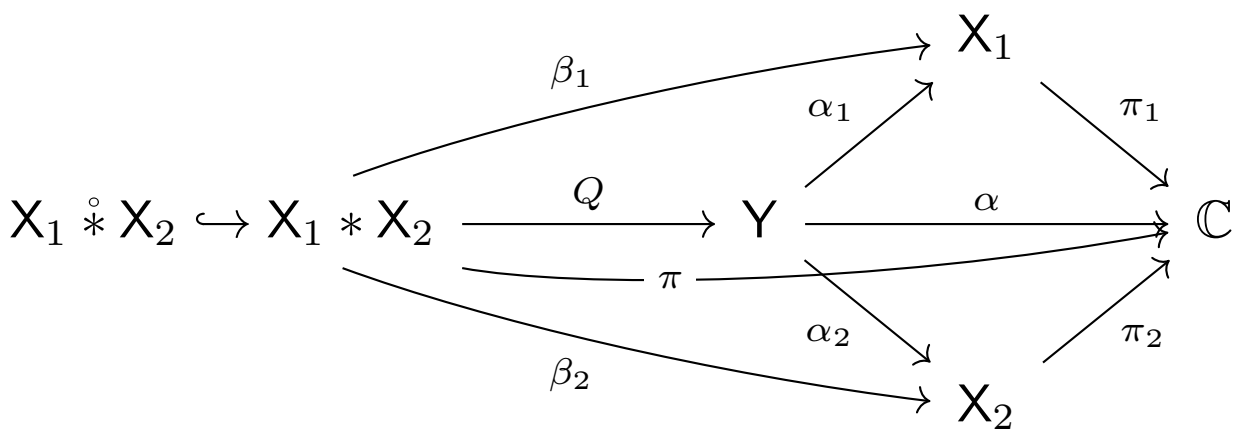
\begin{eqn}
\begin{tikzcd}
	&&& {\X_1} & \\
	{\X_1 \circast \X_2 \inj \X_1 \ast \X_2} && \Y && \CC \\
	&&& {\X_2}
	\arrow["{\pi_1}", from=1-4, to=2-5]
	\arrow["{\beta_1}", curve={height=-6pt}, from=2-1, to=1-4]
	\arrow["Q", from=2-1, to=2-3]
	\arrow["\pi"{description, pos=0.4}, curve={height=12pt}, from=2-1, to=2-5]
	\arrow["{\beta_2}"', curve={height=6pt}, from=2-1, to=3-4]
	\arrow["{\alpha_1}", from=2-3, to=1-4]
	\arrow["\alpha", from=2-3, to=2-5]
	\arrow["{\alpha_2}"', from=2-3, to=3-4]
	\arrow["{\pi_2}"', from=3-4, to=2-5]
\end{tikzcd}	
\end{eqn}

\begin{proposition}
\label{261110.104338.925}
The convolution curve $(\X_1 \ast \X_2, o, \pi)$ is indeed a pointed unramified curve over $\CC$.
In fact, the curve $\X_1 \ast \X_2$ is canonically the base change of the convolution groupoid anchor map $(s,t) : \G (\X_1, \X_2) \to \M \times_\Y \M$ along the joint section $(A,B) : \Y \to \M \times_\Y \M$; i.e., there is a canonical isomorphism
\begin{eqntag}
\label{261110.111425.598}
	\X_1 \ast \X_2 \cong \Y \times_{\M \times_\Y \M} \G (\X_1, \X_2)
\fullstop
\end{eqntag}
Consequently, the maps $Q, \beta_i, \pi$ are local biholomorphisms.
\end{proposition}

A point of the convolution curve $\X_1 \ast \X_2$ is equivalently a pair $(y, [c])$ consisting of a point $y = (x_1, x_2) \in \Y$ and a chain class $[c]$ in the fibre $\M_y$ from point $A(y)$ to point $B(y)$.
Any such chain $c$ projects to a chain in each $\X_i$: the pushforward $(p_1)_\ast c$ is a chain in $\X_1$ from $o_1$ to $x_1$, and $(p_2)_\ast c$ is a chain in $\X_2$ from $x_2$ to $o_2$.
At the distinguished origin $o = \big( (o_1,o_2), [1_O] \big)$, both pushforward chain classes are zero with prescribed coincident endpoints $o_i$ in $\X_i$.

\begin{proof}
The joint section $(A,B) : \Y \too \M \times_\Y \M$ is a holomorphic embedding.
Since every arrow of $\G = \G (\X_1,\X_2)$ lies in a single fibre of $q$, the definition of the convolution curve can be restated as
\begin{eqn}
	\X_1 \ast \X_2
	=
	(s,t)^{-1} \big( (A,B) (\Y) \big)
\fullstop
\end{eqn}
Meanwhile, the fibre product on the righthand side of \eqref{261110.111425.598} by definition consists of pairs $(y, [c])$ satisfying $s([c]) = A(y)$ and $t([c]) = B(y)$.
Since $A$ and $B$ are sections of $q$, the parameter $y$ is uniquely determined by either labelled endpoint of $c$.
Therefore, the projection onto the second factor identifies this fibre product canonically with $\X_1 \ast \X_2$.

By \autoref{261111.092813.673}, the groupoid $\G$ is a Hausdorff holomorphic Lie groupoid, hence a complex manifold.
The anchor map $(s,t)$ is a local biholomorphism.
Therefore, its inverse image of the embedded curve $(A,B)(\Y)$ is a one-dimensional complex submanifold of $\G$, and the induced map $Q$ to $\Y$ is a local biholomorphism.

Since $\alpha_i$ and $\alpha$ are local biholomorphisms, so are $\beta_i = \alpha_i \circ Q$ and $\pi = \alpha \circ Q$.
Finally, $\pi(o) = 0$, so $(\X_1 \ast \X_2, o, \pi)$ is a pointed curve over $\CC$.
\end{proof}

For any holomorphic map $h : \T \to \Y$, maps $\T \to \X_1 \ast \X_2$ above $h$ correspond to locally transported integral classes with boundary $B (h(t)) - A(h(t))$.
Indeed, such a family is precisely a lift of $(A,B) \circ h$ to the anchor in \eqref{261110.111425.598}.

\begin{example}[self-convolution of the complex plane]
\label{261111.181427.615}
Consider the standard complex plane $\CC \coleq (\CC, 0, \id)$, now regarded as a pointed curve over $\CC$.
We claim that its convolution with itself is canonically isomorphic to itself:
\begin{eqn}
	\CC \ast \CC \cong \CC
\fullstop
\end{eqn}
Its convolution groupoid $\G \cong \CC^3$ was constructed in \autoref{261111.142448.774}.
The canonical sections $A, B : \Y \to \M$ are $A(z) = (0,z)$ and $B(z) = (z,0)$, defining the two complex submanifolds of $\M \cong \CC^2$:
\begin{eqn}
	\A = \set{ (u,v) \in \CC^2 ~|~ u = 0 } \cong \CC_v
\qtext{and}
	\B = \set{ (u,v) \in \CC^2 ~|~ v = 0 } \cong \CC_u
\fullstop
\end{eqn}
Their source and target preimages in $\G \cong \CC^3$ are
\begin{eqns}
	s^{-1} (\A) &= \set{ (z,u_0,u_1) \in \CC^3 ~\big|~ u_0 = 0 } \cong \CC^2_{z,u_1}
\fullstop{,}
\\
	t^{-1} (\B) &= \set{ (z,u_0,u_1) \in \CC^3 ~\big|~ u_1 = z } \cong \CC^2_{z,u_0}
\fullstop
\end{eqns}
Therefore, the convolution curve is
\begin{eqn}
	\CC \ast \CC
	= \set{ (z,0,z) \in \CC^3 ~\big|~ z \in \CC }
	\cong \CC_z
\fullstop
\end{eqn}
The sections $A$ and $B$ agree at $z = 0$, thus distinguishing the point $O = (0,0) \in \M$ and its identity arrow $1_O = (0,0,0) \in \G$.
Under the convolution curve's parametrisation $z \mapsto (z,0,z)$, its origin is $0$, its map $Q : \CC \ast \CC \to \Y$ is $\id$, and its projection $\pi$ is $\id$.
Thus, the isomorphism $\CC \ast \CC \cong \CC$ is an isomorphism of pointed curves over $\CC$.
\end{example}

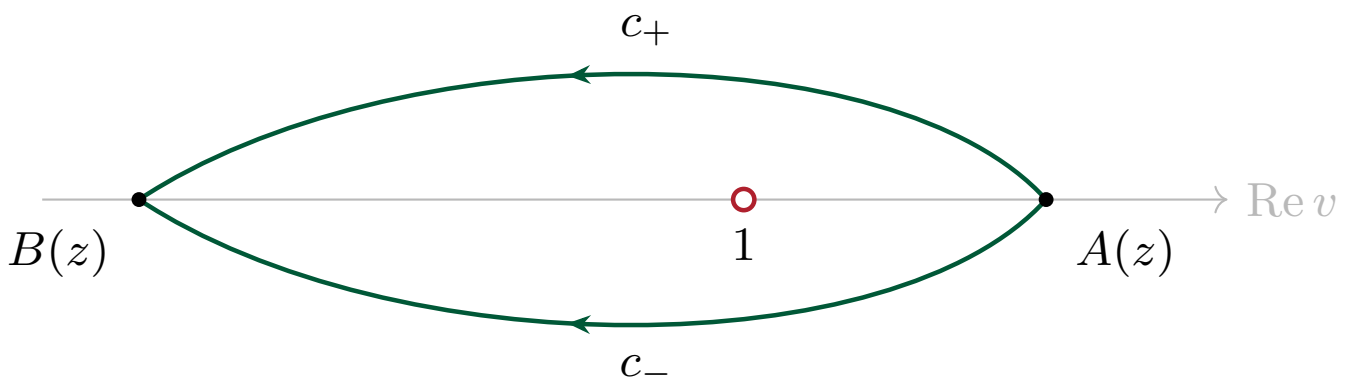
\begin{figure}[htbp]
\centering
\begin{tikzpicture}[x=4cm, y=1.35cm, font=\small]
  \draw[gray!55, thin, ->] (-0.16, 0) -- (1.80, 0) node[right] {$\Re v$};

  \draw[gc contour] (1.5, 0)
    .. controls (1.25, 0.82) and (0.42, 0.82) .. (0, 0);
  \draw[gc contour] (1.5, 0)
    .. controls (1.25, -0.82) and (0.42, -0.82) .. (0, 0);
  \node at (0.84, 0.83) {$c_+$};
  \node at (0.84, -0.84) {$c_-$};

  \draw[gc puncture] (1, 0) circle (2pt);
  \node[below=2pt] at (1, 0) {$1$};

  \fill (1.5, 0) circle (1.4pt) node[below right=2pt] {$A(z)$};
  \fill (0, 0) circle (1.4pt) node[below left=2pt] {$B(z)$};
\end{tikzpicture}
\caption{Two points of $\CC \ast (\CC \setminus \set{1})$ over $z = 3/2$.
In the $v$-coordinate, both contours run from $A(z)$ at $v = z$ to $B(z)$ at $v = 0$.
The cycle $c_+ - c_-$ winds once counterclockwise around the puncture.}
\label{261203.161030.126}
\end{figure}

\begin{example}[convolution of the complex plane and the once-punctured plane]
\label{261111.205406.979}
Continuing \autoref{261111.205029.071}, we claim that the convolution curve $\CC \ast \X$ is canonically isomorphic to the universal cover $\tilde{\X}$ of $\X = \CC \setminus \set{1}$:
\begin{eqn}
	\CC \ast \X \cong \tilde{\X}
\fullstop
\end{eqn}
To see this, first note that the origin $0$ in $\CC$ and in $\X$ selects two sections $A (z) = (z,z)$ and $B (z) = (z,0)$.
The distinguished point on $\M$ is $O = (0,0)$.
The convolution curve therefore consists of arrows $(z, z, \ell) \in \G \cong \X \times \X \times \CC$ satisfying the equation $1 - (1-z) e^\ell = 0$, or equivalently
\begin{eqn}
	\CC \ast \X
\quad:\qquad
	z = 1 - e^{-\ell}
\fullstop
\end{eqn}
Thus, $w \mapsto ( 1 - e^{-w}, 1 - e^{-w}, w )$ is a biholomorphic parametrisation of the convolution curve.
As such, $\CC \ast \X \cong (\CC, 0, \pi)$ with $\pi(w) \coleq 1 - e^{-w}$.
The origin corresponds to the identity arrow $(0,0,0)$.
This is the pointed universal cover of $\X$ based at $0$, which in this example is also its universal abelian cover because $\pi_1 (\X,0) \cong \ZZ$.
See \autoref{261203.161030.126}.
\end{example}

\subsection{The Convolution Product}
\label{261111.144512.921}

Let $(\X_1, o_1, \pi_1)$ and $(\X_2, o_2, \pi_2)$ be two pointed unramified curves over the complex plane, and let $\G = \G (\X_1, \X_2)$ be the associated convolution groupoid.
The main purpose of the convolution curve $\X_1 \ast \X_2 \subset \G$ is that it provides a natural home for a global definition of the convolution product of holomorphic functions.

\begin{definition}
\label{261110.151417.693}
The \dfn{geometric convolution product} of two global holomorphic functions $f \in \cal{O} (\X_1)$ and $g \in \cal{O} (\X_2)$ is the global holomorphic function $f \ast g$ on the convolution curve $\X_1 \ast \X_2$ defined as the restriction of the convolution central charge $Z_{f,g}$:
\begin{eqn}
	f \ast g
	\coleq Z_{f,g} \big|_{\X_1 \ast \X_2}
	\in \cal{O} ( \X_1 \ast \X_2 )
\fullstop
\end{eqn}
We use the same notation $f \ast g$ for its further restriction to the convolution Riemann surface $\X_1 \circast \X_2$.
Explicitly, at a point $(y, [c]) \in \X_1 \ast \X_2$,
\begin{eqntag}
\label{261111.192337.413}
	(f \ast g) (y, [c])
	= \int_c \omega_{f,g}
	= \int_c (f \circ p_1) (g \circ p_2) \d{(\pi_1 \circ p_1)}
\fullstop
\end{eqntag}
\end{definition}

Since the origin $o \in \X_1 \ast \X_2$ represents the zero chain class, the geometric convolution product of any $f \in \cal{O} (\X_1)$ and $g \in \cal{O} (\X_2)$ satisfies the identity $(f \ast g) (o) = 0$.
Consequently, the geometric convolution product defines a bilinear map
\begin{eqntag}
	\ast : \cal{O} (\X_1) \times \cal{O} (\X_2) \too \frak{m}_o ( \X_1 \ast \X_2 ) \subset \cal{O} ( \X_1 \ast \X_2 )
\qtext{sending}
	(f,g) \mapstoo f \ast g
\end{eqntag}
where $\frak{m}_o ( \X_1 \ast \X_2 )$ is the ideal of global holomorphic functions vanishing at the origin $o$.

\begin{example}[convolution of entire functions]
\label{261111.182232.215}
Consider the standard complex plane $\CC$, regarded as a pointed curve over $\CC$.
Its convolution groupoid $\G \cong \CC^3$ was constructed in \autoref{261111.142448.774}.
In \autoref{261111.180551.902}, we constructed the convolution central charge $Z_{f,g}$ for any two entire functions $f, g \in \cal{O} (\CC)$: it is the entire function on $\CC^3_{z,u_0,u_1}$ given by
\vspace{-2pt}
\begin{eqn}
	Z_{f,g} (z,u_0,u_1) = \int_{u_0}^{u_1} f(u) g(z-u) \d{u}
\fullstop
\vspace{-2pt}
\end{eqn}
Then in \autoref{261111.181427.615} we showed that $\CC \ast \CC \cong \CC$.
Restricting the convolution central charge to the convolution curve recovers the standard convolution product of entire functions:
\vspace{-4pt}
\begin{eqn}
	(f \ast g) (z) 
	= Z_{f,g} (z,0,z) 
	= \int_0^z f(u) g(z-u) \d{u}
	= z \int_0^1 f(tz) g((1-t)z) \d{t}
\fullstop
\vspace{-4pt}
\end{eqn}
In particular, convolution of entire functions is again entire, and it vanishes at the origin.
In \autoref{261111.193441.648} below, we compute the convolution central charge for a few specific familiar examples of entire functions.
\end{example}

More generally, the following theorem --- which is the first main result of this paper --- shows that the geometric convolution product recovers the ordinary convolution product as the germ at the origin of the convolution curve.
From this point of view, the geometric convolution $f \ast g$ is the analytic continuation of the ordinary convolution product to the convolution Riemann surface $\X_1 \circast \X_2$.

\enlargethispage{20pt}

\begin{theorem}
\label{261111.135129.369}
Let $(\X_1, o_1, \pi_1)$ and $(\X_2, o_2, \pi_2)$ be two pointed unramified curves over $\CC$, and let $\X_1 \ast \X_2$ be their convolution curve with origin $o$.
Then for any $f \in \cal{O} (\X_1)$ and $g \in \cal{O} (\X_2)$, the germ at $o$ of the geometric convolution product $f \ast g$ is precisely the ordinary convolution product of the germs of $f$ at $o_1$ and $g$ at $o_2$, expressed in the local coordinates $\pi_1$ and $\pi_2$:
\begin{eqntag}
\label{261111.192326.766}
	\widehat{f \ast g} (z) = \int_0^z \hat{f} (u) \hat{g} (z - u) \d{u}
\fullstop
\end{eqntag}
\end{theorem}

Here, the germs $\hat{f} \in \cal{O}_{\X_1, o_1} \cong \cal{O}_{\CC, 0}$ and $\hat{g} \in \cal{O}_{\X_2, o_2} \cong \cal{O}_{\CC, 0}$ are expressed in the coordinate $z$ on $\CC$ via the projections $\pi_i$ which by assumption are biholomorphisms from a neighbourhood of $o_i$ to a neighbourhood of $0$.
Similarly, the germ $\widehat{f \ast g} \in \cal{O}_{\X_1 \ast \X_2, o} \cong \cal{O}_{\CC, 0}$ is expressed in the coordinate $z$ via the projection $\pi$.

\begin{proof}
Choose a sufficiently small disc $\DD \subset \CC$ centred at $0$ and inverse branches
\begin{eqn}
	\sigma_i : \DD \too \X_i
\qtext{with}
	\pi_i \circ \sigma_i = \id_\DD
\qtext{and}
	\sigma_i(0) = o_i
\fullstop
\end{eqn}
Write $\hat{f} \coleq f \circ \sigma_1$ and $\hat{g} \coleq g \circ \sigma_2$ for local holomorphic functions on $\DD$ representing the germs of $f$ and $g$ at the origin.
For every $z \in \DD$, consider the point
\begin{eqn}
	y(z) \coleq \big( \sigma_1(z), \sigma_2 (z) \big) \in \Y
\fullstop
\end{eqn}
The map $y$ is a local inverse of $\alpha$ through $(o_1,o_2)$.
The path
\begin{eqn}
	\gamma_z (t)
	\coleq
	 \Big(y (z), \big(\sigma_1(tz), \sigma_2 ((1-t)z) \big) \Big)
\qquad
	(0 \leq t \leq 1)
\end{eqn}
lies in the fibre $\M_{y(z)}$ and joins $A(y(z))$ to $B(y(z))$.
At $z = 0$, it is the constant path at $O \in \M$.
The classes $[\gamma_z]$ give a continuous local section through the identity arrow and hence, by local injectivity of $Q$, the local branch of the convolution curve through $o \in \X_1 \ast \X_2$.
Along this path, $p_1^\ast (\d{\pi_1}) = z \d{t}$, so
\begin{eqn}
	(f \ast g) \big( y(z), [\gamma_z] \big)
	= z \int_0^1 \hat{f} (tz) \hat{g} ((1-t)z) \d{t}
	= \int_0^z \hat{f} (u) \hat{g} (z-u) \d{u}
\fullstop
\end{eqn}
This is precisely the ordinary convolution formula.
\end{proof}

\begin{remark}
\label{261110.153142.890}
Observe that the convolution central charge $Z_{f,g}$ is defined on the entire three-dimensional groupoid $\G$ and does not depend on the choice of origins $o_i \in \X_i$.
On the other hand, the convolution curve $\X_1 \ast \X_2$ and the convolution product $f \ast g$ depend on this choice.
\end{remark}

\begin{example}[the plane and a once-punctured plane]
\label{261111.210348.866}
Continuing from \autoref{261111.205406.979}, restriction of the central charge, followed by the substitution
$s \mapsto w-s$, gives
\begin{eqn}
	(f \ast g)(w)
	=
	\int_0^w f \big(e^{-s} - e^{-w}\big) g (1 - e^{-s}) e^{-s} \d{s}
\fullstop
\end{eqn}
In particular, for $g (v) = 1/(1-v)$, we find $(1 \ast g) (w) = w$.
The corresponding distinguished germ in the base coordinate $z$ is $-\log(1-z)$.
Its different continuations are represented by the different points above the same base value, related to each other by $w \mapsto w + 2\pi i k$.

For $g = 1$, instead we get $1 \ast 1 = \pi(w) = 1 - e^{-w}$.
Thus the same geometric curve supports the logarithmic primitive and the pullback of the entire base function $z$.
\end{example}

\section{Basic Properties and Examples}
\label{261113.102128.382}

For entire functions, specifying $z$ determines where to evaluate the convolution product and gives the straight segment $[0, z]$ as an integration contour.
On Riemann surfaces, the same value of $z$ may admit several pairs of endpoints, and even for fixed endpoints different homology classes of contours can give different values of the convolution product.
We begin with explicit calculations in the plane and on discs, and then examine how these choices are reflected in the fibres and connected components of the convolution curve.

\subsection{Elementary Convolution Formulas}

For the standard complex plane, an arrow of the convolution groupoid is determined by the value of $z$ and the two endpoints of the integration contour in the line $u + v = z$.
Keeping the endpoints free gives an explicit formula for the central charge $Z_{f,g}$, and setting them equal to $0$ and $z$ in the $u$-coordinate gives the convolution product $f \ast g$.
We carry out both calculations for constants, monomials, and exponentials.

\begin{example}[convolution of constants, monomials, and exponentials]
\label{261111.193441.648}
Consider the constant functions $f = g = 1$ on the complex plane.
Then
\vspace{-5pt}
\begin{eqn}
	\omega_{1,1} = \d{u}
~, \quad
	Z_{1,1} (z,u_0,u_1) = u_1 - u_0
~, \quad
	(1 \ast 1) (z) = z
~, \quad
	\d Z_{1,1} =
	\Theta_{1,1} = \d{u_1} - \d{u_0}
\fullstop
\end{eqn}
Likewise, if $f(z) = z^m$ and $g(z) = z^n$ for any $m,n \geq 0$, then $\omega_{f,g} = u^m v^n \d{u}$.
On the fibre $u + v = z$, this becomes $\omega_{f,g} = u^m (z-u)^n \d{u}$.
Then
\vspace{-5pt}
\begin{eqns}
	Z_{f,g} (z, u_0, u_1) 
	&= 
	\sum_{k = 0}^n (-1)^k \binom{n}{k} \frac{u_1^{m + k+1} - u_0^{m + k+1}}{m + k+1} z^{n-k}
\fullstop{,}
\\
	\d Z_{f,g}
	&= u_1^m (z - u_1)^n \d{u_1} - u_0^m (z - u_0)^n \d{u_0} + Z_{f, g'} (z,u_0,u_1) \d{z}
\fullstop{,}
\\
	\Theta_{f,g}
	&= u_1^m (z - u_1)^n \d{u_1} - u_0^m (z - u_0)^n \d{u_0}
\fullstop{,}
\end{eqns}
where $g'(z) = n z^{n-1}$.
Restricting $Z_{f,g}$ to the convolution curve $(z, u_0, u_1) = (z,0,z)$ recovers the familiar formula
\vspace{-5pt}
\begin{eqn}
	(z^m \ast z^n)(z) = Z_{z^m, z^n}(z,0,z) = \frac{m! n!}{(m + n+1)!} z^{m + n+1}
\fullstop
\vspace{-5pt}
\end{eqn}
For the exponential functions $f(z) = e^{az}$ and $g(z) = e^{bz}$ for $a,b \in \CC$,~ $\omega_{f,g} = e^{au + bv} \d{u}$.
This becomes $\omega_{f,g} = e^{bz} e^{(a-b)u} \d{u}$ on the fibre $u + v = z$.
Then
\begin{eqns}
	Z_{f,g} (z,u_0,u_1)
	&=
	\begin{cases}
		\displaystyle
		\frac{e^{(a-b)u_1} - e^{(a-b)u_0}}{a-b} e^{bz}
			&\qquad (a \neq b)
		\fullstop{,}
		\\
		e^{az}(u_1 - u_0),
			&\qquad (a = b)
		\fullstop{,}
	\end{cases}
\\
	\d Z_{f,g}
	&= 	 e^{a u_1 + b (z - u_1)} \d{u_1} - e^{a u_0 + b (z - u_0)} \d{u_0}
	 +  b Z_{f,g} (z, u_0, u_1) \d{z}
\fullstop{,}
\\
	\Theta_{f,g}
	&=
	 e^{a u_1 + b (z - u_1)} \d{u_1} - e^{a u_0 + b (z - u_0)} \d{u_0}
\fullstop
\end{eqns}
In particular, $\d Z_{f,g} = e^{az} \big( \d{u_1} - \d{u_0} + a (u_1 - u_0) \d{z} \big)$ when $a = b$.
Restricting $Z_{f,g}$ to the convolution curve $(z, u_0, u_1) = (z,0,z)$ again recovers the familiar formula
\begin{eqn}
	(e^{az} \ast e^{bz} )(z)
	=
	\begin{cases}
		\displaystyle
			\frac{e^{az} - e^{bz}}{a-b}
			&\qquad (a \neq b)
		\fullstop{,}
		\\[6pt]
		z e^{az}
			&\qquad (a = b)
		\fullstop
	\end{cases}
\qedhere
\end{eqn}
\end{example}

The projections $\pi_i$ are themselves global holomorphic functions on the curves $\X_i$, so we can also form their convolution $\pi_1 \ast \pi_2$ to obtain a holomorphic function on the convolution curve $\X_1 \ast \X_2$.
More generally, we can convolve their pointwise powers.
The following proposition computes these products in terms of the projection $\pi$ on the convolution curve.

\enlargethispage{20pt}

\begin{proposition}[convolution of projections]
\label{261111.195142.658}
Let $(\X_1, o_1, \pi_1)$ and $(\X_2, o_2, \pi_2)$ be any two pointed unramified curves over $\CC$.
Let $(\X_1 \ast \X_2, o, \pi)$ be their convolution product.
For any $k \geq 0$, consider the holomorphic functions $f = \pi_1^k \in \cal{O} (\X_1)$,~ $g = \pi_2^k \in \cal{O} (\X_2)$, and $\pi^k \in \cal{O} (\X_1 \ast \X_2)$ given as the pullbacks of the monomial $z^k$ along the projections $\pi_i$ or $\pi$; i.e.,
\begin{eqn}
	\pi_i^k (x_i) \coleq \big( \pi_i (x_i) \big)^k
\qqtext{and}
	\pi^k (x) \coleq \big( \pi (x) \big)^k
\fullstop
\end{eqn}
Then, for any $m, n \geq 0$, we have the following geometric convolution product formula:
\begin{eqntag}
\label{261111.200256.286}
	\pi_1^m \ast \pi_2^n = \frac{m! n!}{(m + n+1)!} \pi^{m + n+1}
\fullstop
\end{eqntag}
\end{proposition}

\begin{proof}
Put $f \coleq \pi_1^m$ and $g \coleq \pi_2^n$.
Fix a fibre over $y$, let $z = \alpha(y)$, and write $u \coleq \pi_1 \circ p_1$.
The relative convolution differential on this fibre is $\omega_{f,g} = u^m (z-u)^n \d{u}$.
If $P_z$ is a polynomial primitive of $u^m (z-u)^n$, then integration over any chain with the prescribed boundary gives $P_z(z) - P_z(0)$.
The monomial calculation in \autoref{261111.193441.648} therefore proves the identity on every connected component of the convolution curve.
\end{proof}

We will see that this identity is also a consequence of the compatibility of geometric convolution with pullback (\autoref{261113.102255.792}).

\subsection{Discs, Convergent Power Series, and Star-Shaped Domains}

We now pass from entire functions to functions given by convergent power series.
To determine where their convolution is defined, we first compute the convolution of the two discs on which the series are given.
The geometric point is that, for every $z$ in their intersection, the straight segment from $0$ to $z$ represents the unique chain class with the prescribed endpoints.

\begin{example}[discs and convergent power series]
\label{261111.162905.552}
For any radius $r > 0$, consider the disc $\DD_r \coleq \set{ |z| < r }$.
Let us regard it as a pointed curve over $\CC$ with origin $0$ and projection given by the inclusion map $\DD_r \inj \CC$.
We claim that the convolution of two discs is canonically isomorphic to the smaller of the two discs: for any $r_1, r_2 > 0$,
\begin{eqn}
	\DD_{r_1} \ast \DD_{r_2} \cong \DD_{r_1} \cap \DD_{r_2} = \DD_r
\qquad
	\text{where $r \coleq \min \set{r_1, r_2}$}
\fullstop
\end{eqn}
Indeed, we find:
\begin{eqn}
	\Y \cong \set[\big]{(z,z) ~\big|~ z \in \DD_r} \cong \DD_r
\qtext{and}
	\M \cong \set[\big]{(u,v) \in \DD_{r_1} \times \DD_{r_2} ~\big|~ u+v \in \DD_r}
\fullstop
\end{eqn}
Also, $\alpha (z) = z$,~ $q(u,v) = u + v$,~ $p_1 (u,v) = u$, and $p_2 (u,v) = v$.
For any $z \in \DD_r$, the projection onto $u$ identifies the fibre 
\begin{eqn}
	\M_z \cong \DD_{r_1} \cap (z - \DD_{r_2})
\fullstop
\end{eqn}
In the $u$-coordinate, the prescribed endpoints $0$ and $z$ are the centres of the two discs, and both lie in their convex intersection $\M_z$; in particular, it is connected and simply connected:

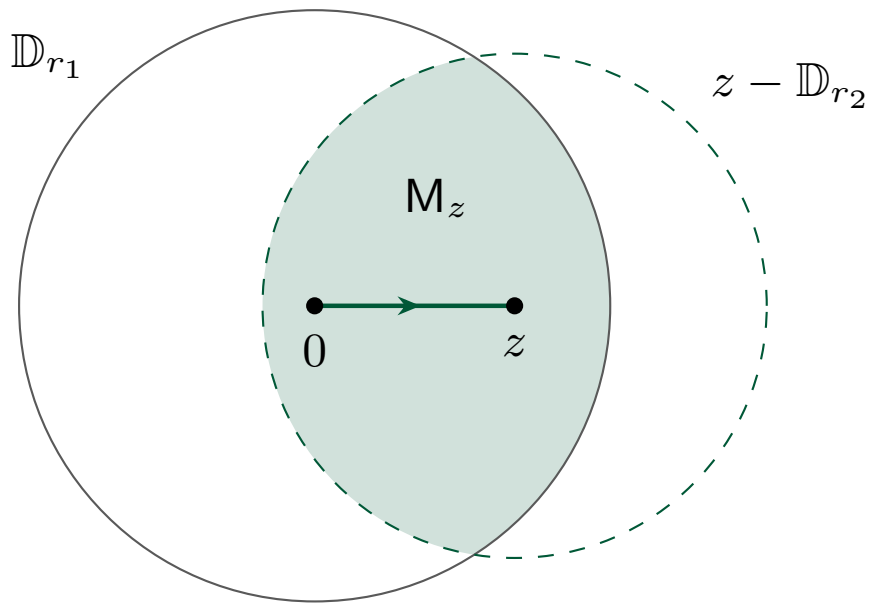
\begin{centre}
\begin{tikzpicture}[scale=1.15, font=\small]
  \coordinate (O) at (0, 0);
  \coordinate (Z) at (1.15, 0);

  \begin{scope}
    \clip (O) circle (1.70);
    \fill[gcgreen!18] (Z) circle (1.45);
  \end{scope}

  \draw[black!65] (O) circle (1.70);
  \draw[gcgreen, dashed] (Z) circle (1.45);
  \draw[gc contour] (O) -- (Z);

  \fill (O) circle (1.4pt) node[below=2pt] {$0$};
  \fill (Z) circle (1.4pt) node[below=2pt] {$z$};

  \node at (0.70, 0.62) {$\M_z$};
  \node[above left] at (-1.20, 1.20) {$\DD_{r_1}$};
  \node[above right] at (2.17, 1.03) {$z - \DD_{r_2}$};
\end{tikzpicture}
\end{centre}

Thus the convolution groupoid is again the fibrewise pair groupoid:
\begin{eqn}
	\G
	\cong
	\set[\big]{(z,u_0,u_1) ~\big|~ z \in \DD_r, ~~ u_0, u_1 \in \DD_{r_1} \cap (z - \DD_{r_2})}
\fullstop
\end{eqn}
The endpoint sections are again $A(z) = (0,z)$ and $B(z) = (z,0)$, and so
\begin{eqn}
	\DD_{r_1} \ast \DD_{r_2} = \set[\big]{(z,0,z) \in \G ~\big|~ z \in \DD_r} \cong \DD_r
\fullstop
\end{eqn}
The distinguished origin is $(0,0,0)$, and the convolution projection is $z$.

For any $f \in \cal{O} (\DD_{r_1})$ and $g \in \cal{O} (\DD_{r_2})$, we have again
\begin{eqn}
	\omega_{f,g} = f(u) g(v)\d{u}
\qtext{and}
	Z_{f,g} (z,u_0,u_1) = \int_{u_0}^{u_1} f(u) g(z-u) \d{u}
\fullstop{,}
\end{eqn}
where the integral can be taken along the straight line segment $[u_0, u_1]$ necessarily contained in the convex set $\DD_{r_1} \cap (z - \DD_{r_2})$.
Restricting the central charge to the convolution curve determines a holomorphic function on $\DD_r$:
\begin{eqn}
	(f \ast g) (z) = Z_{f,g} (z,0,z) = \int_0^z f(u) g(z-u) \d{u}
\fullstop
\end{eqn}

Suppose that $f$ and $g$ are convergent power series on their respective discs:
\begin{eqn}
	f(z) = \sum_{m = 0}^\infty a_m z^m,
\qquad
	g(z) = \sum_{n = 0}^\infty b_n z^n
\fullstop
\end{eqn}
Then termwise integration gives a formula for the convolution central charge:
\begin{eqn}
	Z_{f,g} (z, u_0, u_1)
	=
	\sum_{m, n = 0}^\infty a_m b_n
	\sum_{k = 0}^n (-1)^k \binom{n}{k} \frac{\big(u_1^{m + k+1} - u_0^{m + k+1}\big)}{m + k+1} z^{n-k}
\fullstop
\end{eqn}
The double infinite series in $m,n$ converges absolutely and locally uniformly on the groupoid $\G$.
Indeed, over a compact subset of $\G$, the integration segments remain in a compact subset of $\M$, where the two input power series converge absolutely and uniformly.
Restricting $Z_{f,g}$ to the convolution curve $\DD_r$ returns the familiar formula
\begin{eqn}
	(f \ast g)(z) = \sum_{m, n = 0}^\infty a_m b_n \frac{m! n!}{(m + n+1)!} z^{m + n+1}
\fullstop
\end{eqn}
The disc $\DD_r$ is a domain on which convergence is guaranteed, but it need not be the full disc of convergence of $(f \ast g)(z)$.
\end{example}

The main property that made the preceding example work is convexity: it gives a straight contour from $0$ to $z$ and ensures by virtue of being simply connected that its homology class is the only one with those endpoints.
This suggests that the same argument works for all convex domains.
In fact, this argument generalises to all star-shaped domains about $0$: being star-shaped supplies the straight contour, and being simply connected ensures that every component of the fibre has trivial first homology.

\begin{proposition}[convolution of star-shaped domains]
\label{261111.201034.323}
Let $\Omega_1, \Omega_2 \subset \CC$ be any two domains star-shaped about $0$.
Regard them as pointed curves over $\CC$ with origin $0$ and projections given by inclusion.
Then there is a canonical isomorphism
\begin{eqn}
	\Omega_1 \ast \Omega_2 \cong \Omega_1 \cap \Omega_2
\fullstop
\end{eqn}
Consequently, the convolution of any $f \in \cal{O} (\Omega_1)$ and $g \in \cal{O} (\Omega_2)$ is a function $f \ast g \in \cal{O} (\Omega_1 \cap \Omega_2)$ obtained by integrating along the straight line segment from $0$ to $z \in \Omega_1 \cap \Omega_2$.
\end{proposition}

\begin{proof}
As in \autoref{261111.162905.552}, we have $\Y \cong \Omega_1 \cap \Omega_2$, and the fibre over $z \in \Y$ is 
\begin{eqn}
	\M_z = \Omega_1 \cap (z - \Omega_2)
\end{eqn}
with prescribed endpoints $0$ and $z$.
The straight line segment $[0, z]$ lies in $\M_z$ because $tz \in \Omega_1$ and $(1 - t)z \in \Omega_2$ for every $0 \leq t \leq 1$.
Thus the two endpoints lie in the same connected component of $\M_z$.

Moreover, every connected component of $\M_z$ is simply connected.
Indeed, both $\Omega_1$ and $z - \Omega_2$ are simply connected planar domains, so the interior of any Jordan curve in their intersection lies in both domains and hence in the same component of their intersection as the curve.
It follows that $\H_1 (\M_z; \ZZ) = 0$.
There is therefore exactly one chain class in $\M_z$ with the prescribed boundary, namely the class of the segment $[0, z]$.
Thus $Q : \Omega_1 \ast \Omega_2 \to \Omega_1 \cap \Omega_2$ is a bijective local biholomorphism and hence an isomorphism.
Integrating the convolution differential along this segment gives the stated formula.
\end{proof}

\subsection{Convolution with \texorpdfstring{$\CC$}{ℂ} and the Universal Abelian Cover}

Convolution with the standard pointed complex plane $\CC = (\CC, 0, \id)$ has the following universal abelian covering interpretation.

\begin{theorem}
\label{261110.164901.768}
Let $(\X, o, \pi)$ be a pointed unramified curve over $\CC$, let $\X_o$ be the connected component of the origin $o$, and let $p : \tilde{\X}_o^\rm{ab} \to \X_o$ be the universal abelian cover based at the origin $o$.
Regard $\tilde{\X}_o^\rm{ab}$ as a pointed Riemann surface over $\CC$ with origin the canonical lift $\tilde{o}$ of $o$ and with projection $\tilde{\pi} \coleq \pi \circ p : \tilde{\X}_o^\rm{ab} \to \CC$.
Then there there are canonical isomorphisms of pointed curves over $\CC$,
\begin{eqntag}
\label{261113.115338.497}
	\CC \ast \X \cong \tilde{\X}_o^\rm{ab} \times \H_1 (\X \setminus \X_o; \ZZ)
\qqtext{and}
	\CC \circast \X \cong \tilde{\X}_o^\rm{ab}
\fullstop
\end{eqntag}
In particular, if $\X$ is connected, hence a Riemann surface so that $\X_o = \X$ and $\tilde{\X}_o^\rm{ab} = \tilde{\X}^\rm{ab}$, then there is a canonical isomorphism of pointed curves over $\CC$,
\begin{eqntag}
\label{261110.154624.753}
	\CC \ast \X \cong \tilde{\X}^\rm{ab}
\fullstop
\end{eqntag}
Thus, if $\X$ is connected and simply connected, then $\CC \ast \X \cong \X$.
\end{theorem}

\begin{proof}
Projection onto the second factor identifies the fibre product $\Y = \CC \times_\CC \X$ with $\X$, with inverse given by $x \mapsto (\pi(x), x)$.
The corresponding total space $\M$ is identified with $\X \times \X$: the point $\big( (\pi(x), x), (u, x') \big) \in \M$ is uniquely determined by $(x, x')$ because its defining equation gives $u = \pi(x) - \pi(x')$.
In these coordinates, $q(x, x') = x$ and the endpoint sections are
\begin{eqn}
	A(x) = (x, x)
~, \qquad
	B(x) = (x, o)
\fullstop
\end{eqn}
Thus $Q^{-1}(x)$ is the set of chain classes in $\X$ from $x$ to $o$, and it is empty unless $x \in \X_o$.
Negation identifies the union of these fibres with the source fibre $s_{\rm{H}}^{-1} (o)$ in $\rm{H}_1 (\X)$, with projection to $\X_o$ given by the target map.
By \autoref{261124.165132.066}, this source fibre is canonically $\tilde{\X}_o^\rm{ab} \times \H_1 (\X \setminus \X_o; \ZZ)$, and the identity arrow belongs to the component indexed by zero.
\end{proof}

This theorem shows that the complex plane is \textit{not} a unit for the geometric convolution product.
Similarly, the following result shows that convolution with the constant function $1 \in \cal{O} (\CC)$ is \textit{not} a unit for the convolution product of holomorphic functions.
Instead, the convolution with the complex plane yields the universal abelian cover and the convolution with the constant function $1$ yields the normalised primitive on the universal abelian cover.

\begin{corollary}
\label{261125.143506.327}
Let $(\X, o, \pi)$ be a pointed unramified curve over $\CC$, let $\X_o$ be the connected component of the origin $o$, and let $p : \tilde{\X}_o^\rm{ab} \to \X_o$ be the universal abelian cover based at $o$.
For any $f \in \cal{O} (\X)$, the restriction 
\begin{eqn}
	F \coleq 1 \ast f \big|_{\tilde{\X}^\rm{ab}_o} \in \cal{O} (\tilde{\X}^\rm{ab}_o)
\end{eqn}
of the convolution product $1 \ast f \in \cal{O} (\CC \ast \X)$ to the connected component of the origin is the global normalised primitive of the differential $f \d{\pi} \in \H^0 (\X, \Omega^1_\X)$ on the universal abelian cover:
\begin{eqn}
	F ([c]) = (1 \ast f) ([c]) = \int_c f \d{\pi}
\qqtext{where}
	\del c = \big[ p ([c]) \big] - [o]
\fullstop
\end{eqn}
Thus, $\d{F} = p^\ast (f \d{\pi})$ and $F (\tilde{o}) = 0$.
\end{corollary}

\begin{example}[exponential cover convolved with $\CC$]
\label{261113.121005.021}
Consider the pointed unramified curves
\begin{eqn}
	(\X_1, o_1, \pi_1) \coleq (\CC, 0, w \mapsto e^w - 1)
\qtext{and}
	(\X_2, o_2, \pi_2) \coleq (\CC, 0, \id)
\fullstop{,}
\end{eqn}
with holomorphic functions $f(w) \coleq w$ and $g(z) \coleq 1$.
Write $F \coleq f \ast g$.
The fibre product over $\CC$ is canonically identified with the $u$-plane by
\begin{eqn}
	u \mapsto (u, e^u - 1)
\fullstop
\end{eqn}
Under this identification, its common projection is $\alpha(u) = e^u - 1$, and the fibre is
\begin{eqn}
	\M_u \cong \set[\big]{(w,z) \in \CC^2 ~\big|~ e^w - 1 + z = e^u - 1}
\fullstop
\end{eqn}
Projection onto $w$ identifies this fibre with $\CC$; the second coordinate $z$ is uniquely determined by $z = e^u - e^w$.
The two distinguished points become $A(u) = 0$ and $B(u) = u$.
Since the fibre is a copy of $\CC$, there is exactly one chain class between the two distinguished points.
Consequently, $Q : \X_1 \ast \X_2 \to \Y$ is a biholomorphism and
\begin{eqn}
	\X_1 \ast \X_2 \cong \CC,
\qquad
	o = 0,
\qquad
	\pi(u) = e^u - 1
\fullstop
\end{eqn}
In particular, the projection realises $\X_1 \ast \X_2$ as the pointed universal cover of $\CC \setminus \set{-1}$.

The restriction of the relative convolution form to $\M_u$ is $we^w \d{w}$.
Thus
\begin{eqn}
	F(u)
	= \int_0^u we^w \d{w}
	= \big[(w-1)e^w\big]_0^u
	= (u-1)e^u + 1
\fullstop
\end{eqn}
This is an entire function on the convolution curve.
Near its distinguished origin, the base coordinate $z = e^u - 1$ gives $u = \log(1+z)$ with $\log(1) = 0$.
The corresponding ordinary convolution germ is therefore
\begin{eqn}
	\hat{F}(z)
	= (1+z)\log(1+z) - z
	= \int_0^z\log(1+w) \d{w}
\fullstop
\end{eqn}
Analytic continuation once positively around $z = -1$ changes this expression by $2\pi i(1+z)$.
Thus the germ has logarithmic branching at $-1$, although $F$ is globally holomorphic on $\X_1 \ast \X_2$.
The projection itself has a logarithmic inverse singularity over $-1$.
\end{example}

\subsection{Fibres of the Convolution Curve}

Recall that the projection $\pi : \X_1 \ast \X_2 \to \CC$ is defined as the composition $\pi = \alpha \circ Q$ where $Q : \X_1 \ast \X_2 \to \Y$ is the restriction of the convolution groupoid's common projection $Q = q \circ s = q \circ t$.
Thus, the fibres of $\pi$ can be described concretely in terms of the fibres of $\alpha$ and $Q$: for all $z \in \CC$,
\begin{eqn}
	\pi^{-1} (z)
	\cong
	\Coprod_{y \in \alpha^{-1}(z)} Q^{-1} (y)
\fullstop
\end{eqn}
The next proposition completes this expression by giving a description of the fibres of $Q$ in terms of homology of the fibres of $q : \M \to \Y$.

\begin{proposition}[fibres of the convolution curve]
\label{261112.104315.743}
For every $y \in \Y$, the fibre of $\X_1 \ast \X_2$ over $y$ is canonically the set of all fixed-endpoint chain classes in the fibre $\M_y$ from $A(y)$ to $B(y)$; i.e., there is a canonical identification
\begin{eqn}
	Q^{-1} (y) \cong \rm{H}_1 (\M_y) \big( A(y), B(y) \big)
\fullstop
\end{eqn}
Thus $Q^{-1} (y)$ is empty if and only if $A(y)$ and $B(y)$ belong to different connected components of $\M_y$.
If it is nonempty, it is canonically a torsor for the first homology group $\H_1 (\M_y; \ZZ )$:
\begin{eqn}
	Q^{-1} (y) = \emptyset
\qqtext{or}
	Q^{-1} (y) \simeq \H_1 (\M_y; \ZZ )
\fullstop
\end{eqn}
In particular, every fibre of $Q$ is either empty, a singleton, or countably infinite.
\end{proposition}

\begin{proof}
The identification is the definition of the anchor base change.
The boundary $[B (y)] - [A (y)]$ is a boundary of a finite $1$-chain exactly when it vanishes in $\H_0 (\M_y; \ZZ)$, which happens if and only if $A(y)$ and $B(y)$ belong to the same connected component of $\M_y$.
If $[c_0]$ is one class with this boundary, subtraction gives a bijection
\begin{eqn}
	Q^{-1} (p) \too \H_1 (\M_p; \ZZ)
\qtext{sending}
	[c] \mapstoo [c - c_0]
\fullstop
\end{eqn}
Thus addition is free and transitive.
The action is canonical, although this identification depends on $[c_0]$.
Every component of the Stein fibre is a noncompact Riemann surface, with first homology group being free abelian on at most countably many generators.
The direct sum over all fibre components has the same property.
It is therefore either zero or countably infinite.
\end{proof}

\begin{corollary}[comparison of convolution branches]
\label{261204.155057.092}
Let $f \in \cal{O} (\X_1)$ and $g \in \cal{O} (\X_2)$, and fix $y \in \Y$.
Suppose $c_0, c \in \X_1 \ast \X_2$ lie over the same endpoint pair $y$.
Then their difference $c - c_0$ is a class in $\H_1 (\M_y; \ZZ)$, and
\begin{eqn}
	(f \ast g)(c)
	= (f \ast g)(c_0) + \int_{c - c_0} \omega_{f,g}
\fullstop
\end{eqn}
As $c$ ranges over $Q^{-1}(y)$, the values of the convolution product therefore form the translate by $(f \ast g) (c_0)$ of the period group of $\omega_{f,g}$ on $\M_y$.
\end{corollary}

\begin{proof}
Both classes have boundary $[B(y)] - [A(y)]$, so their difference is a closed class.
The formula follows by integrating $\omega_{f,g}$.
Every class in $\H_1 (\M_y; \ZZ)$ occurs as such a difference because adding any closed class to $c_0$ preserves its boundary.
\end{proof}

The same formula compares the germs of the two branches.
Indeed, let $c_0(v)$ and $c(v)$ be the local sections of $Q$ through $c_0$ and $c$ over a common disc about $y$.
Then the difference of the two branches at $v$ is the period of $\omega_{f,g}$ over the closed class $c(v) - c_0(v)$ in $\M_v$.
Thus the two branches define the same germ precisely when this period vanishes identically near $y$.

\subsection{Connected Components and the Convolution Curve}

How much of the convolution curve is determined by the connected components containing the two origins?
For a point of $\X_1 \ast \X_2$ lying over $y = (x_1, x_2)$, each $x_i$ necessarily belongs to the component of $o_i$.
A chain with the prescribed endpoints can nevertheless contain a cycle supported outside the product of these two components.

\begin{proposition}[connected components and geometric convolution]
\label{261112.162641.352}
Let $\X_i^\circ \subset \X_i$ denote the connected component of the origin $o_i$.
Then the canonical projections $\beta_i : \X_1 \ast \X_2 \to \X_i$ take values in $\X_i^\circ$; equivalently, 
\begin{eqn}
	Q (\X_1 \ast  \X_2) \subset \X_1^\circ \times_{\CC} \X_2^\circ
\fullstop
\end{eqn}
Furthermore, the inclusion maps $\X_i^\circ \inj \X_i$ induce an injective open and closed holomorphic map
\begin{eqn}
	\X_1^ \circ \ast \X_2^ \circ \injj \X_1 \ast \X_2
\fullstop
\end{eqn}
Its image consists precisely of the points of $\X_1 \ast \X_2$ whose chain classes admit representatives supported entirely in $\X_1^\circ \times \X_2^\circ$.
It need not be surjective but it induces a canonical isomorphism on the distinguished connected components:
\begin{eqn}
	\X_1^\circ \circast \X_2^\circ \cong \X_1 \circast \X_2
\fullstop
\end{eqn}
\end{proposition}

\begin{proof}
An admissible chain has boundary $[(x_1,o_2)]-[(o_1,x_2)]$ in the addition fibre.
Projecting its boundary to $\H_0 (\X_i; \ZZ)$ shows that $x_i$ and $o_i$ lie in the same input component.
The total addition fibre splits as a disjoint union according to the two input components of its coordinates.
The chain part in the component pair $\X_1^ \circ \times \X_2^ \circ $ has the prescribed boundary; every other part is closed.
The homology group is the direct sum of the groups of these disjoint open and closed pieces.
Hence inclusion is injective on fixed-boundary classes, with the stated image.
The map is open and holomorphic in the anchor charts, where it is the identity on endpoint coordinates.
To prove closedness, decompose the total addition family according to the two fixed input-component labels.
These pieces are open and closed Stein submanifolds.
A relative holomorphic differential on any piece outside the origin pair extends by zero to the rest of the family.
Its integral vanishes on the image under consideration.
Conversely, suppose the chain has a nonzero homology class on one of the other pieces.
Because the first homology of the fibre is free abelian, we can prescribe a period which is nonzero on this class.
By \autoref{261117.164923.473}, a holomorphic one-form on the fibre realises these periods, and Cartan's Theorem~B extends it to a relative holomorphic one-form on the Stein piece.
The image is therefore the intersection of the zero sets of these holomorphic integration functions, and is closed.
Its component containing the distinguished origin is exactly the distinguished component of the full curve, proving the last assertion.
\end{proof}

\begin{figure}[htbp]
\centering
\begin{tikzpicture}[font=\small]
  \node at (0, 1.27) {$\CC$};
  \node at (4.6, 1.27) {$\CC \setminus \set{1}$};
  \filldraw[gc component] (0, 0) ellipse (1.9cm and 0.95cm);
  \filldraw[gc component] (4.6, 0) ellipse (1.9cm and 0.95cm);

  \draw[gc contour] (-1.18, -0.10)
    .. controls (-0.52, 0.58) and (0.48, 0.58) .. (1.18, -0.10);
  \fill (-1.18, -0.10) circle (1.4pt) node[below=2pt] {$A(y)$};
  \fill (1.18, -0.10) circle (1.4pt) node[below=2pt] {$B(y)$};
  \node at (0, 0.66) {$c$};

  \draw[gc contour] (5.29, 0) arc (0:360:0.69cm and 0.49cm);
  \draw[gc puncture] (4.6, 0) circle (2pt);
  \node[above right] at (5.12, 0.30) {$\gamma$};

  \node at (2.3, -1.45)
    {$[c + n\gamma] \in Q^{-1} (y), \qquad n \in \ZZ$};
\end{tikzpicture}
\caption{A chain in the disconnected fibre $\M_y = \CC \sqcup (\CC \setminus \set{1})$.
The path $c$ joins the prescribed endpoints in one component, and the cycle $\gamma$ winds around the puncture in the other.
Each integer $n$ gives a distinct point of the convolution curve over $y$.}
\label{261203.161325.971}
\end{figure}
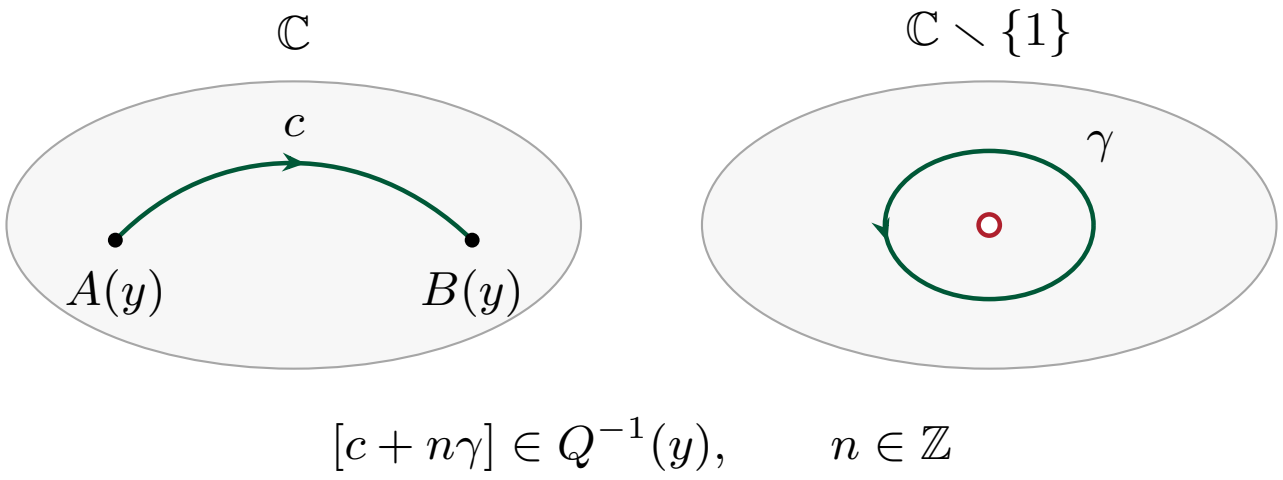

\begin{example}[a cycle away from the origins]
\label{261125.131706.500}
Let
\begin{eqn}
	\X_1 = \CC \sqcup (\CC \setminus \set{1}),
\qquad
	\X_2 = \CC,
\end{eqn}
with inclusion projections and origins in the first components.
The addition fibre is the disjoint union $\CC \sqcup (\CC \setminus \set{1})$.
Its endpoint component is $\CC$, but its first homology is $\ZZ$.
Consequently,
\begin{eqn}
	\X_1 \ast \X_2 \cong \CC \times \ZZ,
\qquad
	\X_1^ \circ \ast \X_2 \cong \CC
\fullstop
\end{eqn}
The component containing the endpoints is the copy of $\CC$, and the punctured component contributes $\ZZ$ to the first homology of the full fibre.
See \autoref{261203.161325.971}.
\end{example}

\begin{example}[Connected inputs with disconnected convolution]
\label{261112.164427.836}
Let
\begin{eqn}
	\S \coleq (\CC, 0, \pi_\S)
\qtext{where}
	\pi_\S(w) \coleq e^w - 1
\fullstop
\end{eqn}
The underlying curve is connected and simply connected, and $\pi'_\S(w) = e^w$ never vanishes.
Nevertheless, $\S \ast \S$ has infinitely many connected components.

Indeed, its fibre product over $\CC$ is
\begin{eqn}
	\Y
	= \set[\big]{(u,v) \in \CC^2 ~\big|~ e^u = e^v}
	= \coprod_{k \in \ZZ}\Y_k
\fullstop{,}
\end{eqn}
where
\begin{eqn}
	\Y_k \coleq \set[\big]{(u, u+2\pi i k) ~\big|~ u \in \CC}
\fullstop
\end{eqn}
Each $\Y_k$ is a connected component of $\Y$.
We claim that $Q^{-1}(\Y_k)$ is nonempty for every $k$.
At the point $p_k \coleq (0, 2\pi i k) \in \Y_k$, the fibre is
\begin{eqn}
	\M_{p_k} \cong \set[\big]{(w_1,w_2) \in \CC^2 ~\big|~ e^{w_1} + e^{w_2} = 2}
\fullstop
\end{eqn}
Suppressing the fixed base parameter, its distinguished endpoints are $(0, 2\pi i k)$ and $(0,0)$.
They are joined by the path
\begin{eqn}
	\gamma_k (t)
	 \coleq 
	\big(\op{Log}\big(2 - e^{2\pi i k (1-t)}\big), \,2\pi i k (1-t)\big)
\qquad(0 \leq t \leq 1)
\fullstop
\end{eqn}
The principal logarithm is defined along this path because
\begin{eqn}
	\op{Re}\big(2 - e^{2\pi i k (1-t)}\big) \geq 1
\fullstop
\end{eqn}
The coordinate functions of $\gamma_k$ satisfy $e^{w_1} + e^{w_2} = 2$ and have the required endpoints.
The chain class $[\gamma_k]$ therefore gives a point above $p_k$.

Thus the inverse images $Q^{-1}(\Y_k)$ are pairwise disjoint nonempty open and closed subsets of $\S \ast \S$.
There are infinitely many such subsets, so the convolution curve has infinitely many connected components.
\end{example}

\section{Structural Properties of Geometric Convolution}
\label{261110.172646.519}

Let $(\X_1, o_1, \pi_1)$ and $(\X_2, o_2, \pi_2)$ be any two pointed unramified curves over $\CC$.
Let $\G \rightrightarrows \M \to \Y$ be their convolution groupoid, and let $(\X_1 \ast \X_2, o, \pi)$ be their convolution curve.
For every $y \in \Y$, the restriction of $\G$ to the fibre $\M_y$ is its first homology groupoid $\G (y) \coleq \rm{H}_1 (\M_y)$.

\subsection{Functoriality}

Let $\mathbf{Gpd}$ denote the category of holomorphic Lie groupoids and holomorphic functors.

\begin{theorem}[functoriality of the convolution groupoid]
\label{261130.110201.101}
The convolution groupoid construction defines a symmetric bifunctor
\begin{eqn}
	\G : \mathbf{Curve}_\CC^\rm{ur} \times \mathbf{Curve}_\CC^\rm{ur} \too \mathbf{Gpd}
\qtext{sending}
	(\X_1, \X_2) \mapstoo \G (\X_1, \X_2)
\fullstop
\end{eqn}
Explicitly, a pair of morphisms $h_i : \X'_i \to \X_i$ induces a canonical holomorphic functor
\begin{eqn}
	H : \G (\X'_1, \X'_2) \too \G (\X_1, \X_2)
\qqtext{such that}
	H^\ast Z_{f,g} = Z_{h_1^\ast f, h_2^\ast g}
\end{eqn}
for all $f \in \cal{O} (\X_1)$ and $g \in \cal{O} (\X_2)$.
The symmetry is given by a natural isomorphism of holomorphic Lie groupoids
\begin{eqn}
	\sigma : \G (\X_1, \X_2) \too \G (\X_2, \X_1)
\qqtext{such that}
	\sigma^\ast Z_{g,f} = - Z_{f,g}
\fullstop{,}
\end{eqn}
for all $f \in \cal{O} (\X_1)$ and all $g \in \cal{O} (\X_2)$.
Composing $\sigma$ with groupoid inversion gives a natural anti-isomorphism $\tau$ satisfying $\tau^\ast Z_{g,f} = Z_{f,g}$.
\end{theorem}

\begin{proof}
Write $h_0 : \Y' \to \Y$ for the map induced by $(h_1,h_2)$ on the fibre products, and let $h : \M' \to \M$ be given by
\begin{eqn}
	h \big(y', (u'_1, u'_2) \big)
	\coleq
	\Big( h_0 (y') , \big(h_1 (u'_1), h_2 (u'_2)\big) \Big)
\fullstop
\end{eqn}
Since $\pi_i \circ h_i = \pi'_i$, the map $h$ sends the fibre over $y'$ into the fibre over $h_0(y')$.
On objects, $H$ is $h$, and on arrows it sends $[c']$ to $[h_\ast c']$.
Pushforward respects boundaries, addition of chains, and local continuation of chain classes, so it defines a holomorphic functor.
Functoriality follows from functoriality of pushforward, and the identity for the central charges follows by integrating $h^\ast \omega_{f,g} = \omega_{h_1^\ast f, \,h_2^\ast g}$.

Each $h_i$ is a local biholomorphism over $\CC$, so its local inverses induce local inverses for $h$ and for the map $\M' \times_{\Y'} \M' \to \M \times_\Y \M$ on pairs of endpoints.
Since the anchor maps are local biholomorphisms and $H$ commutes with the anchors, $H$ is also a local biholomorphism on arrows.

Let $i$ be the map on objects induced by interchanging the two factors in both $\Y$ and $\X_1 \times \X_2$.
On arrows, factor interchange and its composition with inversion are given by
\begin{eqn}
	\sigma ([c]) = [i_\ast c]
\qqtext{and}
	\tau ([c]) = [- i_\ast c]
\fullstop
\end{eqn}
Factor interchange is natural in the two curves, and interchanging the factors twice gives the identity.
On each fibre of $q$ we have $p_1^\ast \d{\pi_1} + p_2^\ast \d{\pi_2} = 0$, so $i^\ast \omega_{g,f} = -\omega_{f,g}$ as relative one-forms.
Integration gives $\sigma^\ast Z_{g,f} = -Z_{f,g}$, and reversing the chain gives $\tau^\ast Z_{g,f} = Z_{f,g}$.
\end{proof}

\begin{corollary}[functoriality of the convolution product]
\label{261110.155524.109}
The geometric convolution product defines a symmetric bifunctor
\begin{eqntag}
\label{261110.155946.720}
	\ast : \mathbf{Curve}_\CC^{\ast, \rm{ur}} \times \mathbf{Curve}_\CC^{\ast, \rm{ur}} \too \mathbf{Curve}_\CC^{\ast, \rm{ur}}
\qtext{sending}
	(\X_1, \X_2) \mapstoo \X_1 \ast \X_2
\fullstop
\end{eqntag}
Explicitly, a pair of morphisms $h_i : \X'_i \to \X_i$, $i = 1,2$, induces a canonical morphism 
\begin{eqn}
	h : \X'_1 \ast \X'_2 \too \X_1 \ast \X_2
\qqtext{such that}
	h^\ast (f \ast g) = (h_1^\ast f) \ast (h_2^\ast g)
\fullstop{,}
\end{eqn}
for all $f \in \cal{O} (\X_1)$ and all $g \in \cal{O} (\X_2)$.
The symmetry is given by a natural isomorphism
\begin{eqntag}
\label{261110.164542.522}
	\tau : \X_2 \ast \X_1 \iso \X_1 \ast \X_2
\qqtext{such that}
	g \ast f = \tau^\ast (f \ast g)
\fullstop{,}
\end{eqntag}
for all $f \in \cal{O} (\X_1)$ and all $g \in \cal{O} (\X_2)$.
Finally, restricting to the connected component of the origin, the geometric convolution product defines a symmetric bifunctor
\begin{eqntag}
\label{261113.125547.068}
	\circast : \mathbf{Riem}_\CC^{\ast, \rm{ur}} \times \mathbf{Riem}_\CC^{\ast, \rm{ur}} \too \mathbf{Riem}_\CC^{\ast, \rm{ur}}
\qtext{sending}
	(\X_1, \X_2) \mapstoo \X_1 \circast \X_2
\fullstop
\end{eqntag}
\end{corollary}

\begin{proof}
Let $H$ be the functor induced by $(h_1,h_2)$ in \autoref{261130.110201.101}, with maps $h : \M' \to \M$ on objects and $h_0 : \Y' \to \Y$ on the base.
Since each $h_i$ preserves the origin, we have
\begin{eqn}
	h \circ A' = A \circ h_0
\qqtext{and}
	h \circ B' = B \circ h_0
\fullstop
\end{eqn}
Thus $H$ restricts to a morphism $h_1 \ast h_2$ of convolution curves over $\CC$ and carries the distinguished identity arrow to the distinguished identity arrow.
Functoriality and the pullback identity follow by restricting the corresponding assertions of \autoref{261130.110201.101}.

Factor interchange exchanges the endpoint sections, and inversion restores their order.
Hence the anti-isomorphism $\tau$ of \autoref{261130.110201.101}, applied to the pair $(\X_2, \X_1)$, restricts to the stated natural isomorphism of pointed curves.
Restricting the identity for the central charges gives $\tau^\ast (f \ast g) = g \ast f$.
Finally, both the induced morphisms and the symmetry preserve the origins, so they restrict to the connected components containing them.
\end{proof}

\subsection{Pullbacks, Change of Origin, and Associativity}

The formula for the convolution of powers of the projections in \autoref{261111.195142.658} was obtained by integrating a polynomial on each fibre.
Functoriality explains why the planar formula holds on the whole convolution curve and gives the same conclusion for pullbacks of arbitrary entire functions.

\begin{corollary}[convolution commutes with pullback]
\label{261113.102255.792}
Let $(\X_1, o_1, \pi_1)$ and $(\X_2, o_2, \pi_2)$ be any pointed unramified curves over $\CC$, and let $(\X_1 \ast \X_2, o, \pi)$ be their convolution.
Let $f, g \in \cal{O} (\CC)$ be any pair of entire functions, and consider their pullbacks to global holomorphic functions $\pi_1^\ast f = f \circ \pi_1 \in \cal{O} (\X_1)$ and $\pi_2^\ast g = g \circ \pi_2 \in \cal{O} (\X_2)$.
Then the convolution product of their pullbacks is the pullback of their convolution:
\begin{eqn}
	(\pi_1^\ast f) \ast (\pi_2^\ast g) = \pi^\ast (f \ast g)
\fullstop
\end{eqn}
\end{corollary}

Observe that if we take $f (z) = z^m$ and $g (z) = z^n$, then this proposition recovers the projection-power identities of \autoref{261111.195142.658}.

\begin{proof}
Apply \autoref{261110.155524.109} to the pointed morphisms $\pi_i : \X_i \to \CC$.
Under the canonical identification $\CC \ast \CC \cong \CC$, the induced morphism $\pi_1 \ast \pi_2$ is the convolution projection $\pi$, since the unique point of the plane convolution above $z$ corresponds to $z$.
The pullback identity in \autoref{261110.155524.109} gives the assertion on the convolution curve.
\end{proof}

\begin{corollary}
\label{261113.153418.056}
For any pair of morphisms $h_i : \X'_i \to \X_i$ of pointed unramified curves over $\CC$, the induced morphism
\begin{eqn}
	h : \X'_1 \ast \X'_2 \too \X_1 \ast \X_2
\end{eqn}
is a local biholomorphism.
\end{corollary}

\begin{proof}
By \autoref{261110.155524.109}, $h$ is a morphism of unramified curves over $\CC$, and every such morphism is a local biholomorphism.
\end{proof}

\begin{example}
\label{261125.150018.493}
The local biholomorphism $h : \X'_1 \ast \X'_2 \too \X_1 \ast \X_2$ from \autoref{261113.153418.056} need not be injective or an isomorphism.
For example, take $\X_1 = \X'_1 = \CC$ with $h_1 = \id$ and $\X_2 = \X \coleq \CC \setminus \set{1, 2}$ with $h_2 : \X'_2 = \tilde{\X} \to \X$ the universal cover based at the origin.
Then \autoref{261110.164901.768} gives $\X_1 \ast \X_2 = \CC \ast \X \cong \tilde{\X}^\rm{ab}$ whereas $\X'_1 \ast \X'_2 = \CC \ast \tilde{\X} \cong \tilde{\X}$.
Under these identifications, the map $h$ is the canonical covering map $\tilde{\X} \to \tilde{\X}^\rm{ab}$.
This covering map is not injective because $\pi_1 (\X, 0)$ is the free group on two generators and its commutator subgroup is nontrivial.
\end{example}

\begin{proposition}[dependence on the origin]
\label{261113.144219.899}
Let $(\X_1, \pi_1)$ and $(\X_2, \pi_2)$ be a pair of unramified curves over $\CC$.
For each $i = 1,2$, let $o_i, o'_i \in \X_i$ be two choices of origin and suppose there is an isomorphism $\phi_i : (\X_i, \pi_i) \to (\X_i, \pi_i)$ such that $o'_i = \phi_i (o_i)$.
Let $\X_1 \ast \X_2$ and $\X_1 \ast' \X_2$ denote the convolution products of $(\X_1, \pi_1)$ and $(\X_2, \pi_2)$ using the origins $(o_1, o_2)$ and $(o'_1, o'_2)$, respectively.
Then there is a canonical isomorphism of pointed curves over $\CC$:
\begin{eqn}
	\phi : \X_1 \ast \X_2 \iso \X_1 \ast' \X_2
\fullstop
\end{eqn}
Moreover, if $Q : \X_1 \ast \X_2 \to \Y$ and $Q' : \X_1 \ast' \X_2 \to \Y$ are the two canonical projections, and $\phi_{12} : \Y \to \Y$ is the automorphism given by $\phi_{12} (u,v) = \big( \phi_1 (u), \phi_2 (v) \big)$, then $\phi$ fits into the following commutative diagram:
\begin{eqn}
\begin{tikzcd}
	\X_1 \ast \X_2
&	\X_1 \ast' \X_2
\\
	\Y
&	\Y
\arrow[from=1-1, to=1-2, "\phi"]
\arrow[from=1-1, to=2-1, "Q"']
\arrow[from=1-2, to=2-2, "Q'"]
\arrow[from=2-1, to=2-2, "\phi_{12}"']
\fullstop
\end{tikzcd}
\end{eqn}
This square is cartesian.
More precisely, let $\iota : \X_1 \ast \X_2 \inj \G$ and $\iota' : \X_1 \ast' \X_2 \inj \G$ be the two inclusions, and let $\Phi : \G \to \G$ be the automorphism induced by $(\phi_1, \phi_2)$.
Then $\phi$ is the unique holomorphic map satisfying $\iota' \circ \phi = \Phi \circ \iota$.
Lastly, it satisfies the following identity for all $f \in \cal{O} (\X_1)$ and $g \in \cal{O} (\X_2)$:
\begin{eqn}
	\phi^\ast (f \ast' g) = ( \phi^\ast_1 f ) \ast (\phi^\ast_2 g)
\fullstop
\end{eqn}
\end{proposition}

\begin{proof}
Each $\phi_i$ preserves $\pi_i$ by definition of a morphism over $\CC$.
Thus $(\phi_1, \phi_2)$ induces automorphisms $\phi_{12}$ of $\Y$ and $\phi_\M$ of $\M$, and pushforward of chain classes gives the corresponding automorphism $\Phi$ of $\G$.
Let $A,B$ and $A', B'$ be the endpoint sections determined by the two choices of origins.
Then $\phi_\M \circ A = A' \circ \phi_{12}$ and $\phi_\M \circ B = B' \circ \phi_{12}$.
By the universal property of the fibre product in \eqref{261110.111425.598}, the maps $\phi_{12} \circ Q$ and $\Phi \circ \iota$ induce a unique map $\phi : \X_1 \ast \X_2 \to \X_1 \ast' \X_2$ with the stated properties.
Applying the same construction to $(\phi_1^{-1}, \phi_2^{-1})$ gives its inverse, and $\Phi$ carries the identity arrow at the old origin to the identity arrow at the new origin.
The displayed square is cartesian since both horizontal maps are isomorphisms.
Finally, the pullback identity follows from \autoref{261110.155524.109}.
\end{proof}

There is also a comparison over the identity map of $\Y$ which follows directly from the groupoid law.
Indeed, the convolution central charge $Z_{f,g}$ is independent of the origins.
Changing the origins changes only the prescribed boundary of a chain in $\M_y$, from $[B(y)] - [A(y)]$ to $[B'(y)] - [A'(y)]$.

\begin{remark}[change of origins over $\Y$]
Let $\U \subset \Y$ be open, and suppose that we have holomorphic families of arrows
\begin{eqn}
	a(y) : A'(y) \too A(y)
\qqtext{and}
	b(y) : B(y) \too B'(y)
\qquad
	(y \in \U)
\fullstop
\end{eqn}
Then there is an isomorphism over $\U$
\begin{eqn}
	\Phi : Q^{-1} (\U) \iso (Q')^{-1} (\U)
\qtext{given by}
	\Phi(c) \coleq b(y) \circ c \circ a(y)
\qquad
	(y = Q(c))
\fullstop
\end{eqn}
Indeed, $\Phi(c)$ is an arrow from $A'(y)$ to $B'(y)$, and its inverse image is recovered by composing with $a(y)^{-1}$ and $b(y)^{-1}$.
For any $f \in \cal{O} (\X_1)$ and $g \in \cal{O} (\X_2)$, additivity of the central charge gives
\begin{eqn}
	\Phi^\ast (f \ast' g)
	=
	f \ast g + Q^\ast \big( Z_{f,g} \circ a + Z_{f,g} \circ b \big)
\fullstop
\end{eqn}
Thus, for this comparison, the change in the convolution product is a holomorphic function of the endpoint pair $y$ alone.

At a given $y \in \Y$, the required arrows exist precisely when $A'(y)$ and $A(y)$ lie in the same connected component of $\M_y$; likewise for $B(y)$ and $B'(y)$.
Any choice of the two arrows at $y$ extends over a neighbourhood of $y$ because the anchor is a local biholomorphism.
\end{remark}

\begin{example}[exponential cover convolved with $\CC$: dependence on the origin]
\label{261113.155956.665}
The same \autoref{261113.121005.021} makes the dependence on the origins explicit.
Replace $o_1 = 0$ by $o'_1 = 2\pi i$, leaving the curves, projections, and functions fixed.
The new convolution curve $\X_1 \ast' \X_2$ is again identified with the same $u$-plane and has the same projection $u \mapsto e^u - 1$, but its distinguished origin is now $u = 2\pi i$.
Its convolution function is
\begin{eqn}
	F'(u)
	= \int_{2\pi i}^u we^w \d{w}
	= (u-1)e^u + 1-2\pi i
\fullstop
\end{eqn}
Under the identity between the two unpointed $u$-planes, we therefore have
\begin{eqn}
	F'(u) - F(u) = -2\pi i
\fullstop
\end{eqn}
In the preceding remark, this is the comparison obtained by taking $b$ to be the identity arrow and $a$ to be represented in the first coordinate by a path from $2\pi i$ to $0$, along which the integral of $we^w \d{w}$ is $-2\pi i$.
This identity does not compare the two distinguished germs, since the identity map does not preserve their origins.

The translation $T(u) \coleq u+2\pi i$ is instead an isomorphism of pointed curves over $\CC$ from $\X_1 \ast \X_2$ to $\X_1 \ast' \X_2$.
It satisfies $T^\ast F' - F = 2\pi i(e^u - 1) = 2\pi i\,\pi$.
Consequently, in the common base coordinate near $z = 0$, we have $\widehat{F'}(z) - \hat{F}(z) = 2\pi i z$.
Equivalently, the new input germ is $\log(1+z) + 2\pi i$, whose ordinary convolution with $1$ differs from the original convolution by $2\pi i z$.

The same calculation gives other explicit changes of distinguished germs.
For example, if the second input function is $g(z) = z$ instead of $1$, changing the first origin from $0$ to $2\pi i$ changes the convolution germ by
\begin{eqn}
	2\pi i\int_0^z(z-u) \d{u} = \pi i z^2
\fullstop
\end{eqn}
Thus the change in the germ depends on the input functions as well as the chosen origin lifts.	
\end{example}

\enlargethispage{10pt}

\begin{corollary}[lifts of the canonical projections]
\label{261130.160431.414}
Let $(\X_1, o_1, \pi_1)$ and $(\X_2, o_2, \pi_2)$ be pointed unramified Riemann surfaces over $\CC$, and let $p_i : \tilde{\X}_i^\rm{ab} \to \X_i$ be their universal abelian covers based at $o_i$.
Then the canonical projections $\beta_i : \X_1 \ast \X_2 \to \X_i$ admit canonical lifts
\begin{eqn}
	\tilde{\beta}_i : \X_1 \ast \X_2 \too \tilde{\X}_i^\rm{ab}
\qqtext{such that}
	p_i \circ \tilde{\beta}_i = \beta_i
\fullstop
\end{eqn}
In particular, the image under either $\beta_i$ of any loop in $\X_1 \ast \X_2$ is null-homologous in $\X_i$.
\end{corollary}

\begin{proof}
By functoriality and \autoref{261110.164901.768}, the pointed morphisms $\pi_i : \X_i \to \CC$ induce the maps
\begin{eqn}
	\X_1 \ast \X_2 \too \X_1 \ast \CC \cong \tilde{\X}_1^\rm{ab}
\qtext{and}
	\X_1 \ast \X_2 \too \CC \ast \X_2 \cong \tilde{\X}_2^\rm{ab}
\fullstop
\end{eqn}
The first map sends a chain class $[c]$ to the class of $(p_1)_\ast c$ from $o_1$ to $x_1$, and the second sends it to the class of $-(p_2)_\ast c$ from $o_2$ to $x_2$, where here $p_i : \M \to \X_i$ are the projections in \eqref{261110.143158.041}.
Taking the endpoint gives $\beta_i$ in each case.
The last assertion follows since a loop lifting to a loop in the universal abelian cover represents zero in first homology.
\end{proof}

Convolution with the complex plane also gives a way to test associativity.
Because $\CC \ast \CC \cong \CC$, associativity would force convolving twice with $\CC$ to have the same effect as convolving only once.
For a connected pointed curve, this amounts to asking whether taking the universal abelian cover twice is different from taking it once.
Although taking the universal cover twice is the same as taking it once, this is no longer the case for universal abelian covers in general as the following examples demonstrates.
Thus, although the geometric convolution product is symmetric, it is not associative; i.e., in general
\begin{eqn}
	(\X_1 \ast \X_2) \ast \X_3 \not \simeq \X_1 \ast (\X_2 \ast \X_3)
\end{eqn}
This remains the case even if we always restrict to the connected components of the origins, replacing $\ast$ with $\circast$.

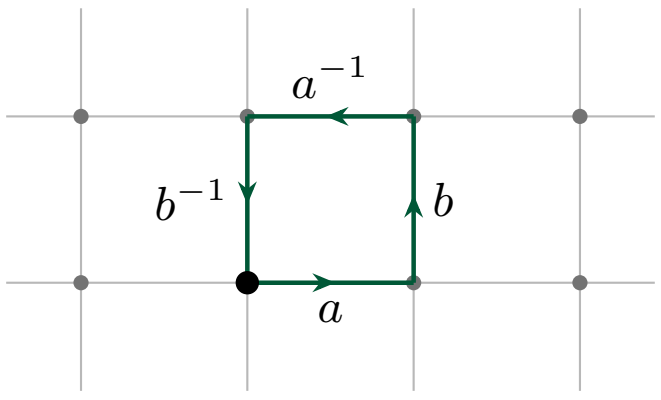
\begin{figure}[htbp]
\centering
\begin{tikzpicture}[scale=1.10, font=\small]
  \draw[step=1, black!28, thin] (-1.45, -0.65) grid (2.45, 1.65);
  \foreach \x in {-1, 0, 1, 2}
    \foreach \y in {0, 1}
      \fill[black!55] (\x, \y) circle (1.3pt);

  \draw[gc contour, gcgreen] (0, 0) -- (1, 0);
  \draw[gc contour, gcgreen] (1, 0) -- (1, 1);
  \draw[gc contour, gcgreen] (1, 1) -- (0, 1);
  \draw[gc contour, gcgreen] (0, 1) -- (0, 0);
  \fill (0, 0) circle (2pt);

  \node[below] at (0.5, 0) {$a$};
  \node[right] at (1, 0.5) {$b$};
  \node[above] at (0.5, 1) {$a^{-1}$};
  \node[left] at (0, 0.5) {$b^{-1}$};
\end{tikzpicture}
\caption{The lift of the word $a b a^{-1} b^{-1}$ to the universal abelian covering graph of the bouquet of two circles.
The lift closes, and its four edges represent a nonzero homology class because the graph has no $2$-cells.}
\label{261203.162820.998}
\end{figure}

\begin{example}[failure of associativity]
\label{261110.161649.017}
The simplest example is to take the twice punctured plane $\X \coleq \CC \setminus \set{1, 2}$ with origin $0$ and convolve it two times with the standard complex plane $\CC$.
The observation is that the grouping of these convolution operations matters.
Indeed, recall that $\op{Ab} : \X \mapsto \op{Ab} (\X) \coleq \tilde{\X}^\rm{ab}$ is the functor sending the pointed Riemann surface $\X$ to its universal abelian cover $\tilde{\X}^\rm{ab}$.
Then by \autoref{261110.164901.768} we have the following canonical isomorphisms
\begin{eqn}
	(\CC \ast \CC) \ast \X \cong \op{Ab} (\X)
\qqtext{and}
	\CC \ast (\CC \ast \X) \cong \op{Ab} \big( \op{Ab} (\X) \big)
\fullstop
\end{eqn}

The fact of the matter is that these two connected covers of $\X$ are nonisomorphic.
Namely, they correspond to the first and second derived subgroups of the fundamental group $\Gamma \coleq \pi_1 (\X, 0)$; i.e., $\Gamma^\pto{1} \coleq [\Gamma, \Gamma]$ and $\Gamma^\pto{2} \coleq [\Gamma^\pto{1}, \Gamma^\pto{1}]$, respectively.
For the twice punctured plane $\X$, these are different subgroups of $\Gamma$.

To see this, retract $\X$ onto a bouquet of two circles with positive generators $a, b$.
Its universal abelian covering graph is the square grid.
Starting at the marked vertex in \autoref{261203.162820.998}, the lift of the commutator $[a, b]$ traverses the four sides of a single square.
This closed path represents a nonzero homology class because the covering graph has no $2$-cells.
Hence $[a, b] \in \Gamma^\pto{1} \setminus \Gamma^\pto{2}$.
Therefore, $\op{Ab} (\X)$ and $\op{Ab} \big( \op{Ab} (\X) \big)$ cannot be isomorphic, and so $(\CC \ast \CC) \ast \X \not \simeq \CC \ast (\CC \ast \X)$.
\end{example}

The failure of associativity of the geometric convolution product means that the convolution product of holomorphic functions is in general not associative.
Indeed, if $f, g, h$ are global holomorphic functions on $\X_1, \X_2, \X_3$, then $(f \ast g) \ast h$ and $f \ast (g \ast h)$ are in general holomorphic functions on two non-isomorphic spaces.
However, this distinction is global in nature because it disappears when we restrict our attention to these functions' germs at the respective origins.

\begin{proposition}[associativity of the distinguished germs]
\label{261125.140741.737}
Let $\X_1, \X_2, \X_3$ be three pointed unramified curves over $\CC$.
Then for all $f \in \cal{O} (\X_1), g \in \cal{O} (\X_2), h \in \cal{O} (\X_3)$, the germs of the holomorphic functions $(f \ast g) \ast h \in \cal{O} \big( (\X_1 \ast \X_2) \ast \X_3 \big)$ and $f \ast (g \ast h) \in \cal{O} \big( \X_1 \ast (\X_2 \ast \X_3) \big)$ at their respective origins are equal in the local coordinates given by their projections to $\CC$:
\begin{eqn}
	\widehat{(f \ast g) \ast h} = \widehat{f \ast (g \ast h)}
\fullstop
\end{eqn}

\end{proposition}

\begin{proof}
Let $\hat{f}, \hat{g}, \hat{h}$ be the germs of $f, g, h$ at their origins expressed in the common coordinate $z$.
Then, for all sufficiently small $z$, both iterated convolutions equal the expression
\begin{eqn}
	z^2 \int_{\Delta_2} \hat{f} (zs) \hat{g} (zt) \hat{h} \big( z (1 - s-t) \big) \d{s} \d{t}
\fullstop{,}
\end{eqn}
where $\Delta_2 \coleq \set[\big]{(s,t) \in \RR_{\geq 0}^2 ~\big|~ s+t \leq 1}$.
Parameterising the two segments and applying Fubini's Theorem gives the displayed common expression.
\end{proof}

\subsection{Analytic Universal Property}
\label{261130.153649.997}

We have already seen that the convolution groupoid and the convolution curve have canonical fibre product presentations (see \autoref{261130.103233.127} and \autoref{261110.104338.925}), and therefore they satisfy the corresponding universal property of fibre products.
The convolution groupoid has an analytic universal property: a chain class with prescribed moving endpoints extends holomorphically precisely when all its convolution central charges extend holomorphically.
Choosing origins gives the corresponding universal property of the convolution Riemann surface.

\begin{theorem}[universal property of the convolution groupoid]
\label{261130.153427.433}
Let $(\X_1, \pi_1)$ and $(\X_2, \pi_2)$ be two unramified curves over $\CC$, and let $\G = \G (\X_1, \X_2)$ be their convolution groupoid.
Suppose $\K$ is any connected complex manifold equipped with a holomorphic map $(e_0, e_1) : \K \to \M \times_\Y \M$.
Fix $k_0 \in \K$ and an arrow $\gamma_0 \in \G$ from $e_0(k_0)$ to $e_1(k_0)$.
Since the anchor $(s,t)$ is a local biholomorphism, there is a unique germ of a holomorphic lift $h_0$ of $(e_0,e_1)$ with $h_0 (k_0) = \gamma_0$.

Suppose that, for every $f \in \cal{O} (\X_1)$ and $g \in \cal{O} (\X_2)$, the germ $h_0^\ast Z_{f,g}$ extends to a holomorphic function $F_{f,g}$ on $\K$.
Then there is a unique holomorphic lift $h : \K \to \G$ of $(e_0,e_1)$ extending $h_0$, and it satisfies
\begin{eqn}
	h^\ast Z_{f,g} = F_{f,g}
\qqtext{for all}
	f \in \cal{O} (\X_1), ~ g \in \cal{O} (\X_2)
\fullstop
\end{eqn}
Conversely, any such lift gives the stated extensions.
\end{theorem}

If $(\X_1, o_1, \pi_1)$ and $(\X_2, o_2, \pi_2)$ are pointed unramified Riemann surfaces over $\CC$, then choosing the distinguished identity arrow at the pair of origins gives the following characterisation of the convolution Riemann surface $\X_1 \circast \X_2 \subset \X_1 \ast \X_2$ as the maximal simultaneous analytic continuation surface of the ordinary convolution germs $\hat{f} \ast \hat{g}$ for all global holomorphic functions $f \in \cal{O} (\X_1)$ and $g \in \cal{O} (\X_2)$.

\begin{theorem}[universal property of the convolution Riemann surface]
\label{261125.154413.031}
Suppose $(\S, o_\S, \sigma)$ is a pointed unramified Riemann surface over $\CC$ with the following property.
For every $f \in \cal{O} (\X_1)$ and $g \in \cal{O} (\X_2)$, the ordinary convolution product $\hat{f} \ast \hat{g}$ of their germs at the origins, viewed as a germ at $o_\S$ via $\sigma$, extends by analytic continuation to a global holomorphic function $F_{f,g} \in \cal{O} (\S)$.
Then there is a unique map $h : \S \to \X_1 \circast \X_2$ of pointed Riemann surfaces over $\CC$ such that 
\begin{eqn}
	F_{f,g} = h^\ast (f \ast g)
\end{eqn}
for all $f \in \cal{O} (\X_1)$ and $g \in \cal{O} (\X_2)$.
In fact, $h$ is a local biholomorphism.
\end{theorem}

Recall that, for every $y \in \Y$, the projection $(p_1,p_2)$ identifies $\M_y$ canonically with the fibre $a^{-1}(\alpha(y)) \subset \X_1 \times \X_2$.
We use this identification throughout the proof.
Put $u \coleq \pi_1 \circ \pr_1$ and $v \coleq \pi_2 \circ \pr_2$ on $\X_1 \times \X_2$.
Since $(u,v)$ gives local holomorphic coordinates and $a = u+v$, the pair $(u,a)$ also gives local holomorphic coordinates.
In particular, $\d{u}$ restricts to a nowhere vanishing holomorphic one-form on every fibre of $a$, and there is a unique holomorphic vector field $D$ on $\X_1 \times \X_2$ satisfying $Du = 1$ and $Da = 0$.
In estimating an integral over a fixed chain class, we choose a piecewise smooth representative $c$.
Uniform convergence of the integrands on its support then gives convergence of the integrals because $c$ has finite length.

The main point of the proof is to recover continuation of a finite integral chain class from continuation of all its convolution integrals.
We first pass from integrands of the form $(f \circ \pr_1)(g \circ \pr_2)$ to arbitrary holomorphic functions $H$ on $\X_1 \times \X_2$.
Near a possible obstruction to continuation, the resulting integrals of $H \d{u}$ satisfy a uniform bound in terms of the supremum of $H$ on a fixed compact set.
The following lemma turns this analytic bound into control of the chain class: it gives a representative inside a prescribed relatively compact part of the fibre.
There the family can be smoothly trivialised and the representative continued across the putative obstruction.

\begin{lemma}
\label{261125.182205.461}
Fix $y \in \Y$ and a proper holomorphic embedding of $\X_1 \times \X_2$ into a complex Euclidean space.
Let $\U$ be the intersection of $\X_1 \times \X_2$ with an open ball whose boundary sphere meets $\M_y$ transversely, and put $\U_y \coleq \U \cap \M_y$.
Let $c$ be a finite integral chain in $\M_y$ with prescribed boundary $\del c = [e_1]-[e_0]$, where $e_0,e_1 \in \U_y$ may coincide.
Suppose that there are a compact set $\K \subset \U$ and a constant $C > 0$ such that
\begin{eqntag}
\label{261125.182210.302}
	\bigg| \int_c H \d{u} \bigg| \leq C \sup_\K |H|
\qqtext{for all}
	H \in \cal{O} (\X_1 \times \X_2)
\fullstop
\end{eqntag}
Then $[c]$ has a representative supported in $\U_y$ with the same prescribed boundary.
\end{lemma}

\begin{proof}
Put $z \coleq \alpha(y)$, $\E \coleq \set{e_0, e_1}$, and $\ell(H) \coleq \int_c H \d{u}$.
The restrictions of $\cal{O} (\X_1 \times \X_2)$ are dense in $\cal{O} (\U)$.
Indeed, $\U$ is a closed complex submanifold of the ball, so every holomorphic function on $\U$ extends to the ball by Cartan's Theorem~B and may there be approximated on compact subsets by polynomials.
Thus \eqref{261125.182210.302} extends $\ell$ uniquely to a continuous linear functional on $\cal{O} (\U)$.
For $P,J \in \cal{O} (\X_1 \times \X_2)$, integration along $c$ gives
\begin{eqn}
	\ell \big( DP + (a-z)J \big) = P(e_1) - P(e_0)
\fullstop
\end{eqn}
By approximation, the same identity holds for all $P,J \in \cal{O} (\U)$.

Consider a holomorphic one-form $\eta$ on $\M_y$ whose integral vanishes on the image of $\H_1 (\U_y, \E; \CC)$ in $\H_1 (\M_y, \E; \CC)$.
Its periods on each connected component of $\U_y$ vanish, so it has a holomorphic primitive on each component.
These primitives may be chosen to vanish on $\E$, since the integral between any two points of $\E$ in the same component is zero.
By Cartan's Theorem~B, the resulting function on $\U_y$ extends to $P \in \cal{O} (\U)$, and the coefficient $\eta/\d{u}$ on $\M_y$ extends to $H \in \cal{O} (\X_1 \times \X_2)$.
The function $H - DP$ on $\U$ vanishes on $\U_y$ and hence is divisible by $a-z$, since $a-z$ is a local defining coordinate for this fibre.
The preceding identity therefore gives $\int_c \eta = P(e_1) - P(e_0) = 0$.

Every linear functional on $\H_1 (\M_y, \E; \CC)$ is given by integration of a holomorphic one-form.
Indeed, first realise its restriction to absolute homology by period prescription as in \autoref{261117.164923.473}.
The remaining functional factors through the image of the boundary map in $\H_0 (\E; \CC)$ and is realised by adding the differential of a holomorphic function with prescribed values on $\E$.
Thus every linear functional vanishing on the image of $\H_1 (\U_y, \E; \CC)$ also vanishes on the relative class of $c$.
It follows that this class belongs to that image.

To obtain an integral representative, consider the exact sequence of the triple $(\M_y, \U_y, \E)$.
The image of the integral relative class of $c$ in $\H_1 (\M_y, \U_y; \ZZ)$ vanishes after extension of scalars to $\CC$, so it suffices to show that this group is torsion-free.
By a boundary collar and excision, $\H_1 (\M_y, \U_y; \ZZ) \cong \H_1 (\V, \del \V; \ZZ)$, where $\V \coleq \M_y \setminus \U_y$.
Capping the boundary circles of $\V$ by discs gives an orientable surface whose first homology is $\H_1 (\V; \ZZ)$ modulo the boundary-circle classes and is therefore torsion-free.
The exact sequence of $(\V, \del \V)$ gives the assertion, since $\H_0 (\del \V; \ZZ)$ is also torsion-free.
Consequently, the integral relative class of $c$ comes from $\H_1 (\U_y, \E; \ZZ)$.
Since $\E$ is discrete, a representative of this class has boundary exactly $[e_1]-[e_0]$, and any $1$-chain supported in $\E$ is itself a boundary.
The resulting chain represents $[c]$ in $\M_y$ with its prescribed endpoints.
\end{proof}

\begin{proof}[Proof of \autoref{261130.153427.433}.]
\caps{Continuation of the integrals.}
Equip the spaces of holomorphic functions with their compact-open Fr\'echet topologies.
The assignment $(f,g) \mapsto F_{f,g}$ is bilinear by the identity theorem.
Choose a connected neighbourhood of $k_0$ on which $h_0$ is defined.
Throughout this neighbourhood, $F_{f,g}$ is given by integration of $(f \circ \pr_1)(g \circ \pr_2) \d{u}$ along $h_0$.
For fixed $g$, the assignment has closed graph in the first argument, since integration over each fixed chain class is continuous and the values on this neighbourhood determine the function on $\K$.
The same argument applies with $f$ fixed.
The closed graph theorem gives separate continuity, and a separately continuous bilinear map on a product of Fréchet spaces is jointly continuous.

We claim that there is a continuous linear map
\begin{eqn}
	T : \cal{O} (\X_1 \times \X_2) \too \cal{O} (\K)
\qqtext{such that}
	T \big( (f \circ \pr_1)(g \circ \pr_2) \big) = F_{f,g}
\fullstop
\end{eqn}
Choose proper holomorphic embeddings $\iota_i : \X_i \inj \CC^{N_i}$.
For each compact set $\L \subset \K$, joint continuity gives compact sets $\K_i \subset \X_i$ and a constant $C > 0$ such that
\begin{eqn}
	\sup_\L |F_{f,g}| \leq C \sup_{\K_1} |f| \sup_{\K_2} |g|
\fullstop
\end{eqn}
In particular, for the coordinate monomials $f = \iota_1^\mu$ and $g = \iota_2^\nu$ of the embeddings, we have
\begin{eqn}
	\sup_\L \big| F_{\iota_1^\mu, \iota_2^\nu} \big| \leq C R^{|\mu| + |\nu|}
\end{eqn}
for some $R \geq 1$.
Thus, for every entire function 
\begin{eqn}
	P(\xi, \zeta) = \sum_{\mu,\nu} p_{\mu,\nu} \xi^\mu \zeta^\nu
\end{eqn}
on $\CC^{N_1} \times \CC^{N_2}$, the series $\sum_{\mu,\nu} p_{\mu,\nu} F_{\iota_1^\mu, \iota_2^\nu}$ converges on compact subsets of $\K$ and depends continuously on $P$ by the Cauchy estimates on larger polydiscs.
Near $k_0$, its value is the integral of $P \circ (\iota_1 \times \iota_2) \d{u}$ along $h_0$, by termwise integration over a representative of each chain class.
The series therefore vanishes identically whenever $P$ vanishes on the image of $\X_1 \times \X_2$.
Restriction of entire functions to $\X_1 \times \X_2$ is a continuous surjection by Cartan's Theorem~B and is open by the open mapping theorem.
The series therefore descends to a continuous linear map $T$ on $\cal{O} (\X_1 \times \X_2)$.
Given $f \in \cal{O} (\X_1)$ and $g \in \cal{O} (\X_2)$, extend each to an entire function on its ambient Euclidean space by Cartan's Theorem~B and take the product of the two extensions.
Near $k_0$, the series for this product gives the convolution integral along $h_0$, so $T \big( (f \circ \pr_1)(g \circ \pr_2) \big) = F_{f,g}$ there and hence throughout $\K$ by the Identity Theorem.

For fixed endpoints, the integrals of $H \d{u}$ for $H \in \cal{O} (\X_1 \times \X_2)$ determine the chain class uniquely.
Indeed, the difference of two classes with the same endpoints is a nonzero integral homology class in the fibre.
Since the first homology of the fibre is free abelian, \autoref{261117.164923.473} gives a holomorphic one-form on the fibre with nonzero integral on that class.
Its coefficient with respect to $\d{u}$ extends to $\X_1 \times \X_2$ by Cartan's Theorem~B, giving the required $H$.

\caps{Existence of the lift.}
Put $y \coleq q \circ e_0 = q \circ e_1 : \K \to \Y$.
Let $\K' \subset \K$ be the set of points admitting a local lift of $(e_0,e_1)$ along which integration of $H \d{u}$ gives $T(H)$ for every $H \in \cal{O} (\X_1 \times \X_2)$.
It is open and contains $k_0$.
Fix a point $k_\ast$ in its closure and put $z_\ast \coleq \alpha(y(k_\ast))$.
By continuity of $T$, there are a compact neighbourhood $\L$ of $k_\ast$, a compact set $\A \subset \X_1 \times \X_2$, and a constant $C > 0$ such that
\begin{eqn}
	\sup_\L |T(H)| \leq C \sup_\A |H|
\qqtext{for all}
	H \in \cal{O} (\X_1 \times \X_2)
\fullstop
\end{eqn}

Using the product embedding $\iota_1 \times \iota_2$, choose a Euclidean ball containing $\A$ and both endpoints at $k_\ast$ whose boundary sphere meets both $\X_1 \times \X_2$ and $a^{-1}(z_\ast)$ transversely.
Such radii exist by Sard's Theorem applied to the squared norm.
Write $\U$ for the intersection of the ball with $\X_1 \times \X_2$.
By compactness, after shrinking to a disc about $z_\ast$, the restriction of $a$ to $\overline{\U}$ over this disc is a proper submersion whose restriction to the boundary is also a submersion.
Ehresmann's theorem for manifolds with boundary therefore gives a smooth trivialisation of the compact surfaces with boundary $\overline{\U} \cap a^{-1}(z)$ over a possibly smaller disc.

Choose a coordinate polydisc $\V \subset \L$ about $k_\ast$ such that $\alpha \circ y$ takes values in this disc and both endpoints remain in $\U$.
Choose $k_1 \in \V \cap \K'$.
By the preceding estimate and \autoref{261125.182205.461}, the lift at $k_1$ has a representative $c_1$ supported in $\U \cap \M_{y(k_1)}$.
In the smooth trivialisation, regard $c_1$ as a chain in a fixed fibre and regard $e_0,e_1$ as maps from $\V$ into that fibre.
For each $k \in \V$, add to $c_1$ the trace of $e_1$ along the straight segment from $k_1$ to $k$ in the chosen coordinates and subtract the corresponding trace of $e_0$.
Transporting the resulting chain back to $\M_{y(k)}$ gives a chain with prescribed boundary $[e_1(k)]-[e_0(k)]$.
The transported simplices and the endpoint corrections vary continuously with $k$, so their classes give a continuous lift of $(e_0,e_1)$ in the local continuation charts of \autoref{261124.192451.929}.
In each such chart the lift is the composition of $(e_0,e_1)$ with a local inverse of the anchor, and is therefore holomorphic.
It agrees with the original lift near $k_1$ by local injectivity of the anchor.
For every $H$, the integral of $H\d{u}$ along this lift is holomorphic by \autoref{261117.163426.766} and agrees with $T(H)$ near $k_1$, hence throughout $\V$.
Thus $k_\ast \in \K'$, proving that $\K'$ is closed and hence equals $\K$.

The local lifts agree on overlaps by separation of chain classes and define the required holomorphic lift $h : \K \to \G$ extending $h_0$.
Taking $H = (f \circ \pr_1)(g \circ \pr_2)$ gives $h^\ast Z_{f,g} = F_{f,g}$.
Any other holomorphic lift extending $h_0$ agrees with $h$ near $k_0$ and hence throughout $\K$ by the identity theorem.
Conversely, any such lift gives the stated extensions by pulling back the central charges.
\end{proof}

\begin{proof}[Proof of \autoref{261125.154413.031}]
For $i = 1, 2$, let $x_i$ be the local lift of $\sigma$ through $o_i$ near $o_\S$.
For every $b_i \in \cal{O} (\X_i)$, put $D_i b_i \coleq \d{b_i}/\d{\pi_i}$.
Near $o_\S$, the fundamental theorem of calculus gives
\begin{eqn}
	b_1 \circ x_1 = b_1(o_1) + F_{D_1 b_1, 1}
\qqtext{and}
	b_2 \circ x_2 = b_2(o_2) + F_{1, D_2 b_2}
\fullstop
\end{eqn}
Choose proper holomorphic embeddings $\iota_i : \X_i \inj \CC^{N_i}$.
Applying these identities to the coordinate functions of $\iota_i$ extends $\iota_i \circ x_i$ to a holomorphic map $\S \to \CC^{N_i}$.
Its inverse image of the closed analytic submanifold $\iota_i(\X_i)$ contains a neighbourhood of $o_\S$ and hence equals $\S$.
Thus the maps $x_i$ extend to global holomorphic maps $x_i : \S \to \X_i$ satisfying $\pi_i \circ x_i = \sigma$.
Together they give a holomorphic map
\begin{eqn}
	y : \S \too \Y
\qtext{given by}
	y(r) \coleq \big(x_1(r), x_2(r)\big)
\fullstop
\end{eqn}

Apply \autoref{261130.153427.433} to the endpoint maps $e_0 \coleq A \circ y$ and $e_1 \coleq B \circ y$, with $k_0 \coleq o_\S$ and initial arrow the distinguished identity arrow $o$.
By \autoref{261111.135129.369}, the germs of the central charges along the resulting local lift are precisely the ordinary convolution germs $\hat{f} \ast \hat{g}$.
Their extensions $F_{f,g}$ therefore give a holomorphic lift $h : \S \to \G$ satisfying $h^\ast Z_{f,g} = F_{f,g}$ for all $f,g$.
Since $h$ has source $A \circ y$ and target $B \circ y$, it takes values in $\X_1 \ast \X_2$.
Since $\S$ is connected and $h(o_\S) = o$, it takes values in $\X_1 \circast \X_2$.
Moreover, $\pi \circ h = \alpha \circ y = \sigma$, and restriction of the central charges gives $h^\ast (f \ast g) = F_{f,g}$.
Any two pointed maps over $\CC$ from $\S$ to $\X_1 \circast \X_2$ agree near $o_\S$ by local injectivity of $\pi$, and hence throughout $\S$ by the identity theorem.
Finally, $h$ is a local biholomorphism since it is a morphism of Riemann surfaces over $\CC$.
\end{proof}

\begin{corollary}[separation by convolution products]
\label{261130.160645.808}
The convolution central charges $Z_{f,g}$ separate any two distinct arrows of the convolution groupoid $\G (\X_1, \X_2)$ with the same source and target.
Likewise, for any choice of origins $o_i \in \X_i$, the convolution products $f \ast g$ separate the points of the convolution curve $\X_1 \ast \X_2$.
\end{corollary}

\begin{proof}
The period argument in the proof of \autoref{261130.153427.433} gives a function $H \in \cal{O} (\X_1 \times \X_2)$ for which the integrals of $H \d{u}$ over the two classes differ.
Extend $H$ to an entire function in the product embedding by Cartan's Theorem~B and approximate it by polynomials on the compact supports of piecewise smooth representatives.
Each polynomial restricts to a finite sum of products $(f \circ \pr_1)(g \circ \pr_2)$, so at least one such product has different integrals over the two classes.
Its convolution central charge $Z_{f,g}$ therefore separates them.

Now suppose that two points of $\X_1 \ast \X_2$ have the same value for every $f \ast g$.
For any $b_i \in \cal{O} (\X_i)$, put $D_i b_i \coleq \d{b_i}/\d{\pi_i}$.
Integration of the exact differentials $\d{b_i}$ along the projected chains gives, on the convolution curve,
\begin{eqn}
	(D_1 b_1) \ast 1 = b_1 \circ \beta_1 - b_1(o_1)
\qqtext{and}
	1 \ast (D_2 b_2) = b_2 \circ \beta_2 - b_2(o_2)
\fullstop
\end{eqn}
Since holomorphic functions separate points on each $\X_i$, the two points have the same image under each $\beta_i$ and hence the same image $y$ under $Q$.
Their chain classes therefore have the same source $A(y)$ and target $B(y)$, so the first assertion gives equality.
\end{proof}

The universal property gives a map to $\X_1 \circast \X_2$ from every pointed surface on which all the ordinary convolution germs extend.
For a single holomorphic function on $\X_1 \circast \X_2$, the comparison goes in the opposite direction: taking its germ at each point gives a map from $\X_1 \circast \X_2$ to the maximal analytic continuation surface of its germ at the origin.

\begin{proposition}
\label{261125.171330.069}
Given any $f \in \cal{O} (\X_1 \circast \X_2)$, let $\hat{f} \in \cal{O}_{\CC,0}$ be its germ at the origin $o$ regarded as a germ at $0 \in \CC$ via the projection $\pi$.
Let $p : \R \to \CC$ be the maximal analytic continuation surface of $\hat{f}$, and let $F \in \cal{O} (\R)$ be its tautological holomorphic function.
Then there is a unique holomorphic map $h : \X_1 \circast \X_2 \to \R$ of pointed Riemann surfaces over $\CC$ satisfying
\begin{eqn}
	h(o) = \hat{f}
~, \qquad
	p \circ h = \pi
~, \qquad
	h^\ast F = f
\fullstop
\end{eqn}
In fact, $h$ is a local biholomorphism.
\end{proposition}

\begin{proof}
Realise $\R$ as the connected component containing $\hat{f}$ in the space of germs of holomorphic functions on $\CC$, as in~\cite[Theorem~7.8]{Forster1981}.
For each $x \in \X_1 \circast \X_2$, choose a neighbourhood $\U$ of $x$ on which $\pi$ is biholomorphic and put
\begin{eqn}
	h(x) \coleq \big[f \circ (\pi|_\U)^{-1}\big]_{\pi(x)}
\fullstop
\end{eqn}
This germ is independent of the choice of $\U$.
On $\U$, the map $h$ is the composition of $\pi$ with the section that assigns to each point of $\pi(\U)$ the germ there of $f \circ (\pi|_\U)^{-1}$.
Hence $h$ is a local biholomorphism, and its image lies in $\R$ because $\X_1 \circast \X_2$ is connected and $h(o) = \hat{f}$.
By construction, $p \circ h = \pi$ and $h^\ast F = f$.
Conversely, these two identities determine the germ $h(x)$ by the displayed formula, proving uniqueness.
\end{proof}

\begin{example}
\label{261125.174633.769}
The local biholomorphism $h : \X_1 \circast \X_2 \to \R$ from \autoref{261125.171330.069} need not be surjective or a covering onto its image.
Let $\X_1 \coleq \set{w \in \CC ~|~ \op{Im} w < 2\pi}$ with origin $0$ and projection $w \mapsto e^w - 1$, and take $\X_2 = \CC$.
Since $\X_1$ is simply connected, symmetry and \autoref{261110.164901.768} give a canonical identification $\X_1 \ast \CC \cong \X_1$, under which $\pi(w) = e^w - 1$.
Take $f = \pi$, whose distinguished germ is $z \mapsto z$.
Its maximal analytic continuation surface is $\CC$, and the map $h$ is given by $h(w) = e^w - 1$, with image $\CC \setminus \set{-1}$.
The loop $\gamma(t) = e^{2\pi i t} - 1$, $0 \leq t \leq 1$, lies in this image.
Its lift starting at $0$ is $w(t) = 2\pi i t$ for $t < 1$ and has no endpoint in $\X_1$.
\end{example}

\begin{example}[self-convolution of the once-punctured plane]
\label{261204.155141.116}
Let $\X \coleq \CC \setminus \set{1}$ with its inclusion projection and origin $0$, and take $f(w) \coleq 1/(1 - w)$.
In this case, the convolution Riemann surface $\X \circast \X$ is the maximal analytic continuation surface of the single convolution germ $\hat{f} \ast \hat{f}$.
More precisely, there is a canonical isomorphism
\begin{eqn}
	\X \circast \X
	\cong
	\set[\big]{(z, L) \in (\CC \setminus \set{1, 2}) \times \CC ~\big|~ e^L = 1 - z}
\end{eqn}
under which the origin is $(0, 0)$ and
\begin{eqn}
	(f \ast f)(z, L) = -\frac{2L}{2 - z}
\fullstop
\end{eqn}
The convolution curve $\X \ast \X$, however, also has points over $z = 2$, and $f \ast f$ takes the value $2$ at every such point.

To see this, identify $\Y$ with $\X$ and use the first coordinate $w$ to identify the fibre over $z$ with $\M_z = \CC \setminus \set{1, z - 1}$, with endpoints $0$ and $z$.
For a convolution point represented by a chain $c$ in this fibre, put
\begin{eqn}
	L_1(c) \coleq \int_c \frac{\d{w}}{w - 1}
\qqtext{and}
	L_2(c) \coleq -\int_c \frac{\d{w}}{1 - z + w}
\fullstop
\end{eqn}
These are holomorphic functions on $\X \ast \X$, and exponentiating the integrals gives $e^{L_1(c)} = e^{L_2(c)} = 1 - z$.
Thus $L_1 - L_2$ takes values in $2\pi i \ZZ$, and it vanishes on $\X \circast \X$ because it vanishes at the distinguished origin.
Write $L$ for their common restriction.
At $z = 2$ the two integrands are negatives of one another, so a point of $\X \circast \X$ over $2$ would satisfy both $L = 0$ and $e^L = -1$.
Hence $\X \circast \X$ has no point over $2$.

Over $\CC \setminus \set{1, 2}$ the coordinate $(w - 1)/(z - 2)$ identifies each fibre with $\CC \setminus \set{0, 1}$.
Thus the homology classes with the prescribed endpoints form a covering there.
In each fibre the pair $(L_1, L_2)$ distinguishes the classes, because its periods around the two punctures give the two winding numbers, up to sign and the factor $2\pi i$.
Consequently, $(z, L)$ distinguishes the points of $\X \circast \X$.
Every determination of $\log (1 - z)$ is obtained by continuation from $0$ along a path in $\CC \setminus \set{1, 2}$, and every such path lifts to $\X \circast \X$ from its origin.
This proves the asserted isomorphism.

Partial fractions give $(f \ast f)(z, L) = -2L/(2 - z)$.
Distinct determinations of $L$ over the same $z$ give distinct germs.
There is no holomorphic continuation over $1$ because $\op{Re} L$ tends to $-\infty$ there, or over $2$ because every local determination of $L$ at $2$ is an odd multiple of $\pi i$.
This proves the assertion about maximal analytic continuation.

Finally, the fibre $\M_2 = \CC \setminus \set{1}$ contains paths from $0$ to $2$, so the convolution curve has points over $2$.
On this fibre the convolution differential is exact,
\begin{eqn}
	\omega_{f,f} = -\frac{\d{w}}{(w - 1)^2} = \d{\bigg( \frac{1}{w - 1} \bigg)}
\fullstop
\end{eqn}
Its integral from $0$ to $2$ is therefore $2$ for every chain class with these endpoints.
\end{example}

\subsection{Stability Under Convolution}

Let $(\X, o, \pi)$ be a pointed unramified Riemann surface over $\CC$.
Its geometric convolution product, restricted to the distinguished connected component, gives a bilinear map
\begin{eqn}
	\ast : \cal{O} (\X) \times \cal{O} (\X) \too \cal{O} (\X \circast \X)
\fullstop
\end{eqn}
The two canonical projections $\beta_1, \beta_2 : \X \ast \X \to \X$ agree on the convolution Riemann surface $\X \circast \X$.
Indeed, they have the same projection to $\CC$ and both send the distinguished origin to $o$, so they agree in a projection chart about the origin and hence throughout $\X \circast \X$ by the Identity Theorem.
Denote their common restriction by
\begin{eqn}
	\beta : \X \circast \X \to \X
\fullstop
\end{eqn}
Pulling back along $\beta$ gives a natural inclusion
\begin{eqn}
	\beta^\ast : \cal{O} (\X) \inj \cal{O} (\X \circast \X)
\fullstop
\end{eqn}
Indeed, $\beta (\X \circast \X)$ contains a neighbourhood of $o$, and $\X$ is connected.
We may therefore ask when the convolution product $\ast$ factors through this inclusion, so that convolution defines a product on $\cal{O} (\X)$ itself.

\begin{theorem}[stability under convolution]
\label{261203.102448.227}
Let $(\X, o, \pi)$ be a pointed unramified Riemann surface over $\CC$.
Then the geometric convolution defines a product
\begin{eqn}
	\ast : \cal{O} (\X) \times \cal{O} (\X) \too \cal{O} (\X)
\end{eqn}
if and only if the canonical projection $\beta : \X \circast \X \to \X$ is an isomorphism.
If so, $\X$ is necessarily simply connected and $\ast$ makes $\cal{O} (\X)$ into a commutative associative algebra without identity.
\end{theorem}

\begin{proof}
Suppose the convolution product factors through $\beta^\ast$.
Then for every $f, g \in \cal{O} (\X)$, the ordinary convolution of their germs at $o$ extends to a holomorphic function on $\X$.
Thus \autoref{261125.154413.031} applied to $\X$ gives a pointed morphism $h : \X \to \X \circast \X$ over $\CC$.
Both $\beta \circ h$ and $h \circ \beta$ are pointed endomorphisms over $\CC$ of connected unramified Riemann surfaces.
Each agrees with the identity in a projection chart about the origin and hence everywhere by the Identity Theorem.
Thus $\beta$ is an isomorphism.
Conversely, if $\beta$ is an isomorphism, then for every $f, g \in \cal{O} (\X)$ the function $(f \ast g) \circ \beta^{-1} \in \cal{O} (\X)$ pulls back under $\beta$ to $f \ast g$, so the convolution product factors through $\beta^\ast$.

By \autoref{261130.160431.414}, the image under $\beta$ of every loop in $\X \circast \X$ is null-homologous in $\X$.
If $\beta$ is an isomorphism, it follows that $\H_1 (\X; \ZZ) = 0$.
Because the fundamental group of an open Riemann surface is free, $\X$ is simply connected.

Finally, bilinearity, commutativity, and associativity hold for the germs at $o$ by the corresponding properties of ordinary convolution, and hence on $\X$ by the Identity Theorem.
Every convolution product vanishes at $o$, so no element can act as an identity on the constant function $1$.
\end{proof}

\section{Convolution of Singularities}
\label{261204.155219.123}

Let $(\X_1, o_1, \pi_1)$ and $(\X_2, o_2, \pi_2)$ be pointed unramified Riemann surfaces over the complex plane.
Suppose we are given closed discrete subsets $\Gamma_i \subset \X_i$ with $o_i \notin \Gamma_i$, and two holomorphic germs $\hat{f}$ and $\hat{g}$ at the origins which admit analytic continuation along every path from the respective origins in the complements $\X_i \setminus \Gamma_i$.
On choosing a lift of each origin to the universal cover $\tilde{\X}_i$ of $\X_i \setminus \Gamma_i$, these germs determine holomorphic functions $f$ and $g$ on $\tilde{\X}_1$ and $\tilde{\X}_2$, respectively.
Their convolution product $f \ast g$ is a holomorphic function on the convolution curve $\tilde{\X}_1 \ast \tilde{\X}_2$, and its germ at the distinguished origin is the ordinary convolution of the two given germs.

We now ask where the singularities of this convolution can occur.
More precisely, what is the smallest closed subset of the fibre product $\Y = \X_1 \times_\CC \X_2$ such that every branch of every convolution product $f \ast g$ admits analytic continuation along every path in its complement?
We call this subset the \textit{convolution of singularities} and denote it by $\Gamma_1 \ast \Gamma_2$.
Here we consider branches on all components of $\tilde{\X}_1 \ast \tilde{\X}_2$.
Restricting to the distinguished component gives the corresponding question for branches reached from the origin.
When $\X_1 = \X_2 = \CC$ with their standard projections, the two sets coincide, and for finite prescribed sets we recover the formula
\begin{eqn}
	\Gamma_1 \ast \Gamma_2
	= \Gamma_1 \cup \Gamma_2 \cup (\Gamma_1 + \Gamma_2)
\fullstop
\end{eqn}

\subsection{The Convolution of Prescribed Singularities}

For the general construction, $\Gamma_i \subset \X_i$ may be any closed subsets with $o_i \notin \Gamma_i$.
Recall that the initial and terminal endpoints of a convolution chain are $(o_1, x_2)$ and $(x_1, o_2)$, respectively, where $\pi_1(x_1) = \pi_2(x_2)$.
Thus the choice of endpoints amounts to a point $y = (x_1, x_2)$ of the fibre product
\begin{eqn}
	\Y \coleq \X_1 \times_\CC \X_2
\fullstop
\end{eqn}
Write $\alpha_i : \Y \to \X_i$ for the two projections and $\alpha : \Y \to \CC$ for their common projection to the complex plane.
Put
\begin{eqn}
	\hat{\Gamma}_i \coleq \alpha_i^{-1} (\Gamma_i)
\qqtext{and}
	\Y^\circ \coleq \Y \setminus \big( \hat{\Gamma}_1 \cup \hat{\Gamma}_2 \big)
\fullstop
\end{eqn}
Thus $\hat{\Gamma}_i$ consists of the pairs $(x_1, x_2)$ for which $x_i$ is a prescribed singularity, and $\Y^\circ$ is the open subset on which both endpoints are available.

Put $\U_i \coleq \X_i \setminus \Gamma_i$, so that $\Y^\circ = \U_1 \times_\CC \U_2$.
Let $r_i : \tilde{\X}_i \to \U_i$ be the universal covering, taken component by component, and choose a lift $\tilde{o}_i$ of $o_i$.
Equip $\tilde{\X}_i$ with the projection $\pi_i \circ r_i$ and origin $\tilde{o}_i$.
The coverings $r_i$ induce a covering $R : \tilde{\X}_1 \times_\CC \tilde{\X}_2 \to \Y^\circ$.
Composing the canonical projection $Q$ of the convolution curve with $R$ and the inclusion $\Y^\circ \inj \Y$ gives a local biholomorphisms
\begin{eqn}
	\Theta : \tilde{\X}_1 \ast \tilde{\X}_2 \too \Y
\qqtext{and}
	\theta \coleq \Theta \big|_{\tilde{\X}_1 \circast \tilde{\X}_2} : \tilde{\X}_1 \circast \tilde{\X}_2 \too \Y
\fullstop
\end{eqn}
A point of $\Theta^{-1}(y)$ specifies lifts of the two endpoints together with a homology class having the prescribed lifted boundary.
The points of $\theta^{-1}(y)$ are precisely those classes which can be reached by continuation from the distinguished origin.

\begin{definition}[convolution of singularities]
\label{261204.155241.981}
For $p = \Theta$ or $p = \theta$, let $\sfop{Reg} (p)$ be the set of points of $\Y$ over which $p$ is a covering, and put $\sfop{Bif} (p) \coleq \Y \setminus \sfop{Reg} (p)$.
We allow a covering to have no sheets.
We define the \dfn{convolution of singularities} for the full convolution curve and for its distinguished component of the origin, respectively, by
\begin{eqn}
	\Gamma_1 \ast \Gamma_2 \coleq \sfop{Bif} (\Theta)
\qqtext{and}
	\Gamma_1 \circast \Gamma_2 \coleq \sfop{Bif} (\theta)
\fullstop
\end{eqn}
\end{definition}

There is always an inclusion $\Gamma_1 \circast \Gamma_2 \subset \Gamma_1 \ast \Gamma_2$.
Indeed, over a disc on which $\Theta$ is trivial, each sheet is connected and hence lies in a single connected component of the convolution curve.
The sheets lying in $\tilde{\X}_1 \circast \tilde{\X}_2$ therefore trivialise $\theta$ over the same disc.

At a point of $\hat{\Gamma}_1 \cup \hat{\Gamma}_2$, the fibre of either projection $p$ is empty, so $p$ fails to be a covering over that point precisely when the point belongs to the closure of its image in $\Y$.
In particular,
\begin{eqn}
	(\Gamma_1 \ast \Gamma_2) \cap (\hat{\Gamma}_1 \cup \hat{\Gamma}_2)
	= \overline{\sfop{im} (\Theta)} \cap (\hat{\Gamma}_1 \cup \hat{\Gamma}_2)
\fullstop
\end{eqn}

A branch of $f \ast g$ at $v \in \Y$ determined by $c \in \Theta^{-1}(v)$ is the germ obtained by composing $f \ast g$ with the local inverse of $\Theta$ taking $v$ to $c$.
The following theorem characterises the convolution of singularities in terms of these branches.

\begin{theorem}[analytic characterisation of the convolution of singularities]
\label{261203.013945.649}
A point $y \in \Y$ lies outside $\Gamma_1 \ast \Gamma_2$ if and only if it admits a disc neighbourhood $\V \subset \Y$ with the following property.
For every $v \in \V$, every $c \in \Theta^{-1}(v)$, and every $f \in \cal{O} (\tilde{\X}_1)$ and $g \in \cal{O} (\tilde{\X}_2)$, the germ of $f \ast g$ at $v$ determined by $c$ extends to a holomorphic function on $\V$.
Likewise, $y \in \sfop{Reg} (\theta)$ if and only if the same condition holds with $\theta^{-1}(v)$ in place of $\Theta^{-1}(v)$.

Thus $\Gamma_1 \ast \Gamma_2$ is the smallest closed subset of $\Y$ such that every branch of every convolution product $f \ast g$ admits analytic continuation along every path in its complement.
For branches reached by continuation from the distinguished origin, the smallest such closed subset is $\Gamma_1 \circast \Gamma_2$.
\end{theorem}

\begin{proof}
Write $p$ for either $\Theta$ or $\theta$.
If $p$ is trivial over $\V$, the sheet through $c$ gives a holomorphic section over $\V$.
Pulling the convolution product back along this section gives the required extension.

Conversely, suppose $\V$ has the stated extension property.
If $p^{-1}(\V) = \emptyset$, then $p$ is trivial over $\V$ with empty fibre.
Otherwise, fix $v \in \V$ and $c \in p^{-1}(v)$.
We first show that $\V \subset \Y^\circ$.
Suppose that some $w \in \V$ satisfies $x_1 \coleq \alpha_1(w) \in \Gamma_1$.
By the Mittag-Leffler Theorem on the open Riemann surface $\X_1$, choose a meromorphic function $h$ on $\X_1$ with a simple pole at $x_1$ and no other poles.
Then $f \coleq (\d{h}/\d{\pi_1}) \circ r_1$ is holomorphic on $\tilde{\X}_1$, and integrating the exact differential $\d{(h \circ r_1)}$ in the first coordinate gives
\begin{eqn}
	(f \ast 1)(c) = h \big( \alpha_1(v) \big) - h(o_1)
\fullstop
\end{eqn}
Thus the germ determined by $c$ agrees with the germ at $v$ of the meromorphic function $h \circ \alpha_1 - h(o_1)$, which has a pole at $w$.
By the Identity Theorem, this germ cannot extend holomorphically to $\V$.
The same argument with $1 \ast g$ excludes $\alpha_2(w) \in \Gamma_2$, proving $\V \subset \Y^\circ$.

Because $\V$ is simply connected, its inclusion in $\Y^\circ$ lifts through $Q(c)$ to the endpoint covering $R$.
Composing this lift with the endpoint sections $A$ and $B$ prescribes the initial and terminal endpoints throughout $\V$.
By hypothesis, every convolution central charge of the local arrow through $c$ extends holomorphically to $\V$.
By \autoref{261130.153427.433}, the arrow extends over $\V$ with the prescribed endpoints.
This gives a holomorphic section of $\Theta$ taking $v$ to $c$.
Its image is connected, so if $c$ belongs to $\tilde{\X}_1 \circast \tilde{\X}_2$, the section takes values in $\tilde{\X}_1 \circast \tilde{\X}_2$ throughout $\V$.

We have therefore obtained a section of $p$ through every point of $p^{-1}(\V)$.
Two sections which meet agree throughout $\V$ by uniqueness of continuation, and each section has open image because $p$ is a local biholomorphism.
Their distinct images trivialise $p$ over $\V$.

Every path in $\sfop{Reg} (p)$ lifts from any $c$ over its initial point, and the germs of $f \ast g$ along the lift give analytic continuation of the branch determined by $c$.
Conversely, suppose $\E \subset \Y$ is closed and every branch determined by $p$ admits analytic continuation along every path in $\Y \setminus \E$ starting at its basepoint.
Given a disc $\V \subset \Y \setminus \E$, the Monodromy Theorem extends each such germ based in $\V$ to a holomorphic function on $\V$.
By the disc criterion just proved, $\V \subset \sfop{Reg} (p)$.
It follows that $\sfop{Bif} (p) \subset \E$, proving minimality.
\end{proof}

Changing either lift $\tilde{o}_i$ amounts to applying a deck transformation of $\tilde{\X}_i$.
By functoriality, this induces an isomorphism of the convolution curves over $\Y$ carrying one distinguished origin to the other.
Thus the covering loci of $\theta$ and $\Theta$, and in particular $\Gamma_1 \ast \Gamma_2$, are independent of the choices of lifts.

\begin{example}[a forbidden point on one sheet]
\label{261204.155304.264}
Let $\X_1 = \CC_w$ with projection $\pi_1(w) = e^w - 1$ and origin $0$, and take $\X_2 = \CC$ with its standard projection and origin.
Put $\Gamma_1 = \set{2\pi i}$ and $\Gamma_2 = \emptyset$.
The first projection identifies $\Y$ with $\X_1$ and $\Y^\circ$ with $\X_1 \setminus \set{2\pi i}$.
Because $\tilde{\X}_1$ is simply connected, \autoref{261110.164901.768} identifies $\tilde{\X}_1 \ast \CC$ with $\tilde{\X}_1$.
Under these identifications, both $\theta$ and $\Theta$ are given by $r_1$ followed by the inclusion $\Y^\circ \inj \Y$, so
\begin{eqn}
	\Gamma_1 \ast \Gamma_2
	= \set{2\pi i} \subset \Y \cong \X_1
\fullstop
\end{eqn}
Thus the pair $(2\pi i, 0)$ is obstructed and the pair $(0, 0)$ is regular, although both project to $0$.

Now replace $\X_2$ by the disc $|v| < 1/4$ about the same origin.
For $|z| < 1/4$, every point $(u, v)$ of the addition fibre satisfies $|e^u - 1| = |z - v| < 1/2$.
The components of $\pi_1^{-1} (\set{\zeta \in \CC \mid |\zeta| < 1/2})$ containing $0$ and $2\pi i$ are distinct, so for $x_1$ sufficiently close to $2\pi i$ the two prescribed endpoints already lie in different components of the addition fibre on $\X_1 \times \X_2$.
Thus $\Theta$ is now a covering with no sheets over $(2\pi i, 0)$, and this point of $\hat{\Gamma}_1$ lies outside $\Gamma_1 \ast \Gamma_2$.
\end{example}

\begin{example}[the two covering loci can differ]
\label{261204.155330.370}
Take $\X_1 = \X_2 = \S$, where $\S = \CC$ with origin $0$ and projection $\pi_\S(w) = e^w - 1$, and take $\Gamma_1 = \Gamma_2 = \emptyset$.
Because $\S$ is simply connected, we may identify both universal covers with $\S$ itself.
Recall from \autoref{261112.164427.836} that the connected components of $\Y$ are the curves $\Y_k$ given by $x_2 - x_1 = 2\pi i k$ for $k \in \ZZ$.
The image of $\theta$ lies in $\Y_0$ because the convolution Riemann surface is connected and its origin maps to $(0, 0)$.
Thus $\theta^{-1} (\Y_1)$ is empty.
Every disc in $\Y_1$ therefore trivialises $\theta$ with empty fibre, so $\Y_1 \subset \sfop{Reg} (\theta)$.

Consider the point $y_0 = (\pi i, 3\pi i) \in \Y_1$, whose common projection is $-2$.
The fibre $\M_{y_0}$ is given by $e^u + e^v = 0$, so its components are the lines $v - u = (2k + 1)\pi i$.
Its prescribed endpoints $(0, 3\pi i)$ and $(\pi i, 0)$ lie on different lines.
Consequently, $\Theta^{-1}(y_0) = \emptyset$.

For a nearby endpoint pair with common projection $z \neq -2$, the fibre $e^u + e^v = z + 2$ is connected.
Indeed, the coordinate $w = e^u$ exhibits it as the covering of $\CC \setminus \set{0, z + 2}$ obtained by taking logarithms of both $w$ and $z + 2 - w$.
Meridians about $0$ and $z + 2$ change the two logarithms independently by $2\pi i$, so the monodromy is transitive.
Thus the prescribed endpoints can be joined in every such fibre, and the corresponding fibres of $\Theta$ are nonempty.
It follows that
\begin{eqn}
	y_0 \in \sfop{Reg} (\theta) \setminus \sfop{Reg} (\Theta)
\fullstop
\end{eqn}
Here the difference occurs on a component of $\Y$ which is disjoint from the image of the convolution Riemann surface.
\end{example}

To bound the two obstruction sets, consider the family
\begin{eqn}
	q_0 : \N \coleq \Y^\circ \times_\CC (\U_1 \times \U_2) \too \Y^\circ
\fullstop{,}
\end{eqn}
where the map from $\U_1 \times \U_2$ to $\CC$ sends $(u_1, u_2)$ to $\pi_1(u_1) + \pi_2(u_2)$.
Write $\sfop{Bif} (q_0)$ for the locus where $q_0$ fails to be topologically locally trivial.

\begin{proposition}
\label{261204.155347.391}
We have
\begin{eqn}
	(\Gamma_1 \ast \Gamma_2) \cap \Y^\circ \subset \sfop{Bif} (q_0)
\fullstop
\end{eqn}
\end{proposition}

\begin{proof}
Choose a disc $\V \subset \Y^\circ$ about $y$ over which $q_0$ is trivial, and write $\F$ for its fibre at $y$.
Lifting the two coordinates to $\tilde{\X}_1 \times \tilde{\X}_2$ gives a covering of $\V \times \F$.
Because $\V$ is contractible, this covering is isomorphic over $\V \times \F$ to $\V \times \tilde{\F}$ for a fixed covering $\tilde{\F} \to \F$.

The endpoint covering $R$ also trivialises over $\V$.
On each sheet of $R$, the two endpoint sections give continuous maps from $\V$ to $\tilde{\F}$.
Contracting $\V$ to $y$ traces a path for each endpoint.
Adjoining the reverse of the initial endpoint path and the forward terminal endpoint path to a chain over $v$ identifies its class with a class over $y$.
These identifications vary continuously in the local charts of the homology groupoid and have inverses given by reverse transport.
Taking all sheets of $R$ therefore trivialises $\Theta$ over $\V$.
\end{proof}

It now suffices to find neighbourhoods over which the family $q_0$ is topologically trivial.
When the two projections are coverings away from closed discrete sets $\B_i$, this can be done in the plane by moving the points of $z - \B_2$ while keeping the points of $\B_1$ fixed.
Such a deformation is possible locally in $z$ whenever $z$ lies outside the closure of $\B_1 + \B_2$.

\begin{theorem}[a bound for the convolution of prescribed singularities]
\label{261203.102503.172}
For $i = 1, 2$, let $\sfop{Bif} (\pi_i)$ denote the set of values over which $\pi_i$ fails to be a covering, and put
\begin{eqn}
	\B_i \coleq \pi_i (\Gamma_i) \cup \sfop{Bif} (\pi_i)
\fullstop
\end{eqn}
Suppose that $\B_1$ and $\B_2$ are closed and discrete.
Then
\begin{eqn}
	\sfop{Bif} (\theta)
	\subset \Gamma_1 \ast \Gamma_2
	\subset \hat{\Gamma}_1 \cup \hat{\Gamma}_2 \cup \alpha^{-1} \big( \overline{\B_1 + \B_2} \big)
\fullstop
\end{eqn}
If $\B_1 + \B_2$ is closed and discrete, then both closed subsets are closed and discrete in $\Y$, and both $\alpha \circ \theta$ and $\alpha \circ \Theta$ are coverings over the complement of $\B_1 \cup \B_2 \cup (\B_1 + \B_2)$.
\end{theorem}

\begin{proof}
Take $y_0 \in \Y^\circ$ with $z_0 \coleq \alpha(y_0) \notin \overline{\B_1 + \B_2}$.
If both sets are nonempty, the distance between $\B_1$ and $z_0 - \B_2$ is the distance from $z_0$ to $\B_1 + \B_2$, which is positive.
Choose a smooth function $\chi : \CC \to [0, 1]$ with bounded derivative which is zero near $\B_1$ and one near $z_0 - \B_2$.
Such a function may be obtained by smoothing the indicator of a sufficiently small fixed-radius neighbourhood of $z_0 - \B_2$.
If either set is empty, a constant function suffices.

For $z$ near $z_0$, put
\begin{eqn}
	h_z(u) \coleq u + (z - z_0)\chi(u)
\qqtext{and}
	k_z(v) \coleq z - h_z(z_0 - v)
\fullstop
\end{eqn}
These are diffeomorphisms for $|z - z_0|$ sufficiently small because their differences from the identity have Lipschitz constant less than one.
Replacing $z$ by $z_0 + t(z - z_0)$ for $0 \leq t \leq 1$ gives isotopies from the identity which are stationary near $\B_1$ and $\B_2$, respectively.
The isotopies lift over $\CC \setminus \B_i$ by the covering hypothesis.
Their lifts are stationary near $\pi_i^{-1}(\B_i)$ and hence extend by the identity across $\pi_i^{-1}(\B_i)$.
In particular, the lifted diffeomorphisms preserve $\U_i$.

If $u + v = z_0$, then $h_z(u) + k_z(v) = z$.
Thus the lifted diffeomorphisms give a local trivialisation of $q_0$ about $y_0$, and \autoref{261204.155347.391} gives $y_0 \in \sfop{Reg} (\Theta)$.
This proves the inclusions.

If $\B_1 + \B_2$ is closed and discrete, so is $\sfSigma \coleq \B_1 \cup \B_2 \cup (\B_1 + \B_2)$.
The inclusions put both subsets in the closed discrete set $\alpha^{-1}(\sfSigma)$.
Over a sufficiently small disc in $\CC \setminus \sfSigma$, the endpoint pairs form a union of copies of the disc because both $\pi_i$ are coverings there.
On each copy, $\Theta$ is a covering and hence trivial because the disc is simply connected.
Taking all copies gives the assertion for $\alpha \circ \Theta$, and taking the sheets in the distinguished component gives the assertion for $\alpha \circ \theta$.
\end{proof}

\subsection{The Planar Formula}
\label{261203.151625.791}

Suppose now that $\X_1 = \X_2 = \CC$ with their standard projections and origins, and that $\Gamma_1, \Gamma_2$ are closed discrete subsets avoiding $0$.
Then $\Y \cong \CC$, and projection to the first coordinate identifies the fibre of $q_0$ over $z \in \Y^\circ$ with
\begin{eqn}
	\F_z \coleq \CC \setminus \big( \Gamma_1 \cup (z - \Gamma_2) \big)
\fullstop
\end{eqn}
The prescribed endpoints in this coordinate are $0$ and $z$.
As $z$ varies, the puncture $a \in \Gamma_1$ stays fixed and the puncture $z - b$ corresponding to $b \in \Gamma_2$ moves.
The two coincide precisely when $z = a + b$.
In this setting every such collision can already be detected by continuation of an ordinary convolution germ.

\begin{corollary}[the planar formula]
\label{261204.155404.966}
Under the identification $\Y \cong \CC$, the covering loci of $\theta$ and $\Theta$ coincide, so $\Gamma_1 \circast \Gamma_2 = \Gamma_1 \ast \Gamma_2$.
Moreover,
\begin{eqn}
	\Gamma_1 \ast \Gamma_2
	= \Gamma_1 \cup \Gamma_2 \cup \overline{\Gamma_1 + \Gamma_2}
\fullstop
\end{eqn}
In particular, if $\Gamma_1 + \Gamma_2$ is closed, then
\begin{eqn}
	\Gamma_1 \ast \Gamma_2
	= \Gamma_1 \cup \Gamma_2 \cup (\Gamma_1 + \Gamma_2)
\fullstop
\end{eqn}
\end{corollary}

\begin{proof}
Put $\sfSigma \coleq \Gamma_1 \cup \Gamma_2 \cup (\Gamma_1 + \Gamma_2)$.
By \autoref{261203.102503.172} with $\B_i = \Gamma_i$, we already have
\begin{eqn}
	\sfop{Bif} (\theta)
	\subset \Gamma_1 \ast \Gamma_2
	\subset \overline{\sfSigma}
\fullstop
\end{eqn}
Because $\sfop{Bif} (\theta)$ is closed, it suffices to show that it contains $\sfSigma$.

We claim that every polygonal path $\gamma : [0, 1] \to \CC$ starting at $0$ and avoiding $\sfSigma$ at positive times lifts from the distinguished origin.
Lift a short initial segment $[0, \varepsilon]$ in the origin chart.
To continue the lift, write $d_i(w) \coleq \operatorname{dist} (w, \Gamma_i)$, taking $d_i \equiv 1$ if $\Gamma_i$ is empty, and consider the time-dependent vector field
\begin{eqn}
	V_t(u) \coleq \frac{d_1(u)}{d_1(u) + d_2 (\gamma(t) - u)} \, \gamma'(t)
\fullstop
\end{eqn}
The denominator is positive for $t \geq \varepsilon$ because $\gamma(t) \notin \Gamma_1 + \Gamma_2$.
On each linear segment the field is locally Lipschitz in $u$, and its speed is bounded by $|\gamma'(t)|$, so its flow exists throughout the segment in both directions.
The flow fixes each $a \in \Gamma_1$ and carries $\gamma(\varepsilon) - b$ to $\gamma(t) - b$ for each $b \in \Gamma_2$, because $t \mapsto \gamma(t) - b$ is the trajectory through that puncture.
It therefore identifies $\F_{\gamma(\varepsilon)}$ with $\F_{\gamma(t)}$ continuously along the path.
As in the proof of \autoref{261204.155347.391}, this trivialisation lifts to the covering of the fibres, where adjoining the reversed trace of the initial endpoint and the forward trace of the terminal endpoint continues the chain class along $\gamma$.

Because $\sfSigma$ is countable, every $v \in \CC \setminus \sfSigma$ can be joined to $0$ by a polygonal path avoiding $\sfSigma$ at positive times.
Indeed, one can choose an intermediate vertex outside the countably many lines through either endpoint and a distinct point of $\sfSigma$.
The lifting assertion therefore shows that the image of $\theta$ is dense in $\CC$.
Its fibres over $\Gamma_1 \cup \Gamma_2$ are empty, so $\theta$ fails to be a covering over every point of $\Gamma_1 \cup \Gamma_2$.

It remains to consider $z_0 \coleq a + b$ with $a \in \Gamma_1$, $b \in \Gamma_2$, and $z_0 \notin \Gamma_1 \cup \Gamma_2$.
Pull $1/(z - a)$ and $1/(z - b)$ back to $\tilde{\X}_1$ and $\tilde{\X}_2$, respectively, and denote the resulting functions by $f$ and $g$.
Partial fractions give the ordinary convolution germ
\begin{eqn}
	(\hat{f} \ast \hat{g})(z)
	= \frac{\log (1 - z/a) + \log (1 - z/b)}{z - z_0}
\fullstop{,}
\end{eqn}
where both logarithms vanish at $0$ and the quotient is taken with its removable extension if $z_0 = 0$.

Suppose that $\theta$ is trivial over a disc $\V$ centred at $z_0$ and disjoint from $\Gamma_1 \cup \Gamma_2$.
Choose $v \in \V \setminus \sfSigma$ and a polygonal path from $0$ to $v$ avoiding $\sfSigma$ at positive times.
Choose also a polygonal loop based at $v$ avoiding $\sfSigma$, of winding number one about $a$ and, if $a \neq b$, of winding number zero about $b$.
Such paths exist even if $\sfSigma$ is dense, because it is countable.
Indeed, one may perturb the vertices of a polygonal path or loop by arbitrarily small amounts so that its open segments miss a prescribed countable set, while keeping its endpoints and its winding numbers about $a$ and $b$ fixed.

Lift the path to $v$ first on its own and then followed by this loop.
Both lifts start at the distinguished origin, so their terminal points determine two branches of $f \ast g$ in $\theta^{-1}(v)$.
By the logarithmic formula, the difference of their germs at $v$, in the order of the second minus the first, is
\begin{eqn}
	\frac{2\pi i}{z - z_0} \quad \text{if $a \neq b$},
\qquad
	\frac{4\pi i}{z - z_0} \quad \text{if $a = b$}
\fullstop
\end{eqn}
Triviality of $\theta$ over $\V$ would extend both germs holomorphically throughout $\V$, whereas their difference has a pole at $z_0$.
This contradiction proves $z_0 \in \sfop{Bif} (\theta)$.
Taking the closure gives the asserted formula.
\end{proof}

\begin{corollary}
\label{261204.155420.973}
The planar convolution $\Gamma_1 \ast \Gamma_2$ is closed and discrete if and only if $\Gamma_1 + \Gamma_2$ is closed and discrete.
\end{corollary}

\begin{proof}
If the sum is closed and discrete, the planar formula expresses $\Gamma_1 \ast \Gamma_2$ as a finite union of closed discrete sets.
Conversely, $\Gamma_1 + \Gamma_2$ is a subset of $\Gamma_1 \ast \Gamma_2$, and every subset of a closed discrete subset of $\CC$ is closed and discrete.
\end{proof}

\begin{corollary}[continuation along paths]
\label{261204.155428.543}
Suppose $\sfSigma \coleq \Gamma_1 \cup \Gamma_2 \cup (\Gamma_1 + \Gamma_2)$ is closed and discrete.
Every continuous path $z : [0, 1] \to \CC$ with $z(0) = 0$ and $z(t) \notin \sfSigma$ for $0 < t \leq 1$ has a unique lift to $\tilde{\X}_1 \circast \tilde{\X}_2$ from its origin.
In particular, the ordinary convolution of the two given germs admits analytic continuation along every such path.
\end{corollary}

\begin{proof}
The projection is a local biholomorphism at the distinguished origin, so a local inverse lifts a short initial segment.
By \autoref{261203.102503.172}, the projection is a covering over $\CC \setminus \sfSigma$, so the lift extends uniquely along the remainder of the path.
\end{proof}

For example, if $\Gamma_1 = \set{1}$ and $\Gamma_2 = \set{-1}$, then $\Gamma_1 \ast \Gamma_2 = \set{-1, 0, 1}$.
The ordinary convolution germ is holomorphic at $0$, and continuation around $1$ can produce a branch with a pole at $0$.
Thus $0$ is already an obstruction on the distinguished component.
This also explains why the path in \autoref{261204.155428.543} is allowed to start in $\sfSigma$.

For the self-convolution of a punctured plane, the planar formula gives a geometric form of the stability theorem of \cite[Theorem~4.1]{Sauzin2013}.

\begin{corollary}[stability for a punctured plane]
\label{261204.155448.396}
Let $\Gamma \subset \CC$ be closed and discrete with $0 \notin \Gamma$, and let $r : \tilde{\X} \to \CC \setminus \Gamma$ be the universal cover with a chosen origin $\tilde{o}$ over $0$.
Then convolution defines a product on $\cal{O} (\tilde{\X})$ if and only if $\Gamma + \Gamma \subset \Gamma$.
Equivalently, the canonical projection $\beta : \tilde{\X} \circast \tilde{\X} \to \tilde{\X}$ is an isomorphism if and only if $\Gamma + \Gamma \subset \Gamma$.

If these conditions hold, every connected component of $\tilde{\X} \ast \tilde{\X}$ is isomorphic to $\tilde{\X}$ over $\CC \setminus \Gamma$.
If, moreover, $\Gamma$ is nonempty, then $\tilde{\X} \ast \tilde{\X}$ has countably infinitely many connected components.
\end{corollary}

\begin{proof}
Suppose first that $\Gamma + \Gamma \subset \Gamma$.
Because $\Gamma$ is closed, the planar formula gives $\Gamma \ast \Gamma = \Gamma$ and $\sfop{Reg} (\Theta) = \CC \setminus \Gamma$.
Thus $\Theta$ is a covering over $\CC \setminus \Gamma$.
On each connected component of the convolution curve, the first canonical projection $\beta_1$ is a map of connected coverings over $\CC \setminus \Gamma$ with target the universal cover $\tilde{\X}$.
The covering subgroup of that component is therefore trivial, so $\beta_1$ restricts to an isomorphism onto $\tilde{\X}$.
On the distinguished component, this is the pointed isomorphism $\beta : \tilde{\X} \circast \tilde{\X} \to \tilde{\X}$.

Conversely, suppose $\beta$ is an isomorphism.
Then $\theta$ restricts over $\CC \setminus \Gamma$ to the covering $r \circ \beta$.
By \autoref{261204.155404.966}, the covering loci of $\theta$ and $\Theta$ coincide, so $\Gamma \ast \Gamma \subset \Gamma$.
The planar formula now gives $\Gamma + \Gamma \subset \Gamma$.
Equivalence with stability under convolution now follows from \autoref{261203.102448.227}.

It remains to count the components when $\Gamma$ is nonempty and $\Gamma + \Gamma \subset \Gamma$.
Choose $a \in \Gamma$ and a meridian $\mu$ about $a$ based at $0$ in $\CC \setminus (\Gamma \cup (-\Gamma))$.
Because $0 \notin \Gamma$, additive stability implies $-a \notin \Gamma$.
For each $k \in \ZZ$, the contour $\mu^k$ over $z = 0$ therefore gives a point of the convolution curve with endpoint pair $(u_k, \tilde{o})$.
Indeed, the first coordinate winds $k$ times about $a$, whereas the reflected meridian about $-a$ is contractible in $\CC \setminus \Gamma$.
Thus the points $u_k$ are all distinct.
The second projection $\tilde{\X} \times_\CC \tilde{\X} \to \tilde{\X}$ is a covering of a simply connected surface, so each of its connected components contains exactly one point over $\tilde{o}$.
Consequently, the pairs $(u_k, \tilde{o})$ lie in distinct components of the fibre product, and their convolution points lie in distinct components of $\tilde{\X} \ast \tilde{\X}$.
There are at most countably many components because the convolution curve is second-countable.
\end{proof}

\vspace{-5pt}

For $\Gamma = \set{1, 2, 3, \ldots}$, the pointed universal cover of $\CC \setminus \Gamma$ is stable under convolution because $\Gamma + \Gamma \subset \Gamma$.
For $\Gamma = \set{1}$, its pointed universal cover is again simply connected, but the collision at $1 + 1 = 2$ prevents stability.

\subsection{Admissible and Symmetric Contours}

In the planar setting, an \dfn{admissible integration contour} over $z$ is a path $h : [0, 1] \to \CC$ from $0$ to $z$ such that
\vspace{-5pt}
\enlargethispage{20pt}
\begin{eqn}
	h([0, 1]) \cap \Gamma_1 = \emptyset
\qqtext{and}
	\big( z - h([0, 1]) \big) \cap \Gamma_2 = \emptyset
\fullstop
\end{eqn}
Thus $t \mapsto (h(t), z - h(t))$ is a path with the prescribed endpoints in the fibre before passing to the universal covers.
Its first coordinate lifts from $\tilde{o}_1$ and its second coordinate lifts backwards from $\tilde{o}_2$.
Taking the homology class of the paired lifts gives a point of $\Theta^{-1}(z)$.
A deformation from the constant contour at the origin places this class in $\theta^{-1}(z)$.

\begin{proposition}[deformation of the integration contour]
\label{261204.155500.170}
Let $z : [0, 1] \to \Y^\circ$ be a continuous path and let $h_s$, $0 \leq s \leq 1$, be a continuous family of admissible integration contours over $z(s)$.
Then their lifted homology classes give a continuous lift of $z$ through $\Theta$.
If $z(0) = 0$ and $h_0$ is the constant contour at $0$, this is the lift of $z$ through $\theta$ from the distinguished origin and gives analytic continuation of the ordinary convolution germ along $z$.
\end{proposition}

\begin{proof}
The first coordinate paths all start at $0$, as do the reversed second coordinate paths.
By the covering homotopy property of $r_1$ and $r_2$, their lifts depend continuously on both parameters.
The paired paths therefore give a continuous family with the prescribed lifted endpoints, and their classes vary continuously in the local charts of the first homology groupoid.
If $h_0$ is constant at $0$, its lifted class is the distinguished identity arrow.
The entire lift then lies in $\tilde{\X}_1 \circast \tilde{\X}_2$, and the germs of $f \ast g$ along this lift give the asserted continuation.
\end{proof}

\begin{figure}[htbp]
\centering
\begin{tikzpicture}[x=1.45cm, y=1.10cm, font=\small]
  \draw[black!32, thin] (-0.20, 0) -- (4.20, 0);
  \draw[black!50, densely dashed] (1, 0.7) -- (3, -0.7);

  \draw[gc contour, domain=0:0.5, samples=51, variable=\t]
    plot ({4*\t}, {0.7*sin(360*\t)});
  \draw[gc contour, domain=0.5:1, samples=51, variable=\t]
    plot ({4*\t}, {0.7*sin(360*\t)});

  \fill (0, 0) circle (1.4pt) node[below] {$0$};
  \fill (4, 0) circle (1.4pt) node[above] {$z$};
  \fill (2, 0) circle (1.4pt) node[above right] {$z/2$};

  \fill[gcgreen] (1, 0.7) circle (1.7pt)
    node[above, black] {$h(1/4)$};
  \fill[gcgreen] (3, -0.7) circle (1.7pt)
    node[below, black] {$h(3/4)$};
\end{tikzpicture}
\caption{A symmetric integration contour.
The half-turn $u \mapsto z - u$ reverses the parametrisation and fixes the midpoint $h(1/2) = z/2$.
The contour drawn is exactly $h (t) = 4t + 0.7 i \sin (2\pi t)$.}
\label{261203.162953.304}
\end{figure}
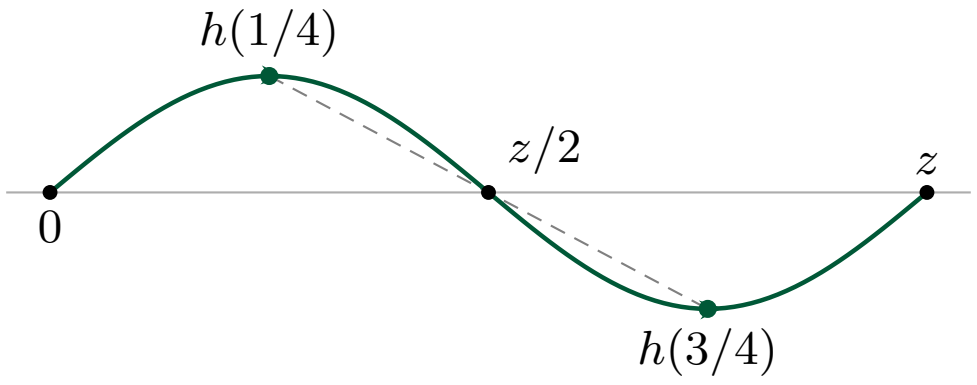

Suppose now that $\Gamma_1 = \Gamma_2 = \Omega \subset \CC$, and use the same pointed universal cover $\tilde{\X}$ of $\CC \setminus \Omega$ for both factors.
Given an admissible integration contour $h$ from $0$ to $z$, interchanging the two factors replaces its first coordinate $h(t)$ by $z - h(t)$ and interchanges its initial and terminal endpoints.
Reversing the parametrisation restores the prescribed order of the endpoints.
Thus the symmetry of convolution acts on admissible integration contours by
\begin{eqn}
	h(t) \longmapsto z - h(1 - t)
\fullstop
\end{eqn}
Its fixed contours are precisely the \dfn{symmetric integration contours}, characterised by the identity
\begin{eqn}
	h(t) + h(1 - t) = z
\qquad
	(0 \leq t \leq 1)
\fullstop
\end{eqn}
Geometrically, the half-turn about $z/2$ exchanges the points of the contour at times $t$ and $1 - t$, as illustrated in \autoref{261203.162953.304}.

\begin{proposition}[geometric interpretation of symmetric contours]
\label{261204.155515.247}
An admissible integration contour $h$ is symmetric if and only if interchanging the coordinates of its paired lift gives the same path with the opposite parametrisation.
In particular, its lifted homology class is fixed by the convolution symmetry $\tau$ of \autoref{261130.110201.101}.
More generally, for every pointed unramified Riemann surface $\X$ over $\CC$, the involution $\tau$ of $\X \ast \X$ fixes the convolution Riemann surface $\X \circast \X$ pointwise.
\end{proposition}

\begin{proof}
Let $\tilde{h}$ be the lift of $h$ from the chosen origin of $\tilde{\X}$.
If $h$ is symmetric, then the reversed second coordinate $t \mapsto z - h(1 - t)$ is precisely $h$.
By uniqueness of path lifting, the paired lift of the contour is therefore
\begin{eqn}
	c(t) = \big( \tilde{h}(t), \tilde{h}(1 - t) \big)
\fullstop
\end{eqn}
Thus $i(c(t)) = c(1 - t)$, where $i$ interchanges the two factors.
Conversely, projecting this identity to the first planar coordinate gives $z - h(t) = h(1 - t)$.
In particular, the midpoint $c(1/2)$ of a symmetric contour lies on the diagonal and has the form $(u, u)$, where $\pi(u) = z/2$.
Passing to homology gives $\tau([c]) = [-i_\ast c] = [c]$.

For the last assertion, $\tau$ fixes the origin of $\X \ast \X$ because it fixes the zero chain class there.
It therefore preserves the connected component $\X \circast \X$.
Both $\tau$ and the identity commute with the projection to $\CC$, so they agree in a projection chart about the origin.
They agree throughout $\X \circast \X$ by the Identity Theorem.
\end{proof}

This identifies the role of symmetry in the classical continuation argument.
A symmetric $\Omega$-homotopy in the sense of \cite[Definition~5.1]{Sauzin2013} deforms the integration contour whilst preserving a representative on which factor interchange is realised by reversal of the path.
When the deformation starts with a short straight segment, its final contour is a symmetrically contractile path in the terminology of \'Ecalle, as explained in \cite[\S6]{Sauzin2013}.
The straight segment represents the ordinary convolution germ, so \autoref{261204.155500.170} identifies the deformation with a lift of its endpoint path through $\theta$.
Every class reached by continuation from the origin is already fixed by $\tau$.
What the classical construction supplies is a representative exhibiting this symmetry at every stage of the continuation.

For the transport of a general convolution class, one must also allow finite chains with closed cycles in other components of the fibre.

\begin{proposition}[transport of finite chains]
\label{261204.155529.162}
Let $\beta : [0, 1] \to \Y^\circ$ be a continuous path such that the pullback of $q_0$ along $\beta$ is a topological fibre bundle.
For every $c_0 \in \Theta^{-1}(\beta(0))$, the path $\beta$ has a unique lift through $\Theta$ starting at $c_0$.
This lift admits a continuous family of finite chain representatives in the lifted fibres.
If $c_0 \in \theta^{-1}(\beta(0))$, it is also the lift through $\theta$ starting at $c_0$.
\end{proposition}

\begin{proof}
Lift $\beta$ to the endpoint covering $R$, starting at $Q(c_0)$.
The pullback of $q_0$ is trivial over the interval, and its covering obtained by lifting the two integration coordinates is therefore a product with a fixed fibre $\tilde{F}$.
In this trivialisation the prescribed endpoints trace paths $a, b : [0, 1] \to \tilde{F}$.
Choose a finite chain $c$ representing $c_0$ and write $a_s, b_s$ for the endpoint paths from time $0$ to time $s$, parametrised on $[0, 1]$.
Then $c + b_s - a_s$ has boundary $[b(s)] - [a(s)]$ and varies continuously with $s$.
At $s = 0$ the added constant paths are zero in homology, so the resulting lift starts at $c_0$.
Uniqueness follows because $\Theta$ is a local biholomorphism with Hausdorff source.
The lift stays in the connected component containing $c_0$, which gives the last assertion.
\end{proof}

\section{Convolution of Endless Riemann Surfaces}
\label{261203.155849.186}

Let $(\X, \pi)$ be an unramified Riemann surface over the complex plane.
It is naturally equipped with the following flat metric, sometimes called the \dfn{translation metric}:
\begin{eqn}
	d (x_1, x_2) \coleq \inf_\gamma \int_\gamma |\d{\pi}|
\fullstop{,}
\end{eqn}
where the infimum is taken over all piecewise smooth paths $\gamma : \I \to \X$ from $x_1$ to $x_2$.
Note that the integral $\int_\gamma |\d{\pi}|$ is nothing but the Euclidean length of the projected path $\pi \circ \gamma$.

Let $\bar{\X}$ be the metric completion of $\X$.
The projection $\pi$ is $1$-Lipschitz and therefore extends uniquely to a continuous map $\bar{\pi} : \bar{\X} \to \CC$.
Every point of $\X$ has a projection chart containing a metric ball about that point, so $\X$ is open in its metric completion $\bar{\X}$.
Therefore, the complement $\del \X = \bar{\X} \setminus \X$ is a closed subset of $\bar{\X}$ called the \textit{metric boundary} or the set of \dfn{finite-time transcendental singularities} of $\pi$.
Correspondingly, the metric boundary's image under $\bar{\pi}$ is the set of \dfn{finite-time transcendental singular values} of $\pi$.
In summary:
\begin{eqn}
	\del \X \coleq \bar{\X} \setminus \X
\qqtext{and}
	\Xi \coleq \bar{\pi} (\del \X ) \subset \CC
\fullstop
\end{eqn}

\begin{definition}[endless Riemann surface]
\label{261202.123211.158}
We call $(\X, \pi)$ an \dfn{endless Riemann surface} if $\del \X$ is a discrete subset of $\bar{\X}$.
We call $(\X, \pi)$ a \dfn{uniformly endless Riemann surface} if the set $\bar{\pi} (\del \X \cap \B) \subset \CC$ is finite for every bounded subset $\B \subset \bar{\X}$.
\end{definition}

For an unramified curve $(\X, \pi)$ over $\CC$, we take the metric completion and metric boundary component by component.
We call $(\X, \pi)$ \dfn{endless} (resp. \dfn{uniformly endless}) if each of its connected components is endless (resp. uniformly endless).
Its set of finite-time transcendental singular values is the union of the corresponding sets for its connected components.

\begin{proposition}
\label{261202.123725.218}
Every uniformly endless Riemann surface is endless.
\end{proposition}

The proof of this proposition boils down to the following lemma.

\begin{lemma}[local isolation]
\label{261202.131143.392}
Suppose $x_0 \in \del \X$ has a neighbourhood in $\bar{\X}$ in which all points of $\del \X$ project to $\bar{\pi}(x_0)$.
Then $x_0$ is isolated in $\del \X$.
\end{lemma}

\begin{proof}
Put $b \coleq \bar{\pi}(x_0)$ and choose $r > 0$ so that every point of $\del \X$ at distance less than $10r$ from $x_0$ projects to $b$.
For $x \in \X$ with $d(x,x_0) < 4r$ and $\pi(x)\ne b$, lift the straight segment from $\pi(x)$ towards $b$, starting at $x$.
Its length is less than $4r$, so the lift stays at distance less than $8r$ from $x_0$.
At any first failure of continuation the lift is Cauchy and its limit lies in $\del \X$, since a projection chart about an ordinary limit would extend the lift.
Thus the segment lifts all the way up to its terminal value and has an endpoint $q(x) \in \bar{\X}$ satisfying $d(x, q(x)) \leq |\pi(x) - b|$.

We claim that $q(x)$ is the same for all such $x$ with $d(x,x_0) < r$.
Indeed, any two of these points can be joined in $\X$ by a piecewise smooth path of length less than $3r$ avoiding the discrete set $\pi^{-1}(b)$, by making arbitrarily short detours in projection charts.
The whole path lies at distance less than $4r$ from $x_0$.
Lift the contraction $z \mapsto b + \lambda(z-b)$ of its projection, starting at $\lambda = 1$ and following each point radially towards $b$.
For $0 < \lambda \leq 1$ the lifts depend continuously on their initial points, and the resulting path has length $\lambda$ times the original length.
Letting $\lambda$ tend to zero shows that the two radial endpoints coincide.

Taking $x$ tending to $x_0$ in $d(x, q(x)) \leq |\pi(x) - b|$ shows that this common endpoint is $x_0$.
If $x_0' \in \del \X$ satisfies $d(x_0', x_0) < r/2$, then $\bar{\pi}(x_0') = b$.
Taking ordinary points $x$ tending to $x_0'$ with $\pi(x)\ne b$ in $d(x,x_0) \leq |\pi(x) - b|$ gives $x_0' = x_0$.
\end{proof}

\begin{proof}[Proof of \autoref{261202.123725.218}]
If $\X$ is uniformly endless, a bounded ball about any point $x_0 \in \del \X$ contains only finitely many boundary values.
Since $\bar{\pi}$ is continuous, a sufficiently small ball about $x_0$ contains only boundary points projecting to $b = \bar{\pi} (x_0)$.
Thus, $x_0$ is isolated in $\del \X$ by \autoref{261202.131143.392}.
\end{proof}

The converse of \autoref{261202.123725.218} is false because distinct boundary values may be reached at bounded distance on different sheets, as the following example illustrates.

\begin{example}[endless but not uniformly endless Riemann surface]
\label{261202.131832.081}
Consider the exponential projection $\pi(w) = e^w - 1$ with origin $o = 0$, and delete the points
\begin{eqn}
	w_n \coleq \log (2 + 1/n) + 2\pi i n
\qquad
	(n \geq 1)
\fullstop
\end{eqn}
Before deletion, the metric completion adds one point over $-1$.
Indeed, a Cauchy sequence whose projection tends to a value other than $-1$ eventually lies in a single sheet over a disc avoiding $-1$, whereas any two points with sufficiently small $|e^w|$ can be joined with arbitrarily small length by moving further to the left before changing sheets.
Deleting the points $w_n$ leaves the distances between the remaining points unchanged, because a path through any of the deleted points can be perturbed by arbitrarily short detours.
The metric boundary therefore consists of the point over $-1$ and the individual points $w_n$, each of which is isolated.
Thus the resulting Riemann surface is endless.

Nevertheless, the distinct values $\pi(w_n) = 1 + 1/n$ all occur at bounded distance from $o$.
Indeed, for $n \geq 2$, travel in the projected plane from $0$ to $-1 + n^{-2}$, wind $n$ times around $-1$ on the circle of radius $n^{-2}$, and then travel radially out to $1 + 1/n$.
The lift starting at $o$ tends to $w_n$, and the length of the path is $3 + (1 + 2\pi)/n - 2/n^2$.
Thus the ball of radius $4$ about $o$ in $\bar{\X}$ contains $w_n$ for all sufficiently large $n$.
These boundary points have distinct projected values $1 + 1/n$, so $\X$ is not uniformly endless.
\end{example}

\subsection{Endlessness is Preserved Under Convolution}

There are two questions about the metric boundary of the convolution curve.
The first is where its points can project in the complex plane.
The second is whether each such point is isolated in the metric boundary of its own component, even when the projected singular values accumulate in the plane.

\begin{theorem}[convolution of endless Riemann surfaces]
\label{261202.124014.416}
Let $(\X_1, o_1, \pi_1)$ and $(\X_2, o_2, \pi_2)$ be pointed unramified curves over the complex plane.
If $\X_1$ and $\X_2$ are endless (resp. uniformly endless), then their convolution Riemann surface $\X_1 \circast \X_2$ is endless (resp. uniformly endless).
In fact, the same holds for every connected component of the convolution curve $\X_1 \ast \X_2$.
Moreover, if $\Xi_1, \Xi_2 \subset \CC$ are the sets of finite-time transcendental singular values of $\pi_1, \pi_2$, then the set $\Xi \subset \CC$ of finite-time transcendental singular values of $\pi : \X_1 \ast \X_2 \to \CC$ satisfies
\begin{eqntag}
\label{261202.124708.418}
	\Xi ~\subset~ \Xi_1 \cup \Xi_2 \cup ( \Xi_1 + \Xi_2 )
\fullstop
\end{eqntag}
\end{theorem}

The proof amounts to transporting a chain representing a point of $\X_1 \ast \X_2$ along a path in the complex plane.
Such a chain may contain closed loops in addition to a path between its prescribed endpoints.

Write $d_i$ for the flat metric on each component of $\X_i$, and put
\begin{eqn}
	\E_i \coleq \del \X_i \cup \set{o_i}
\qqtext{and}
	\D \coleq \bar{\pi}_1 (\E_1) + \bar{\pi}_2 (\E_2)
\fullstop
\end{eqn}
For every $x_i \in \X_i$, let $d_i (x_i, \E_i)$ be the distance to the part of $\E_i$ in the component containing $x_i$, with distance to the empty set understood as $+\infty$.
Put
\begin{eqn}
	\rho_i (x_i) \coleq \min \big( 1, d_i (x_i, \E_i) \big)
\fullstop
\end{eqn}
Along a locally piecewise smooth path $z = z(t)$ in $\CC \setminus \D$, transport a point $(x_1, x_2) = (x_1 (t), x_2 (t))$ of the fibre $\pi_1(x_1) + \pi_2(x_2) = z$ by the two differential equations
\begin{eqntag}
\label{261202.133931.156}
	\frac{\d{ \pi_i (x_i) }}{\d{t}}
	=
	\frac{\rho_i ( x_i )}{\rho_1 (x_1) + \rho_2 (x_2)} \frac{\d{z}}{\d{t}}
\fullstop
\end{eqntag}
Adding the two equations shows that $\pi_1(x_1) + \pi_2(x_2) = z$ is preserved along the transport.
At the initial endpoint $(o_1, x_2)$ of the chain, $\rho_1 (o_1) = 0$, so by uniqueness of solutions the first coordinate remains fixed at $o_1$ whilst the second one follows the lift of $z$ from $x_2$.
Similarly, at the terminal endpoint $(x_1, o_2)$, the second coordinate remains fixed at $o_2$ while the first follows the lift of $z$ from $x_1$.
On every transport interval $[t_0, t_1]$, the flat lengths of the two coordinate paths add up to the Euclidean length of the corresponding part of $z$:
\begin{eqntag}
\label{261202.135211.380}
	\int_{t_0}^{t_1} \left| \frac{\d{ \pi_1 (x_1) }}{\d{t}} \right| \d{t}
	+
	\int_{t_0}^{t_1} \left| \frac{\d{ \pi_2 (x_2) }}{\d{t}} \right| \d{t}
	=
	\int_{t_0}^{t_1} \left| \frac{\d{z}}{\d{t}} \right| \d{t}
\fullstop
\end{eqntag}

\begin{lemma}[transport of a convolution chain]
\label{261202.135630.881}
Let $z : [0,T) \to \CC \setminus \D$ be a rectifiable locally piecewise smooth path.
Every finite chain representing a point of $\X_1 \ast \X_2$ over $z(0)$ can be transported along $z$ using the differential equation \eqref{261202.133931.156}.
As $t$ tends to $T$, the transported chain converges uniformly on each simplex to a chain in $\bar{\X}_1 \times \bar{\X}_2$.
If the corresponding path in the convolution curve tends to a point of its metric boundary, then at some point of the limiting chain both coordinates belong to their respective $\E_i$ and at least one belongs to $\del \X_i$.
\end{lemma}

\begin{proof}
Fix a finite chain representing the given point of $\X_1 \ast \X_2$ over $z(0)$.
We solve \eqref{261202.133931.156} starting at each point of each simplex of this chain.
The functions $\rho_i$ are locally Lipschitz in projection charts, and the denominator is positive since $z(0) \notin \D$.
Thus the solutions exist locally, are unique, and depend continuously on their initial points.
Since the chain consists of finitely many compact simplices, all its points can be transported for a common interval of time.

Suppose the chain has been transported for $0 \leq t < t_\ast$, where $t_\ast \leq T$.
By \eqref{261202.135211.380}, the distance travelled by either coordinate between times $t_0$ and $t_1$ is at most the length of $z$ between those times.
Since $z$ is rectifiable, this length tends to zero as $t_0, t_1$ tend to $t_\ast$, independently of the initial point on the simplex.
Thus each transported simplex converges uniformly to a continuous simplex in $\bar{\X}_1 \times \bar{\X}_2$.
The limits agree at common endpoints and so define a limiting chain.

Suppose a point of this limiting chain has coordinates $(e_1, e_2)$ with $e_i \in \del \X_i$ for some $i$.
We claim that the other coordinate also belongs to its respective $\E_i$.
Indeed, write $(x_1, x_2) = (x_1(t), x_2(t))$ for the path tending to $(e_1, e_2)$.
If the denominator $\rho_1 (x_1) + \rho_2 (x_2)$ had a positive limit, it would be bounded below by some $h > 0$ for all $t$ sufficiently close to $t_\ast$.
Since $\rho_i$ is $1$-Lipschitz for the flat metric, on this interval we would have
\begin{eqn}
	\left| \frac{\d{ \rho_i (x_i) }}{\d{t}} \right|
	\leq
	\left| \frac{\d{ \pi_i (x_i) }}{\d{t}} \right|
	\leq
	\frac{\rho_i (x_i)}{h} \left| \frac{\d{z}}{\d{t}} \right|
\end{eqn}
for almost every $t$.
Now $\rho_i (x_i) > 0$ for all $t < t_\ast$ because a coordinate which reaches its origin stays there and hence cannot tend to its metric boundary.
Dividing by $\rho_i (x_i)$ and integrating from a fixed time $t_0$ on this interval gives
\begin{eqn}
	\rho_i \big(x_i(t) \big)
	\geq
	\rho_i \big(x_i(t_0) \big)
	\exp \left( -\frac{1}{h} \int_{t_0}^t \left| \frac{\d{z}}{\d{s}} \right| \d{s} \right)
\fullstop
\end{eqn}
The right-hand side stays bounded away from zero because $z$ has finite length, whereas $\rho_i(x_i(t))$ tends to zero because $e_i \in \del \X_i$.
Thus the denominator tends to zero, which means that $e_1 \in \E_1$ and $e_2 \in \E_2$.

If $t_\ast < T$, such a pair would give $z(t_\ast) = \bar{\pi}_1(e_1) + \bar{\pi}_2(e_2) \in \D$.
Therefore the whole limiting chain lies in $\X_1 \times \X_2$, and the denominator is positive at every point of it.
By compactness, the differential equations extend the transport of the entire chain beyond $t_\ast$.
This proves that the chain can be transported for all $0 \leq t < T$.

Finally, the classes of the transported chains give a lift of $z$ to $\X_1 \ast \X_2$, since the simplices vary continuously and their endpoints have the prescribed form.
If the limiting chain at $T$ lies entirely in $\X_1 \times \X_2$, it too has the prescribed endpoints and defines a point of $\X_1 \ast \X_2$.
The lifted path converges to this point: after subdividing the limiting simplices into projection charts, uniform convergence puts the corresponding transported pieces in the same charts, which is precisely the continuation used in the local charts of the first homology groupoid.
Consequently, if the lifted path tends to a point of the metric boundary, some limiting coordinate must belong to its metric boundary.
The claim above then gives the last assertion.
\end{proof}

\begin{proof}[Proof of \autoref{261202.124014.416}]
Let $\S$ be a connected component of $\X_1 \ast \X_2$, write $d$ for its flat metric, and fix $x_0 \in \del \S$.
Since $\X_1$ and $\X_2$ are endless, their metric boundaries are discrete and hence countable, as the componentwise completions are second-countable.
It follows that $\E_1$, $\E_2$, and $\D$ are countable.
The inverse image of $\D$ in $\S$ is also countable, since the projection $\pi : \S \to \CC$ is a local biholomorphism.

We shall use the following observation about paths tending to $x_0$.
Given $c \in \S$ and $\epsilon > 0$, we can join $c$ to $x_0$ by a path of length less than $d(c,x_0) + \epsilon$ whose interior lies in $\S$ and avoids $\pi^{-1}(\D)$.
Indeed, choose a sequence of points outside $\pi^{-1}(\D)$ tending to $x_0$ sufficiently rapidly, and join $c$ to the first point and each point to the next by piecewise smooth paths of length arbitrarily close to the corresponding distances.
These paths can be chosen to avoid $\pi^{-1}(\D)$ in their interiors with arbitrarily small additional length.
To see this, subdivide each path into projection discs and perturb the subdivision points away from the prescribed countable set.
Within each disc, two segments through an intermediate point suffice: the choices of intermediate point for which either segment meets the countable set in its interior lie on countably many lines.
Choosing the sequence and the additional lengths with summable errors gives the required path.

Choose $c$ over $\CC \setminus \D$ and such a path from $c$ tending to $x_0$.
By \autoref{261202.135630.881}, we can transport a chain representing $c$ along its projection.
The limiting chain contains a point $(e_1,e_2)$ with $e_i \in \E_i$ and at least one $e_i \in \del \X_i$.
Since the only point of $\E_i$ outside $\del \X_i$ is the origin $o_i$, and $\pi_i(o_i) = 0$, we obtain
\begin{eqn}
	\bar{\pi} (x_0)
	= \bar{\pi}_1 (e_1) + \bar{\pi}_2 (e_2)
	\in \Xi_1 \cup \Xi_2 \cup (\Xi_1 + \Xi_2)
\fullstop
\end{eqn}
This proves \eqref{261202.124708.418} on taking the union over the connected components of $\X_1 \ast \X_2$.

\caps{Endlessness.}
Let $\K_i \subset \bar{\X}_i$ be the image of the limiting chain under the $i$-th projection.
It is compact and meets only finitely many components.
Since $\E_i$ is closed and discrete in each component, there is a $\delta > 0$ such that the $\delta$-neighbourhood of each $\K_i$ meets $\E_i$ in a finite set $\A_i$.
Indeed, otherwise there would be a sequence of distinct points of $\E_i$ whose distances to $\K_i$ tend to zero, and compactness would give an accumulation point of $\E_i$ in $\K_i$.

Choose a point $c'$ sufficiently late on the path to $x_0$ that $d(c', x_0) < \delta/8$ and each coordinate of the transported chain lies within $\delta/4$ of the respective $\K_i$.
For every $x_0' \in \del \S$ with $d(x_0', x_0) < \delta/8$, the preceding observation gives a path from $c'$ tending to $x_0'$ of length less than $\delta/2$ whose projection avoids $\D$ before its terminal value.
Starting with the chain at $c'$, transport it along the projection of this new path.
By \eqref{261202.135211.380}, neither coordinate travels a distance greater than $\delta/2$.
Thus the coordinates of the limiting chain still lie in the chosen $\delta$-neighbourhoods, and \autoref{261202.135630.881} gives
\begin{eqn}
	\bar{\pi} (x_0') \in \bar{\pi}_1 (\A_1) + \bar{\pi}_2 (\A_2)
\fullstop
\end{eqn}
Only finitely many boundary values therefore occur in this ball about $x_0$.
By continuity of $\bar{\pi}$, a smaller ball about $x_0$ contains only boundary points projecting to $\bar{\pi}(x_0)$.
Thus $x_0$ is isolated in $\del \S$ by \autoref{261202.131143.392}.

\caps{Uniform endlessness.}
Suppose now that $\X_1$ and $\X_2$ are uniformly endless.
Fix $c \in \S$ over $\CC \setminus \D$, choose a chain representing $c$, and let $\K_i \subset \X_i$ be its compact coordinate images.
Fix $L > 0$.
Every $x_0 \in \del \S$ with $d(c,x_0) \leq L$ can be approached from $c$ by a path as above of length less than $L + 1$.
By \eqref{261202.135211.380}, the coordinates of the limiting chain lie in the $(L + 1)$-neighbourhoods of the respective $\K_i$.
Each such neighbourhood meets only finitely many components and is bounded in each of them.
By uniform endlessness, the points of $\E_i$ in this neighbourhood project to a finite set of values depending only on the chosen chain and $L$.
By \autoref{261202.135630.881}, $\bar{\pi}(x_0)$ belongs to the sum of these two finite sets.
Since every bounded subset of $\bar{\S}$ is contained in a ball about $c$, this proves that $\S$ is uniformly endless.
\end{proof}

\subsection{Convolution and the Length Filtration}
\label{261203.144906.207}

On the distinguished component $\X_1 \circast \X_2 \subset \X_1 \ast \X_2$, the length identity \eqref{261202.135211.380} gives a more precise form of the inclusion \eqref{261202.124708.418} in \autoref{261202.124014.416} which takes into account the distance travelled from the origin.
To state it, let us define, for any pointed unramified Riemann surface $(\X, o, \pi)$ over $\CC$ and any length $L \geq 0$, the set
\begin{eqn}
	\Xi (L) \coleq \set[\Big]{\bar{\pi} (x_0) ~\Big|~ x_0 \in \del \X, ~ d(o, x_0) < L}
\qquad
	(L \geq 0)
\fullstop
\end{eqn}
Thus $\Xi (L)$ consists of the boundary values which can be approached from $o$ along a path of length less than $L$.
Consequently, the surface $\X$ is uniformly endless if and only if $\Xi (L)$ is finite for every $L > 0$.

For the two pointed curves in \autoref{261202.124014.416}, write $\Xi_i (L)$ for the corresponding sets on the components of the origins $o_i$, and write $\Xi (L)$ for the corresponding set on $\X_1 \circast \X_2$.

\begin{corollary}[convolution with a length bound]
\label{261202.154641.164}
If $\X_1$ and $\X_2$ are endless, then for every $L > 0$ we have
\begin{eqn}
	\Xi (L)
	~\subset~
	\Xi_1 (L) \cup \Xi_2 (L)
	\cup
	\bigcup_{\substack{L_1, L_2 > 0 \\ L_1 + L_2 = L}}
	\big( \Xi_1 (L_1) + \Xi_2 (L_2) \big)
\fullstop
\end{eqn}
\end{corollary}

\begin{proof}
Write $o$ for the origin of $\X_1 \circast \X_2$, and take $x_0 \in \del (\X_1 \circast \X_2)$ with $d(o, x_0) < L$.
As in the proof of \autoref{261202.124014.416}, choose a rectifiable locally piecewise smooth path from $o$ tending to $x_0$ of length less than $L$ whose projection avoids $\D$ at all positive times before its endpoint.

At a sufficiently early positive time, the path is still in the distinguished projection chart about $o$.
Write $z_\ast$ for its projected value at that time.
In the two origin charts, the convolution class over $z_\ast$ is represented by the straight contour with projected coordinates $s z_\ast$ and $(1-s) z_\ast$, where $0 \leq s \leq 1$.
For each point of this contour, the sum of the distances of its coordinates from the respective origins is at most $s |z_\ast | + (1-s) |z_\ast | = |z_\ast |$.
This is at most the length already travelled from $o$.

Transport the contour along the projection of the remainder of the path.
By \autoref{261202.135630.881}, the limiting chain contains a point $(e_1, e_2)$ with $e_i \in \E_i$ and at least one $e_i \in \del \X_i$.
By \eqref{261202.135211.380}, the sum of the lengths travelled by the two coordinates during transport equals the length of the remaining part of the path.
Consequently,
\begin{eqn}
	d_1 (o_1, e_1) + d_2 (o_2, e_2) < L
\qqtext{and}
	\bar{\pi} (x_0) = \bar{\pi}_1 (e_1) + \bar{\pi}_2 (e_2)
\fullstop
\end{eqn}
If $e_2 = o_2$, then $\bar{\pi} (x_0) = \bar{\pi}_1 (e_1) \in \Xi_1 (L)$, and similarly if $e_1 = o_1$.
If both coordinates belong to their metric boundaries, choose $L_i > d_i (o_i, e_i)$ with $L_1 + L_2 = L$.
Then $\bar{\pi}_i (e_i) \in \Xi_i (L_i)$, proving the inclusion.
\end{proof}

\begin{figure}[htbp]
\centering
\begin{tikzpicture}[x=5cm, y=5cm, font=\small]
  \draw[black!30, thin] (-0.12, 0) -- (1.39, 0);

  \draw[gc contour] (0, 0) -- (0.70, 0);
  \draw[gc contour] (0.70, 0) -- (0.40, 0);
  \draw[gc contour] (0.70, 0) arc (180:540:0.30);

  \draw[black!50, densely dashed] (1, 0) -- (1, 0.30);
  \node[right] at (1, 0.15) {$r$};

  \fill (0, 0) circle (1.4pt) node[below=2pt] {$0$};
  \fill (0.70, 0) circle (1.4pt) node[below left=2pt] {$1-r$};
  \draw[gc puncture] (1, 0) circle (2pt);
  \node[below=2pt] at (1, 0) {$1$};
\end{tikzpicture}
\caption{A continuation path from $0$ back to $0$ with one positive turn around $1$.
Its length is $2(1-r) + 2\pi r$.
The returning branch has a pole at the starting value.}
\label{261203.163249.345}
\end{figure}
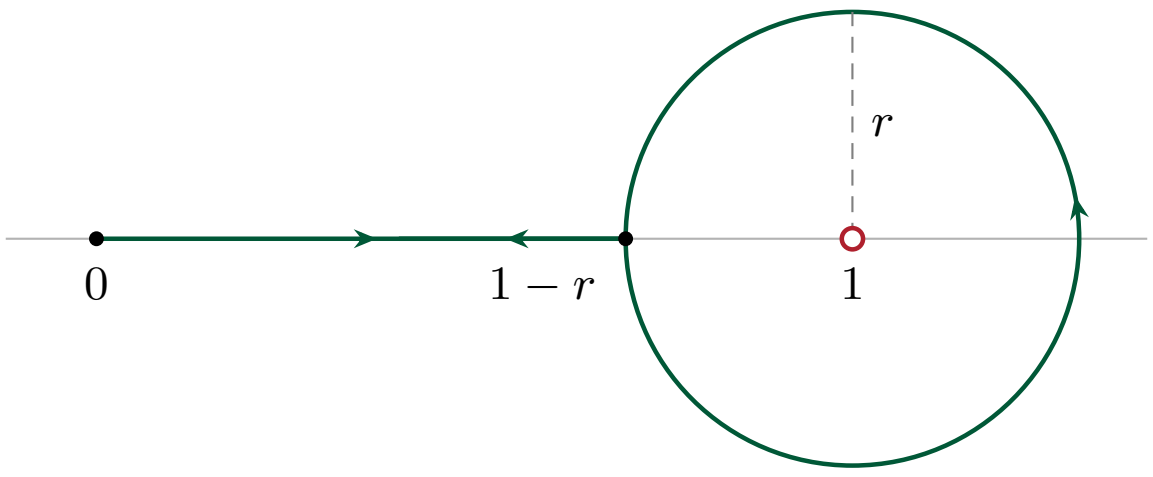

Consider again the punctures $\Gamma_1 = \set{1}$ and $\Gamma_2 = \set{-1}$ from \ref{261203.151625.791}, and take the pointed universal covers of their complements.
In this case $0 \in \Xi (L)$ precisely when $L > 2$.
Indeed, the only way to obtain $0$ in the bound of \autoref{261202.154641.164} is as $1 + (-1)$, and each puncture is at distance $1$ from its respective origin.
To see that the bound is sharp, take the path in \autoref{261203.163249.345}: follow the real segment from $0$ to $1-r$, go once anticlockwise around the circle of radius $r$ about $1$, and return along the same segment, where $0 < r < 1$.
The convolution germ of $1/(z-1)$ and $1/(z+1)$ is $\log (1-z^2)/z$, with its removable extension at $0$.
Going around the circle adds $2\pi i/z$, so on the return segment the continued branch has a pole at $0$.
The lift therefore tends to a metric-boundary point over $0$, and the length of the path is $2(1-r) + 2\pi r$, which tends to $2$ as $r \to 0$.

\subsection{Convolution of \texorpdfstring{$\Omega$}{𝛀}-Endless Riemann Surfaces}
\label{261203.151746.988}

We now use the sets $\Xi (L)$ introduced in \ref{261203.144906.207} to express \autoref{261202.154641.164} in the language of discrete filtered sets of \cite[\S\S2--3]{KamimotoSauzin2020}.
A \dfn{discrete filtered set} is an increasing family $\Omega = (\Omega_L)_{L \geq 0}$ of finite subsets of $\CC$ such that $\Omega_\delta = \emptyset$ for some $\delta > 0$.
Put
\begin{eqn}
	\widetilde{\Omega}_L \coleq \bigcap_{\epsilon > 0} \Omega_{L + \epsilon}
\fullstop
\end{eqn}
For a Lipschitz path $\gamma : [0, T] \to \CC$ starting at $0$, write $\ell_\gamma(t)$ for the Euclidean length of $\gamma$ up to time $t$.
The path is \dfn{$\Omega$-allowed} if $\gamma(t) \notin \widetilde{\Omega}_{\ell_\gamma(t)}$ for every $t \in [0, T]$.
A pointed unramified Riemann surface $(\X, o, \pi)$ is \dfn{$\Omega$-endless} if every $\Omega$-allowed path lifts to $\X$ from $o$, including its terminal point.

\begin{proposition}[uniform endlessness is $\Omega$-endlessness]
\label{261202.141617.736}
A pointed unramified Riemann surface $(\X, o, \pi)$ is uniformly endless if and only if it is $\Omega$-endless for some discrete filtered set $\Omega$.
In fact, if $\X$ is uniformly endless, we can take $\Omega_L = \Xi (L)$; conversely, if $\X$ is $\Omega$-endless, then $\Xi (L) \subset \Omega_L$ for every $L \geq 0$.
\end{proposition}

\begin{proof}
Suppose first that $\X$ is uniformly endless and put $\Omega_L \coleq \Xi (L)$.
The sets $\Omega_L$ are finite and increasing, and a projection chart about $o$ gives $\Omega_\delta = \emptyset$ for some $\delta > 0$.
If a Lipschitz path starting at $0$ first fails to lift at elapsed length $L$, its lift tends to a point $x_0 \in \del \X$ with $d(o, x_0) \leq L$.
Thus $\bar{\pi} (x_0) \in \Xi (T)$ for every $T > L$, so the projected value at the first failure belongs to $\widetilde{\Omega}_L$.
It follows that every $\Omega$-allowed path lifts to $\X$ from $o$, including its terminal point.

Conversely, suppose that $\X$ is $\Omega$-endless and take $x_0 \in \del \X$ with $d(o, x_0) < L$.
Suppose $\bar{\pi}(x_0) \notin \Omega_L$.
Because $\Omega_L$ is finite and $\pi$ has discrete fibres on a second-countable surface, $\pi^{-1} (\Omega_L)$ is countable.
Choose $\epsilon > 0$ with $d(o,x_0) + \epsilon < L$.
The short-path argument in the proof of \autoref{261202.124014.416} gives a path from $o$ tending to $x_0$ of length less than $d(o,x_0) + \epsilon$ whose interior avoids $\pi^{-1} (\Omega_L)$.
Parametrise its projection by arclength and include its terminal value $\bar{\pi} (x_0)$.
The resulting path is $\Omega$-allowed because $\widetilde{\Omega}_s \subset \Omega_L$ for every $s < L$ and the filtration is empty near length zero.
Yet its lift tends to $x_0$, which contradicts $\Omega$-endlessness.
Hence $\Xi (L) \subset \Omega_L$ for every $L \geq 0$, proving uniform endlessness.
\end{proof}

Recall from \cite[\S2.4]{KamimotoSauzin2020} that the filtered sum $\Omega_1 \ast \Omega_2$ of two discrete filtered sets is given by
\begin{eqn}
	(\Omega_1 \ast \Omega_2)_L
	\coleq
	(\Omega_1)_L \cup (\Omega_2)_L
	\cup
	\bigcup_{\substack{L_1, L_2 \geq 0 \\ L_1 + L_2 = L}}
	\big( (\Omega_1)_{L_1} + (\Omega_2)_{L_2} \big)
\fullstop
\end{eqn}

\begin{corollary}[convolution of $\Omega$-endless Riemann surfaces]
\label{261202.141633.614}
If $(\X_i, o_i, \pi_i)$ is $\Omega_i$-endless for $i = 1, 2$, then $\X_1 \circast \X_2$ is $(\Omega_1 \ast \Omega_2)$-endless.
\end{corollary}

\begin{proof}
By \autoref{261202.141617.736}, the two surfaces are uniformly endless and $\Xi_i (L) \subset (\Omega_i)_L$ for every $L \geq 0$.
Applying \autoref{261202.154641.164} on the distinguished component gives
\begin{eqn}
	\Xi (L) \subset (\Omega_1 \ast \Omega_2)_L
\qquad
	(L \geq 0)
\fullstop
\end{eqn}
By \autoref{261202.124014.416}, this component is uniformly endless, so \autoref{261202.141617.736} shows that it is $\Omega$-endless for the filtration $\Omega_L \coleq \Xi (L)$.
Every $(\Omega_1 \ast \Omega_2)$-allowed path is $\Omega$-allowed by the displayed inclusion and therefore lifts to the convolution Riemann surface $\X_1 \circast \X_2$ from its origin, including its terminal point.
\end{proof}

\subsection{Endless Continuation with Prescribed Singularities}

We return to the setting of \autoref{261204.155219.123}.
Given prescribed singularities $\Gamma_i \subset \X_i$, we constructed the curve $\tilde{\X}_1 \ast \tilde{\X}_2$ on which the convolution products of multivalued holomorphic functions on the complements $\X_i \setminus \Gamma_i$ are single-valued.
In this subsection, we give conditions under which this convolution curve is endless.

We first express $\Gamma_1 \ast \Gamma_2$ in terms of the metric boundary of the convolution curve.
The comparison holds for any morphism of unramified curves over $\CC$.

\begin{proposition}[the covering locus and the metric boundary]
\label{261204.155604.217}
Let $p : \S \to \Y$ be a morphism of unramified curves over $\CC$, and take their metric completions component by component.
Then $p$ extends to a continuous map $\bar{p} : \bar{\S} \to \bar{\Y}$, and
\begin{eqn}
	\sfop{Bif} (p)
	= \overline{\bar{p} (\del \S) \cap \Y}
\fullstop{,}
\end{eqn}
where the closure is taken in $\Y$.
\end{proposition}

Note that, as in \autoref{261204.155241.981}, we allow the fibre over an evenly covered neighbourhood to be empty.

\begin{proof}
Because $p$ preserves the lengths of paths, it is $1$-Lipschitz on each component and hence extends to the metric completion.
Suppose first that a projection disc $\V \subset \Y$ is evenly covered by $p$, and take $y \in \V$.
If a Cauchy sequence in $\S$ has images tending to $y$, these images eventually lie in a smaller disc whose closure is contained in $\V$.
Any path joining points on different sheets over this smaller disc must project to a path leaving $\V$, so its length is bounded below by the distance from the smaller disc to the boundary of $\V$.
Thus the Cauchy sequence eventually lies on one sheet and converges there to its point over $y$.
It follows that $\V$ is disjoint from $\bar{p} (\del \S)$.

Conversely, let $\V$ be a projection disc disjoint from $\bar{p} (\del \S)$, and fix its centre $y$.
Given a straight segment in $\V$ and a point over its initial endpoint, the lift starting at that point extends over the entire closed segment.
Indeed, at any first failure of continuation the lift is Cauchy because the segment has finite length.
Its limit in $\bar{\S}$ projects into $\V$, so it belongs to $\S$, where a local inverse of $p$ extends the lift.

For each $s \in p^{-1}(y)$, lifting the radial segments from $y$ gives a section of $p$ over $\V$.
These sections are continuous by local uniqueness and continuous dependence of the lifts along each compact segment, and hence holomorphic because $p$ is a local biholomorphism.
Lifting the reversed segments shows that their images are disjoint and exhaust $p^{-1}(\V)$.
Thus $\V$ is evenly covered.
Taking the union of such discs proves the formula.
\end{proof}

Applying \autoref{261204.155604.217} to $\Theta$ and $\theta$ with target $\Y$ gives
\begin{eqn}
	\Gamma_1 \ast \Gamma_2
	= \overline{\bar{\Theta} \big( \del (\tilde{\X}_1 \ast \tilde{\X}_2) \big) \cap \Y}
\qqtext{and}
	\sfop{Bif} (\theta)
	= \overline{\bar{\theta} \big( \del (\tilde{\X}_1 \circast \tilde{\X}_2) \big) \cap \Y}
\fullstop{,}
\end{eqn}
where both closures are taken in $\Y$.

\begin{lemma}
\label{261204.155616.395}
Let $(\X, \pi)$ be an unramified endless Riemann surface over $\CC$, and let $\Gamma \subset \X$ be closed and discrete in $\bar{\X}$.
Then the universal cover $\tilde{\X}$ of $\X \setminus \Gamma$, equipped with the induced projection to $\CC$, is endless.
If $\X$ is uniformly endless and $\pi (\Gamma \cap \B)$ is finite for every bounded subset $\B \subset \bar{\X}$, then $\tilde{\X}$ is uniformly endless.
\end{lemma}

\begin{proof}
Write $r : \tilde{\X} \to \X \setminus \Gamma$ for the universal covering.
Viewed as a map to $\X$, it preserves the lengths of paths and hence extends to a $1$-Lipschitz map $\bar{r} : \overline{\tilde{\X}} \to \bar{\X}$.
We first show that
\begin{eqn}
	\bar{r} (\del \tilde{\X}) \subset \del \X \cup \Gamma
\fullstop
\end{eqn}
Indeed, suppose a Cauchy sequence in $\tilde{\X}$ projects to a point of $\X \setminus \Gamma$ in the limit.
Choose a projection disc about that point contained in $\X \setminus \Gamma$.
A tail of the sequence projects into the concentric disc of half the radius and lies in a single sheet over the larger disc, because a path between different sheets must leave the larger disc.
The sequence therefore converges in $\tilde{\X}$.

Now take $x_0 \in \del \tilde{\X}$ and put $a \coleq \bar{r}(x_0)$.
Because $\del \X \cup \Gamma$ is closed and discrete in $\bar{\X}$, some neighbourhood of $a$ meets this set only at $a$.
Its inverse image under $\bar{r}$ is a neighbourhood of $x_0$ in which every metric-boundary point projects to the same value $\bar{\pi}(a)$ in $\CC$.
Thus $x_0$ is isolated by \autoref{261202.131143.392}.

Finally, let $\tilde{\B} \subset \overline{\tilde{\X}}$ be bounded and put $\B \coleq \bar{r}(\tilde{\B})$.
Then $\B$ is bounded, and the boundary values occurring in $\tilde{\B}$ belong to
\begin{eqn}
	\bar{\pi} (\del \X \cap \B) \cup \pi (\Gamma \cap \B)
\fullstop
\end{eqn}
Under the hypotheses of the last assertion both sets are finite.
\end{proof}

\begin{corollary}[endless continuation with prescribed singularities]
\label{261204.155629.362}
Let $(\X_1, o_1, \pi_1)$ and $(\X_2, o_2, \pi_2)$ be pointed unramified endless Riemann surfaces over $\CC$.
Suppose each $\Gamma_i \subset \X_i$ is closed and discrete in $\bar{\X}_i$ and avoids $o_i$, and write $\tilde{\X}_i$ for the pointed universal cover of $\X_i \setminus \Gamma_i$.
Then every connected component of $\tilde{\X}_1 \ast \tilde{\X}_2$ is endless.

In particular, let $\hat{f}$ and $\hat{g}$ be holomorphic germs at the respective origins admitting analytic continuation along every path in the corresponding complements.
Their ordinary convolution germ $\hat{f} \ast \hat{g}$ admits analytic continuation to a holomorphic function on the endless Riemann surface $\tilde{\X}_1 \circast \tilde{\X}_2$.

If each $\X_i$ is uniformly endless and $\pi_i (\Gamma_i \cap \B)$ is finite for every bounded subset $\B \subset \bar{\X}_i$, then every connected component of $\tilde{\X}_1 \ast \tilde{\X}_2$ is uniformly endless.
\end{corollary}

\begin{proof}
By \autoref{261204.155616.395}, the two universal covers are endless, and under the additional hypotheses they are uniformly endless.
Applying \autoref{261202.124014.416} gives the assertions about their convolution curve.
The continuations of $\hat{f}$ and $\hat{g}$ determine holomorphic functions $f$ and $g$ on $\tilde{\X}_1$ and $\tilde{\X}_2$, respectively.
By construction, $f \ast g$ is holomorphic on $\tilde{\X}_1 \circast \tilde{\X}_2$ and has germ $\hat{f} \ast \hat{g}$ at the origin.
\end{proof}

In the planar case, one can determine exactly which points of the convolution of singularities are finite-time singular values.

\begin{corollary}[finite-time singular values in the planar case]
\label{261204.155645.568}
Let $\Gamma_1, \Gamma_2 \subset \CC$ be closed discrete subsets avoiding $0$, and let $\tilde{\X}_i$ be the pointed universal cover of $\CC \setminus \Gamma_i$.
Write $\pi : \tilde{\X}_1 \circast \tilde{\X}_2 \to \CC$ for the projection of the convolution Riemann surface.
Then
\begin{eqn}
	\bar{\pi} \big( \del (\tilde{\X}_1 \circast \tilde{\X}_2) \big)
	= \Gamma_1 \cup \Gamma_2 \cup (\Gamma_1 + \Gamma_2)
\fullstop
\end{eqn}
In particular, the planar convolution of singularities $\Gamma_1 \ast \Gamma_2$ is the closure of the set of finite-time singular values of $\pi$.
\end{corollary}

\begin{proof}
Put $\sfSigma \coleq \Gamma_1 \cup \Gamma_2 \cup (\Gamma_1 + \Gamma_2)$.
The metric-boundary values of $\tilde{\X}_i$ are precisely the points of $\Gamma_i$.
Indeed, a disc avoiding $\Gamma_i$ is evenly covered, while a finite-length path approaching a point of $\Gamma_i$ and otherwise avoiding $\Gamma_i$ lifts to a Cauchy path with no ordinary endpoint.
The inclusion
\begin{eqn}
	\bar{\pi} \big( \del (\tilde{\X}_1 \circast \tilde{\X}_2) \big) \subset \sfSigma
\end{eqn}
therefore follows from \autoref{261202.124014.416} and \autoref{261204.155616.395}.

For the reverse inclusion, recall from the proof of \autoref{261204.155404.966} that every polygonal path from $0$ avoiding $\sfSigma$ at positive times lifts from the distinguished origin.
Because $\sfSigma$ is countable, any prescribed point of $\sfSigma$ can be approached along a finite polygonal path whose interior avoids $\sfSigma$.
If its terminal point belongs to $\Gamma_1 \cup \Gamma_2$, the lift from the origin is Cauchy and has no ordinary endpoint because one of the two prescribed endpoints would project to a deleted point.
Thus every point of $\Gamma_1 \cup \Gamma_2$ is a metric-boundary value.

Now take $z_0 = a + b$ with $a \in \Gamma_1$, $b \in \Gamma_2$, and $z_0 \notin \Gamma_1 \cup \Gamma_2$.
In the proof of \autoref{261204.155404.966}, we obtained two points of the distinguished component over a common value $v \notin \sfSigma$ at which the germs of the same convolution differ by $\kappa/(z - z_0)$ for some $\kappa \neq 0$.
Continue both lifts along the same finite polygonal path from $v$ to $z_0$ whose interior avoids $\sfSigma$.
Concatenating either access path from the origin with any proper initial segment of this last path gives a lift along that segment.
Uniqueness makes these lifts compatible, and each tends to a point of the metric completion because the remaining length tends to zero.
If both had ordinary endpoints, the two convolution branches would be holomorphic at $z_0$, whereas their difference has a pole there.
Thus at least one lift tends to a metric-boundary point over $z_0$.
This proves the reverse inclusion, and the last assertion follows from the planar formula of \autoref{261204.155404.966}.
\end{proof}

The closure in the planar formula can be as large as the whole complex plane.
The following example shows how this is compatible with uniform endlessness: the finite-time singular values are dense, but only finitely many of them can be approached from the origin within any fixed length.

\begin{example}[uniformly endless convolution with empty regular locus]
\label{261204.155702.759}
Take $\X_1 = \X_2 = \CC$ with their standard projections and origins.
Choose a dense sequence $(q_n)_{n \geq 1}$ in $\CC$ such that $|q_n| \leq n$, and put
\begin{eqn}
	\Gamma_1 \coleq \set[\big]{2^n \mid n \geq 1}
\qqtext{and}
	\Gamma_2 \coleq \set[\big]{q_n - 2^n \mid n \geq 1}
\fullstop
\end{eqn}
Both sets are closed and discrete and avoid $0$, because $|q_n - 2^n| \geq 2^n - n$ tends to infinity.
Put $\sfSigma \coleq \Gamma_1 \cup \Gamma_2 \cup (\Gamma_1 + \Gamma_2)$.
By \autoref{261204.155645.568}, the finite-time singular values of the convolution Riemann surface are precisely the points of $\sfSigma$.
This set is countable and contains the dense sequence $(q_n)_{n \geq 1}$.
Consequently,
\begin{eqn}
	\Gamma_1 \ast \Gamma_2
	= \overline{\sfSigma}
	= \CC
\fullstop
\end{eqn}
Thus neither $\theta$ nor $\Theta$ is a covering over any disc in $\Y^\circ$.

Nevertheless, $\tilde{\X}_1 \circast \tilde{\X}_2$ is uniformly endless because each $\Gamma_i$ meets every bounded subset of $\CC$ in only finitely many points.
Hence, although the finite-time singular values are dense in $\CC$, only finitely many of them can be approached from the distinguished origin along paths of length less than any fixed $L > 0$.
\end{example}

\clearpage
\appendix

\section{First Homology Groupoid in a Family of Complex Curves}
\label{261124.224947.189}

The construction in \autoref{261110.172550.596} uses two facts about chains in a holomorphic family of curves.
Their fixed-endpoint homology classes form a holomorphic Lie groupoid, and integration of a relative holomorphic one-form defines a holomorphic cocycle on this groupoid.
We develop these facts first for a single curve and then for a family, where the topology of the fibres can vary and the Hausdorff property of the groupoid requires a separate argument.

We recall that a holomorphic Lie groupoid is a groupoid whose objects and arrows form complex manifolds, with the latter permitted to be non-Hausdorff, such that all structure maps are holomorphic and in particular the source and target maps are holomorphic submersions.

\subsection{The First Homology Groupoid of a Curve}
\label{261116.122639.382}

Let $\X$ be any smooth complex curve, and consider the group $\C_k (\X; \ZZ)$ of all finite singular $k$-chains on $\X$ with integer coefficients and boundary operator $\del$.
Recall that $1$-cycles form the subgroup $\Z_1 (\X; \ZZ) \subset \C_1 (\X; \ZZ)$ consisting of all $1$-chains $c$ satisfying $\del c = 0$, and the first homology group is the quotient $\H_1 (\X; \ZZ) = \Z_1 (\X; \ZZ) / \B_1 (\X; \ZZ)$ by the subgroup of all $1$-boundaries $\del C \in \C_1 (\X; \ZZ)$ where $C \in \C_2 (\X; \ZZ)$.

\paragraph*{Chains between points}
Let us consider a variant of the first homology group in which $1$-chains are allowed to have distinct endpoints.
Namely, for any pair of points $x_1, x_2 \in \X$, consider the set of $1$-chains from $x_1$ to $x_2$:
\begin{eqntag}
\label{261124.120849.199}
	\rm{Z}_1 (x_1, x_2) = \rm{Z}_1 (\X) (x_1, x_2) \coleq \set[\big]{ c \in \C_1 (\X; \ZZ) ~\big|~ \del c = [x_2] - [x_1]}
\end{eqntag}
where $[x_i] \in \C_0 (\X; \ZZ)$ is the $0$-chain given by the point $x_i$.
This set is nonempty precisely when $x_1$ and $x_2$ belong to the same connected component of $\X$.
But also note that a given $1$-chain from $x_1$ to $x_2$ may contain $1$-cycles entirely unrelated to its endpoints, possibly even supported in other connected components of $\X$.

Although $\rm{Z}_1 (x_1, x_2)$ is not a subgroup of $\C_1 (\X; \ZZ)$ unless $x_1 = x_2$, it carries a natural free and transitive action by addition of the group of $1$-cycles $\Z_1 (\X; \ZZ)$ if it is nonempty.
In other words, $\rm{Z}_1 (x_1, x_2)$ is a torsor for $\Z_1 (\X; \ZZ)$ whenever $x_1$ and $x_2$ belong to the same connected component, and for every $x \in \X$ there is a canonical identification $\rm{Z}_1 (x, x) \cong \Z_1 (\X; \ZZ)$.
In particular, the subgroup of $1$-boundaries $\B_1 (\X; \ZZ)$ defines an equivalence relation on $\rm{Z}_1 (x_1, x_2)$:
\begin{eqntag}
\label{261116.122225.265}
	c \sim c'
	\qqiff
	c - c' = \del C
	\quad\text{for some $C \in \C_2 (\X; \ZZ)$}
\fullstop
\end{eqntag}
We will refer to elements $c \in \rm{Z}_1 (x_1, x_2)$ as \dfn{chains} from $x_1$ to $x_2$, and to equivalence classes $[c]$ as \dfn{chain classes} or simply \dfn{chains} if there is no danger of confusion.
We denote the set of chain classes from $x_1$ to $x_2$ by
\begin{eqntag}
\label{261124.120856.906}
	\rm{H}_1 (x_1, x_2) = \rm{H}_1 (\X) (x_1, x_2) \coleq \rm{Z}_1 (x_1, x_2) ~\big/~ \B_1 (\X; \ZZ)
\fullstop
\end{eqntag}
Again, although this set is not a group unless $x_1 = x_2$, it is naturally a torsor for the first homology group $\H_1 (\X; \ZZ)$ whenever $x_1$ and $x_2$ belong to the same connected component, and for every $x \in \X$ there is a canonical identification $\rm{H}_1 (x, x) \cong \H_1 (\X; \ZZ)$.
Thus, the choice of any reference chain $[c_0] \in \rm{H}_1 (x_1, x_2)$ determines a bijection
\begin{eqn}
	\rm{H}_1 (x_1, x_2) \simeq \H_1 (\X; \ZZ)
\qtext{sending}
	[c] \mapstoo [c - c_0]
\fullstop
\end{eqn}

\paragraph*{The first homology groupoid}
The prescribed endpoints of a chain $[c] \in \rm{H}_1 (x_1, x_2)$ are called \dfn{source} $s([c]) \coleq x_1$ and \dfn{target} $t([c]) \coleq x_2$.
The opposite chain $[-c]$ has source $x_2$ and target $x_1$.
For every point $x \in \X$, the class of the constant chain at $x$, or equivalently the zero homology class $0 \in \H_1 (\X; \ZZ)$, defines a distinguished chain class $[1_x] \in \rm{H}_1 (x, x)$.
If $[c_1]$ has source $x_1$ and target $x_2$, and $[c_2]$ has source $x_2$ and target $x_3$, then $[c_1 + c_2]$ is well-defined and has source $x_1$ and target $x_3$.
This is enough structure to define a groupoid over $\X$ as follows.

\begin{definition}[first homology groupoid]
\label{261116.122250.005}
The \dfn{first homology groupoid} of $\X$ is the groupoid 
\begin{eqn}
	\rm{H}_1 (\X) \coleq \Coprod_{(x_1, x_2) \in \X \times \X} \rm{H}_1 (\X) (x_1, x_2) \rightrightarrows \X
\end{eqn}
whose objects are the points of $\X$ and whose arrows from $x_1$ to $x_2$ are the set $\rm{H}_1 (x_1, x_2)$ of chain classes from $x_1$ to $x_2$.
The identity arrow at $x$ is the distinguished chain class $[1_x]$, inversion is given by $[c]^{-1} \coleq [-c]$, and the groupoid composition law is given by addition:
\begin{eqn}
	[c_2] \circ [c_1] \coleq [c_1 + c_2]
\qtext{whenever}
	t ([c_1]) = s ([c_2])
\fullstop
\end{eqn}
\end{definition}

By construction, the isotropy group at every point $x \in \X$ is canonically identified with the first homology group $\H_1 (\X; \ZZ)$ of the entire curve.

We will denote this groupoid's source and target maps by $s, t$ or $s_{\rm{H}}, t_{\rm{H}}$ or $s_{\rm{H}_1 (\X)}, t_{\rm{H}_1 (\X)}$.
Note that our convention for writing the composition of groupoid arrows is from right to left, like composition of maps: $[c_2] \circ [c_1]$ first traverses the arrow $[c_1]$ and then the arrow $[c_2]$.

\paragraph*{The fundamental groupoid}
Let us compare the first homology groupoid $\rm{H}_1 (\X) \rightrightarrows \X$ with the more familiar \textit{first homotopy groupoid} 
\begin{eqn}
	\Pi_1 (\X) \rightrightarrows \X
\end{eqn}
commonly known as the \dfn{fundamental groupoid}.
Recall that the latter is a groupoid whose objects are the points of $\X$ and whose arrows from $x_1$ to $x_2$ are fixed-endpoint homotopy classes of paths from $x_1$ to $x_2$.
Any such homotopy class determines a homology class, yielding a canonical functor
\begin{eqntag}
\label{261116.132155.713}
	\op{ab} : \Pi_1 (\X) \too \rm{H}_1 (\X)
\qtext{sending}
	[\gamma]_\rm{homotopy} \mapstoo [\gamma]_\rm{homology}
\fullstop
\end{eqntag}
Indeed, every continuous path from $x_1$ to $x_2$ is in particular a singular $1$-simplex and hence a $1$-chain from $x_1$ to $x_2$.
By the usual prism construction in singular homology, any two paths homotopic relative to their endpoints determine homologous $1$-chains.
Furthermore, concatenation of paths corresponds to addition of their chain classes, so the comparison map $\op{ab}$ is indeed a functor.

\paragraph*{Abelianisation of the fundamental groupoid}
Recall that the \textit{abelianisation} of a groupoid $\G$, denoted by $\G^\rm{ab}$, is the quotient groupoid obtained by dividing out each isotropy group by its commutator subgroup.
More precisely, it has the same objects as $\G$, and two arrows $g, g' : x_1 \to x_2$ are identified if and only if $(g')^{-1} \circ g$ belongs to the commutator subgroup of the isotropy group at $x_1$.
The canonical quotient functor $\G \to \G^\rm{ab}$ is universal amongst functors from $\G$ to groupoids with abelian isotropy groups.

Since the isotropy groups of $\rm{H}_1 (\X)$ are abelian, the functor $\op{ab}$ factors canonically through the abelianisation of the fundamental groupoid:
\begin{eqntag}
\label{261124.153834.109}
	\Pi_1 (\X) \too \Pi_1 (\X)^\rm{ab} \injj \rm{H}_1 (\X)
\fullstop
\end{eqntag}
The first functor is the canonical abelianisation quotient functor.
The second functor is injective thanks to the canonical identification of the first homology group with the abelianisation of the fundamental group (the Hurewicz Theorem in degree one).
When $\X$ is connected, the second functor is in fact an isomorphism.
However, when $\X$ is disconnected, the second functor and hence the comparison functor $\op{ab}$ may not be surjective.

The difference arises from the fact that the fundamental groupoid is constructed from continuous paths on $\X$ hence componentwise, whereas the first homology groupoid is constructed from singular chains on $\X$ which are formal combinations of paths that can belong to different connected components of $\X$.
More precisely, if $x_1$ and $x_2$ belong to the same connected component $\X_0 \subset \X$, then the decomposition of $\X$ into the disjoint union of $\X_0$ and its complement induces a canonical identification
\begin{eqn}
	\rm{H}_1 (\X) (x_1, x_2)
	\cong
	\rm{H}_1 (\X_0) (x_1, x_2) \times \H_1 (\X \setminus \X_0; \ZZ)
\fullstop
\end{eqn}
Under this identification, the image of the functor $\op{ab}$ consists precisely of those chain classes whose second component vanishes.
So the abelianisation of the fundamental groupoid $\Pi_1 (\X)$, is canonically identified with the subgroupoid of the first homology groupoid $\rm{H}_1 (\X)$ consisting of all chain classes that admit representatives supported entirely in the connected component containing their endpoints.
Equivalently, it is the subgroupoid consisting of all chain classes that admit representatives given by paths.

\paragraph*{The universal abelian cover}
Choose a point $x_0 \in \X$, let $\X_0 \subset \X$ be the connected component containing $x_0$, and let $q : \tilde{\X}_0 \to \X_0$ be the universal cover based at $x_0$.
Recall that the \dfn{universal abelian cover} of $\X_0$ is the intermediate cover obtained by taking the quotient of the universal cover by the action of the fundamental group's commutator subgroup:
\begin{eqntag}
\label{261116.175920.606}
	q^\rm{ab} : \tilde{\X}_0^\rm{ab} \too \X_0
\qtext{where}
	\tilde{\X}_0^\rm{ab} \coleq \tilde{\X}_0 \big/ [\pi_1 (\X_0, x_0), \pi_1 (\X_0, x_0)]
\fullstop
\end{eqntag}
It is a connected regular cover of $\X_0$ whose group of deck transformations is canonically identified with the first homology group
\begin{eqn}
	\pi_1 (\X_0, x_0)^\rm{ab} \cong \H_1 (\X_0; \ZZ)
\fullstop
\end{eqn}
Both $\tilde{\X}_0$ and $\tilde{\X}_0^\rm{ab}$ are naturally Riemann surfaces, and the canonical projections
\begin{eqn}
	\tilde{\X}_0 \too \tilde{\X}_0^\rm{ab} \too \X_0
\end{eqn}
are local biholomorphisms.

Note that, despite its name, the universal abelian cover need not have an abelian fundamental group or even trivial first homology group.
Indeed, its fundamental group is canonically identified with the commutator subgroup
\begin{eqn}
	\pi_1 (\tilde{\X}_0^\rm{ab}, \tilde{x}_0^\rm{ab}) \cong [\pi_1 (\X_0, x_0), \pi_1 (\X_0, x_0)]
\end{eqn}
where $\tilde{x}_0^\rm{ab}$ is the distinguished point lying over $x_0$.
Thus, the term \textit{abelian} refers to the group of deck transformations rather than to the fundamental group of the covering space.

\begin{proposition}[holomorphic structure]
\label{261124.164640.788}
The groupoids $\Pi_1 (\X)$ and $\rm{H}_1 (\X)$ carry natural structures of Hausdorff holomorphic Lie groupoids of dimension $2$.

Furthermore, for each $\G = \Pi_1 (\X), \rm{H}_1 (\X)$, the groupoid anchor map $(s_\G, t_\G) : \G \to \X \times \X$ is a covering map, and in particular a local biholomorphism, onto the open-and-closed complex surface
\begin{eqn}
	\C_\X \coleq \set{ (x_1, x_2) \in \X \times \X ~\big|~ x_1, x_2 \textup{ lie in the same connected component of $\X$}}
\fullstop
\end{eqn}
\end{proposition}

\begin{proof}
We begin by describing the covering-space models of the two groupoids, and then give an intrinsic description of their local holomorphic charts.

\caps{Covering-space models.}
Write $\X = \Coprod_i \X_i$ for the decomposition of $\X$ into its connected components.
For each $i$, choose a point $x_i \in \X_i$, and let $\tilde{\X}_i$ and $\tilde{\X}_i^\rm{ab}$ denote respectively the universal cover and the universal abelian cover of $\X_i$ based at $x_i$, with groups of deck transformations denoted by
\begin{eqn}
	\Gamma_i \coleq \pi_1 (\X_i, x_i)
\qqtext{and}
	\Lambda_i \coleq \H_1 (\X_i; \ZZ)
\fullstop
\end{eqn}
The usual covering-space model of the fundamental groupoid is
\begin{eqn}
	\Pi_1 (\X) \cong \Coprod_i \big( \tilde{\X}_i \times \tilde{\X}_i \big) \big/ \Gamma_i
\end{eqn}
where the group $\Gamma_i$ acts diagonally on the product $\tilde{\X}_i \times \tilde{\X}_i$.
More precisely, any pair of points $\tilde{x}_1, \tilde{x}_2 \in \tilde{\X}_i$ determines a unique fixed-endpoint homotopy class of paths from $\tilde{x}_1$ to $\tilde{x}_2$, which projects to a path class in $\X_i$ depending only on the orbit of the pair $(\tilde{x}_1, \tilde{x}_2)$ under the diagonal action of $\Gamma_i$.

On a connected curve, every chain class with prescribed endpoints is represented by a path.
Indeed, given a $1$-chain $c$ from $x_1$ to $x_2$ and any path $\gamma$ from $x_1$ to $x_2$, the difference $c - \gamma$ is a $1$-cycle whose homology class is represented by a loop $\ell$ based at $x_1$ by the Hurewicz Theorem in degree one.
Consequently, the concatenation of $\ell$ and $\gamma$ represents the chain class $[c]$.
More generally, on a possibly disconnected curve, every chain class with prescribed endpoints admits a representative consisting of a path between its endpoints together with finitely many closed loops supported in other connected components of $\X$.
Indeed, this follows by applying the Hurewicz Theorem in degree one to each connected component of $\X$ and using the canonical decomposition of its first homology group as the direct sum of the first homology groups of its connected components.
Furthermore, two paths with the same endpoints determine the same chain class precisely when the loop obtained by concatenating one path with the reverse of the other belongs to the fundamental group's commutator subgroup.
It follows that
\begin{eqn}
	\rm{H}_1 (\X_i) \cong \big( \tilde{\X}_i^\rm{ab} \times \tilde{\X}_i^\rm{ab} \big) \big/ \Lambda_i
\fullstop
\end{eqn}
Taking into account the contribution of the $1$-cycles supported in the complement of each connected component, we therefore obtain the following covering-space model of the first homology groupoid:
\begin{eqn}
	\rm{H}_1 (\X) 
	\cong
	\Coprod_i \left( \left( \big( \tilde{\X}_i^\rm{ab} \times \tilde{\X}_i^\rm{ab} \big) \big/ \Lambda_i \right)
		\times \H_1 (\X \setminus \X_i; \ZZ) \right)
\fullstop
\end{eqn}
In both covering-space models, the source and target maps are induced by the covering projections applied to the first and second entries, respectively.
The groupoid operations on the quotients are the usual operations of the gauge groupoids of the corresponding regular covers; see also~\cite{MoerdijkMrcun2003}.
In the case of the first homology groupoid, composition also involves addition of the homology classes in the discrete factor $\H_1 (\X \setminus \X_i; \ZZ)$.

\caps{Holomorphic structures.}
The diagonal actions of the deck transformation groups $\Gamma_i$ and $\Lambda_i$ are free and properly discontinuous, so the corresponding quotients are Hausdorff complex manifolds of dimension $2$.
Moreover, since $\X$ is second-countable, it has at most countably many connected components, each of which has the homotopy type of a countable CW complex.
In particular, the groups $\Gamma_i$, $\Lambda_i$, and $\H_1 (\X \setminus \X_i; \ZZ)$ are countable.
It follows that the covering-space models of both groupoids are second-countable Hausdorff complex manifolds of dimension $2$.

The holomorphic structures on the two groupoids may also be described intrinsically as follows.
Let $[c] \in \rm{H}_1 (\X)$ be any chain class with source $x_1$ and target $x_2$, and choose simply connected open neighbourhoods $\U_1, \U_2 \subset \X$ of $x_1, x_2$, respectively.
For every pair of points $(y_1, y_2) \in \U_1 \times \U_2$, choose paths $\alpha_1$ and $\alpha_2$ from $x_1$ to $y_1$ in $\U_1$ and from $x_2$ to $y_2$ in $\U_2$, respectively.
Then the chain class
\begin{eqn}
	[c_{y_1,y_2}] \coleq [c + \alpha_2 - \alpha_1] \in \rm{H}_1 (y_1, y_2)
\end{eqn}
is independent of the choice of the paths $\alpha_1$ and $\alpha_2$, as well as of the choice of representative $c$.
Thus, we obtain an injective map
\begin{eqn}
	\U_1 \times \U_2 \inj \rm{H}_1 (\X)
\qtext{sending}
	(y_1, y_2) \mapstoo [c_{y_1,y_2}]
\end{eqn}
whose composition with the anchor map $(s_\rm{H}, t_\rm{H})$ is the identity on $\U_1 \times \U_2$.
Under the covering-space model of the first homology groupoid, this map identifies $\U_1 \times \U_2$ biholomorphically with an open neighbourhood of $[c]$.

The local holomorphic charts of the fundamental groupoid are described in the same way, except that the chain class $[c + \alpha_2 - \alpha_1]$ is replaced by the homotopy class of the path obtained by first traversing $\alpha_1$ in reverse, then $c$, and finally $\alpha_2$ (i.e., $\alpha_2 \circ c \circ \alpha_1^{-1}$).
These local descriptions show in particular that the holomorphic structures on the two groupoids are independent of the auxiliary choices of basepoints made in their covering-space models.

In these local charts, the source and target maps are simply the projections onto the first and second factors, and hence are holomorphic submersions.
The unit, inverse, and composition maps are holomorphic as well, since in the same local charts they are respectively given by the diagonal map, the transposition of the two factors, and the map $(y_1, y_2, y_3) \mapsto (y_1, y_3)$.
Thus, both groupoids are Hausdorff holomorphic Lie groupoids.

Finally, the covering-space models show immediately that the anchor maps $(s_\G, t_\G)$ of both groupoids are covering maps onto $\C_\X$.
Indeed, for any pair of points $x_1, x_2$ belonging to the same connected component of $\X$, the local charts constructed above for all arrows from $x_1$ to $x_2$ provide a disjoint decomposition of the preimage of $\U_1 \times \U_2$ into open subsets, each mapped biholomorphically onto $\U_1 \times \U_2$ by the anchor map.	
\end{proof}

\begin{proposition}[source fibres]
\label{261124.165132.066}
If $x_0 \in \X$ and $\X_0 \subset \X$ is the connected component containing $x_0$, then there are canonical identifications of these groupoids' source fibres above $x_0$:
\begin{eqntag}
\label{261124.160628.003}
	s_{\Pi}^{-1} (x_0) \cong \tilde{\X}_0
\qtext{and}
	s_{\rm{H}}^{-1} (x_0) \cong \tilde{\X}_0^\rm{ab} \times \H_1 (\X \setminus \X_0; \ZZ)
\fullstop
\end{eqntag}
Here, the first homology group $\H_1 (\X \setminus \X_0; \ZZ)$ is regarded as a discrete space.
In particular, there is a canonical identification 
\begin{eqn}
	\pi_0 \big( s_\rm{H}^{-1} (x_0) \big) \cong \H_1 (\X \setminus \X_0; \ZZ)
\end{eqn}
under which the connected component of the identity corresponds to the zero homology class.
Under these identifications, the restrictions of the target maps $t_\G : \G \to \X$ to every connected component of the source fibres are respectively the universal covering map $q : \tilde{\X}_0 \to \X_0$ and the universal abelian covering map $q^\rm{ab} : \tilde{\X}_0^\rm{ab} \to \X_0$.
\end{proposition}

\begin{proof}
The source fibre $s_\Pi^{-1} (x_0)$ consists precisely of the fixed-endpoint homotopy classes of paths starting at $x_0$, so it is canonically identified with the universal cover $\tilde{\X}_0$ based at $x_0$.
Similarly, the source fibre of $\rm{H}_1 (\X_0)$ over $x_0$ is canonically identified with the universal abelian cover $\tilde{\X}_0^\rm{ab}$ based at $x_0$.
On the other hand, splitting every chain starting at $x_0$ into its part supported in $\X_0$ and its part supported in $\X \setminus \X_0$ yields the canonical identification \eqref{261124.160628.003}.
Since $\tilde{\X}_0^\rm{ab}$ is connected and the second factor is discrete, the connected components of $s_\rm{H}^{-1} (x_0)$ are canonically enumerated by the elements of $\H_1 (\X \setminus \X_0; \ZZ)$.
The identity arrow at $x_0$ corresponds to the distinguished point of $\tilde{\X}_0^\rm{ab}$ lying over $x_0$ together with the zero homology class in the second factor.
\end{proof}

Thus, the fundamental groupoid is always source-connected and source-simply-connected, whereas the first homology groupoid need not be either.
More precisely, the source fibre of $\rm{H}_1 (\X)$ over a point $x_0 \in \X_0$ is connected if and only if $\H_1 (\X \setminus \X_0; \ZZ) = 0$.

\begin{proposition}[comparison functor]
\label{261124.165419.237}
The comparison functor $\op{ab} : \Pi_1 (\X) \to \rm{H}_1 (\X)$ is holomorphic and a local biholomorphism on arrows.
Its image, which is canonically identified with the abelianisation of $\Pi_1 (\X)$, is precisely the source-connected subgroupoid $\rm{H}_1^\rm{sc} (\X) \subset \rm{H}_1 (\X)$ which is both open and closed in $\rm{H}_1 (\X)$.
Thus, we have canonical holomorphic functors
\begin{eqn}
	\Pi_1 (\X) \too \Pi_1 (\X)^\rm{ab} \cong \rm{H}_1^\rm{sc} (\X) \injj \rm{H}_1 (\X)
\end{eqn}
of which the former is surjective and the latter is the inclusion of an open-and-closed subgroupoid.
Both functors are local biholomorphisms on arrows and restrict to the identity on objects.

In particular, on each source fibre over $x_0 \in \X$, the comparison functor $\op{ab}$ is identified with the composition
\begin{eqn}
	\tilde{\X}_0 \too \tilde{\X}_0^\rm{ab} \injj \tilde{\X}_0^\rm{ab} \times \H_1 (\X \setminus \X_0; \ZZ)
\end{eqn}
where the first map is the canonical projection and the second map is the inclusion into the component labelled by the homology class $0 \in \H_1 (\X \setminus \X_0; \ZZ)$.
On the isotropy group at $x_0$, it is identified with the composition
\begin{eqn}
	\pi_1 (\X_0, x_0) \too \pi_1 (\X_0, x_0)^\rm{ab} \cong \H_1 (\X_0; \ZZ) \injj \H_1 (\X; \ZZ)
\end{eqn}
of the abelianisation homomorphism and the canonical inclusion.	
\end{proposition}

\begin{proof}
The comparison functor $\op{ab} : \Pi_1 (\X) \to \rm{H}_1 (\X)$ is locally the identity in the anchor coordinates constructed in the proof of \autoref{261124.164640.788}, so it is holomorphic and a local biholomorphism on arrows.
Since every path starting at $x_0$ is supported entirely in $\X_0$, the restriction of $\op{ab}$ to the source fibre over $x_0$ is identified with the canonical projection $\tilde{\X}_0 \to \tilde{\X}_0^\rm{ab}$ followed by the inclusion of $\tilde{\X}_0^\rm{ab}$ into the connected component of $s_\rm{H}^{-1} (x_0)$ labelled by $0$.
The description of the induced homomorphism on isotropy groups follows from the Hurewicz Theorem in degree one.

In particular, the image of $\op{ab}$ intersects every source fibre of $\rm{H}_1 (\X)$ precisely in the connected component containing the identity arrow.
It is therefore the source-connected subgroupoid of $\rm{H}_1 (\X)$.
Furthermore, in the covering-space model of $\rm{H}_1 (\X)$, the image of $\op{ab}$ is precisely the subset
\begin{eqn}
	\Coprod_i \left( \left( \big( \tilde{\X}_i^\rm{ab} \times \tilde{\X}_i^\rm{ab} \big) \big/ \Lambda_i \right) \times \set{0} \right)
\end{eqn}
which is evidently both open and closed.
\end{proof}

In particular, the comparison functor $\op{ab} : \Pi_1 (\X) \to \rm{H}_1 (\X)$ is surjective if and only if the first homology groupoid $\rm{H}_1 (\X)$ is source-connected.
By \autoref{261124.165132.066}, this is the case precisely when $\H_1 (\X \setminus \X_0; \ZZ) = 0$ for every connected component $\X_0 \subset \X$.
Thus, the first homology groupoid of a disconnected curve $\X$ is source-connected if and only if $\H_1 (\X; \ZZ) = 0$.
Equivalently, the canonical functor $\Pi_1 (\X)^\rm{ab} \inj \rm{H}_1 (\X)$ is an isomorphism if and only if $\X$ is connected or has trivial first homology.

All three groupoids $\Pi_1 (\X)$, $\rm{H}_1^\rm{sc} (\X)$, and $\rm{H}_1 (\X)$ are integrations of the holomorphic tangent Lie algebroid $\cal{T}_\X$.
Indeed, their groupoid anchor maps are local biholomorphisms, and the corresponding functors between the three groupoids induce isomorphisms of their Lie algebroids.
The source-connected groupoid $\rm{H}_1^\rm{sc} (\X)$ is the abelianisation of its source-simply-connected integration $\Pi_1 (\X)$.

\subsection{Central Charge}
\label{261124.171424.985}

Recall that a (complex-valued) \dfn{groupoid $1$-cocycle} on a groupoid $\G \rightrightarrows \X$ is a function $Z : \G \to \CC$ satisfying the cocycle identity
\begin{eqn}
	Z (g_2 \circ g_1) = Z (g_1) + Z (g_2)
\end{eqn}
for every pair of composable arrows $g_1, g_2 \in \G$.
Equivalently, it is a groupoid morphism from $\G$ to the additive group $\CC$ viewed as a groupoid with a single object.
In particular, $Z (1_x) = 0$ for every $x \in \X$ and $Z (g^{-1}) = -Z (g)$ for every $g \in \G$.
Consequently, its kernel
\begin{eqn}
	\K \coleq \ker (Z) = \set{ g \in \G ~\big|~ Z (g) = 0}
\end{eqn}
is a wide subgroupoid of $\G$ (i.e., a subgroupoid containing all the objects of $\G$).

\begin{definition}[central charge]
\label{261116.184627.290}
Given any holomorphic one-form $\omega \in \H^0 (\X, \Omega^1_\X)$, we define its \dfn{central charge} to be the function on the first homology groupoid $\rm{H}_1 (\X) \rightrightarrows \X$ given by
\begin{eqn}
	Z_\omega : \rm{H}_1 (\X) \too \CC
\qtext{sending}
	[c] \mapstoo \int_c \omega
\fullstop
\end{eqn}
\end{definition}

In \autoref{261124.190117.541} below we recall what it means to integrate a holomorphic one-form on $\X$ along a \textit{continuous} path that is not necessarily differentiable.

\begin{proposition}
\label{261116.181133.102}
For any holomorphic one-form $\omega \in \H^0 (\X, \Omega^1_\X)$, its central charge $Z_\omega$ is a well-defined holomorphic groupoid $1$-cocycle.
Its differential is the holomorphic multiplicative one-form
\begin{eqntag}
\label{261124.181017.049}
	\Theta_\omega \coleq \d{Z_\omega} = t^\ast \omega - s^\ast \omega
\fullstop
\end{eqntag}
In fact, $\omega$ also defines a holomorphic groupoid $1$-cocycle $\tilde{Z}_\omega$ on the fundamental groupoid,
\begin{eqn}
	\tilde{Z}_\omega : \Pi_1 (\X) \too \CC
\qqtext{given by}
	[\gamma] \mapstoo \int_\gamma \omega	
\fullstop{,}
\end{eqn}
which factors through the central charge $Z_\omega$ on the first homology groupoid via the comparison functor $\op{ab} : \Pi_1 (\X) \to \rm{H}_1 (\X)$:
\begin{eqn}
	\tilde{Z}_\omega = \rm{ab}^\ast Z_\omega
\fullstop
\end{eqn}
\end{proposition}

\enlargethispage{20pt}

\begin{proof}
First we demonstrate that $Z_\omega$ is a groupoid $1$-cocycle.
The proof is much simplified if we restrict our attention to piecewise smooth chains.
Indeed, since $\X$ is a complex curve, every holomorphic one-form on $\X$ is closed.
Thus, if $c - c' = \del C$ and $c, c', C$ are piecewise smooth chains, then Stokes's Theorem gives
\begin{eqn}
	\int_c \omega - \int_{c'} \omega = \int_{\del C} \omega = \int_C \d{\omega} = 0
\fullstop
\end{eqn}

For arbitrary continuous singular chains, the same conclusion may be obtained directly from the definition of integration in terms of local holomorphic primitives (\autoref{261124.190117.541}).
Namely, we show that the integral of $\omega$ along the boundary of any singular $2$-chain vanishes.
By linearity, it suffices to establish this for a single singular $2$-simplex $\sigma : \Delta^2 \to \X$.
After sufficiently many simplicial subdivisions of $\Delta^2$, we may assume that the image under $\sigma$ of each of the resulting simplices is contained in an open subset of $\X$ on which $\omega$ admits a holomorphic primitive.
The integral along the oriented boundary of each such simplex vanishes by cancellation of the values of the primitive at its vertices.
Adding these identities, the contributions of the internal edges cancel in pairs, whilst the contributions of the remaining edges sum to the integral along the boundary of the original simplex by additivity of integration under subdivision of paths.
Thus, we obtain
\begin{eqn}
	\int_{\del \sigma} \omega = 0
\fullstop
\end{eqn}
Consequently, if $c - c' = \del C$ for some singular $2$-chain $C \in \C_2 (\X; \ZZ)$, then
\begin{eqn}
	\int_c \omega - \int_{c'} \omega = \int_{\del C} \omega = 0
\fullstop
\end{eqn}
Hence, the integral depends only on the chain class $[c]$, and the cocycle identity follows immediately from the definition of the groupoid composition law by addition of chains.

Next, we prove that $Z_\omega$ is holomorphic.
Fix a chain class $[c] \in \rm{H}_1 (\X)$ with source $x_1$ and target $x_2$, and consider the local holomorphic chart $\U_1 \times \U_2 \inj \rm{H}_1 (\X)$ constructed in the proof of \autoref{261124.164640.788}.
Let $F_1$ and $F_2$ be holomorphic primitives of $\omega$ on $\U_1$ and $\U_2$, respectively, normalised so that $F_1 (x_1) = F_2 (x_2) = 0$.
Then, in this local chart, the central charge takes the form
\begin{eqn}
	Z_\omega ([c_{y_1,y_2}]) = Z_\omega ([c]) + F_2 (y_2) - F_1 (y_1)
\fullstop
\end{eqn}
In particular, it is holomorphic and its differential is given by
\begin{eqn}
	\d{Z_\omega} = t^\ast \omega - s^\ast \omega
\fullstop
\end{eqn}
Differentiating the cocycle identity yields the multiplicativity identity
\begin{eqn}
	m^\ast \Theta_\omega = \pr_1^\ast \Theta_\omega + \pr_2^\ast \Theta_\omega
\end{eqn}
where $m$ is the groupoid composition map and $\pr_1, \pr_2$ are the two projections from the space of composable arrows.

Finally, the factorisation $\tilde{Z}_\omega = \op{ab}^\ast Z_\omega$ follows immediately from the fact that the integral of $\omega$ along a path depends only on its homology class.
\end{proof}

An immediate consequence of the differential identity \eqref{261124.181017.049} is that the restriction of $\Theta_\omega$ to any source fibre $s^{-1} (x)$ is simply the pullback of $\omega$ along the target projection:
\begin{eqn}
	\Theta_\omega |_{s^{-1} (x)} = \d{\big( Z_\omega |_{s^{-1} (x)} \big)} = t^\ast \omega
\fullstop
\end{eqn}
Consequently, if $\omega$ is nowhere vanishing, then the restriction of the central charge
\begin{eqn}
	Z_\omega |_{s^{-1} (x)} : s^{-1} (x) \too \CC
\end{eqn}
is a local biholomorphism.

\paragraph*{Periods of the central charge}
The restriction of the central charge $Z_\omega$ to the isotropy group at any point $x \in \X$ is precisely the period homomorphism
\begin{eqn}
	P_\omega : \H_1 (\X; \ZZ) \too \CC
\qtext{sending}
	[c] \mapstoo \oint_c \omega
\fullstop
\end{eqn}
Similarly, if $\X_0 \subset \X$ is the connected component containing $x$, then the restriction of $\tilde{Z}_\omega$ to the isotropy group of the fundamental groupoid at $x$ is the composition
\begin{eqn}
	\pi_1 (\X_0, x) \too \H_1 (\X_0; \ZZ) \injj \H_1 (\X; \ZZ) \overset{P_\omega}{\too} \CC
\fullstop
\end{eqn}
In particular, the restriction of $\tilde{Z}_\omega$ to every isotropy group vanishes on its commutator subgroup.
This is the principal motivation for working with the first homology groupoid rather than the fundamental groupoid, and hence with universal abelian covers rather than universal covers.

If $\X$ is disconnected, then the central charge also accounts for the periods of $\omega$ along cycles supported in connected components other than the one containing the endpoints of a chain.
More precisely, if $x_1, x_2 \in \X_0$ and
\begin{eqn}
	[c] = ([c_0], [\delta]) \in \rm{H}_1 (\X_0) (x_1, x_2) \times \H_1 (\X \setminus \X_0; \ZZ)
\end{eqn}
under the canonical decomposition of $\rm{H}_1 (\X) (x_1, x_2)$, then
\begin{eqn}
	Z_\omega ([c]) = Z_{\omega|_{\X_0}} ([c_0]) + \oint_\delta \omega
\fullstop
\end{eqn}
Thus, the central charge on the first homology groupoid of a disconnected curve retains the periods of $\omega$ on the entire curve, even when restricted to a single source fibre.

\paragraph*{The period subgroup}
Denote the subgroup of periods of $\omega$ by $\Lambda_\omega \coleq \image (P_\omega) \subset \CC$; note that $\Lambda_\omega$ may not be discrete.
Since $\rm{H}_1 (x_1, x_2)$ is a torsor for $\H_1 (\X; \ZZ)$ whenever it is nonempty, the set of central charges of all chains between two prescribed points is a coset of $\Lambda_\omega$:
\begin{eqn}
	Z_\omega \big( \rm{H}_1 (x_1, x_2) \big) = Z_\omega ([c_0]) + \Lambda_\omega
\end{eqn}
where $[c_0]$ is any reference chain class from $x_1$ to $x_2$.

Moreover, two chains $[c]$ and $[c']$ with the same prescribed endpoints have the same central charge if and only if their difference $[c - c']$ belongs to $\ker (P_\omega)$.
Thus, the nonempty fibres of the restriction of $Z_\omega$ to $\rm{H}_1 (x_1, x_2)$ are torsors for $\ker (P_\omega)$.

\paragraph*{Translations by homology classes}
Finally, we remark that translation of a chain class by a fixed homology class changes its central charge by the corresponding period but leaves the differential of the central charge unchanged.
Indeed, the multiplicative one-form $\Theta_\omega$ is the pullback along the groupoid anchor map of a one-form on $\X \times \X$:
\begin{eqn}
	\Theta_\omega = (s,t)^\ast \big( \pr_2^\ast \omega - \pr_1^\ast \omega \big)
\fullstop
\end{eqn}
Thus, whilst the multiplicative one-form $\Theta_\omega$ is insensitive to the homological information of a chain, the central charge $Z_\omega$ retains this information to the extent that it is detected by the period homomorphism $P_\omega$.

\begin{remark}[integration along continuous paths and chains]
\label{261124.190117.541}
Recall that, since $\X$ is a complex curve, every holomorphic one-form $\omega \in \H^0 (\X, \Omega^1_\X)$ is closed and hence admits local holomorphic primitives.
This makes it possible to define the integral of $\omega$ along an arbitrary continuous path, without imposing any differentiability conditions on the path itself.

Namely, given a continuous path $\gamma : [0,1] \to \X$, choose a subdivision
\begin{eqn}
	0 = t_0 < t_1 < \cdots < t_r = 1
\end{eqn}
such that, for every $i = 1, \ldots, r$, the image $\gamma ([t_{i-1}, t_i])$ is contained in an open subset $\U_i \subset \X$ on which $\omega$ admits a holomorphic primitive $F_i$.
We define the integral of $\omega$ along $\gamma$ by
\begin{eqn}
	\int_\gamma \omega \coleq \sum_{i = 1}^r \big( F_i (\gamma(t_i)) - F_i (\gamma(t_{i-1})) \big)
\fullstop
\end{eqn}
This expression is independent of the choice of the local primitives, since any two primitives of $\omega$ differ by a locally constant function on their common domain.
Furthermore, it is unchanged under refinement of the subdivision by cancellation of the intermediate values of the primitives.
Since any two subdivisions admit a common refinement, the integral is also independent of the choice of subdivision.
By construction, integration is additive under concatenation of paths and changes sign under reversal of orientation.
Extending this construction by linearity, we obtain a homomorphism
\begin{eqn}
	\C_1 (\X; \ZZ) \too \CC
\qtext{sending}
	c \mapstoo \int_c \omega
\fullstop
\qedhere
\end{eqn}	
\end{remark}

\subsection{Fibrewise First Homology Groupoid}
\label{261116.124259.495}

Let $f : \M \to \N$ be a holomorphic submersion of complex manifolds of relative dimension one.
For every point $n \in \N$, denote its fibre by $\M_n \coleq f^{-1} (n)$.
Each fibre is a smooth complex curve, possibly disconnected.
However, the submersion $f$ need not be locally trivial, even topologically, and the topology of its fibres may vary from point to point of $\N$.

\begin{definition}
\label{261116.185420.186}
The \dfn{fibrewise first homology groupoid} of $f : \M \to \N$ is the groupoid
\begin{eqn}
	\rm{H}_1 (\M / \N) \coleq \Coprod_{n \in \N} \rm{H}_1 (\M_n) \rightrightarrows \M
\fullstop
\end{eqn}
Its objects are the points of $\M$, and its arrows from $m_1$ to $m_2$ are the chain classes from $m_1$ to $m_2$ in the fibre $\M_n$ if $f (m_1) = f (m_2) = n$, and the empty set otherwise.
The groupoid operations are inherited from the first homology groupoids of the individual fibres.
It is equipped with a common projection $Q = Q_{\rm{H}}$ to $\N$ and groupoid anchor map $(s,t) = (s_{\rm{H}}, t_{\rm{H}})$ to the fibre product $\M \times_\N \M$:
\begin{eqn}
	Q \coleq f \circ s = f \circ t : \rm{H}_1 (\M / \N) \too \N
\qtext{and}
	(s,t) : \rm{H}_1 (\M / \N) \too \M \times_\N \M
\fullstop{,}
\end{eqn}
where $s,t$ are the groupoid source and target maps.
\end{definition}

Similarly, the more familiar \dfn{fibrewise fundamental groupoid} of $f : \M \to \N$ is the groupoid
\begin{eqn}
	\Pi_1 (\M / \N) \coleq \Coprod_{n \in \N} \Pi_1 (\M_n) \rightrightarrows \M
\fullstop
\end{eqn}
Its objects are the points of $\M$, and its arrows from $m_1$ to $m_2$ are the fixed-endpoint homotopy classes of paths from $m_1$ to $m_2$ contained entirely in a single fibre of $f$.
It also has a common projection $Q = Q_\Pi$ to $\N$ and a groupoid anchor map $(s,t) = (s_\Pi, t_\Pi)$ to $\M \times_\N \M$:
\begin{eqn}
	Q \coleq f \circ s = f \circ t : \Pi_1 (\M / \N) \too \N
\qtext{and}
	(s,t) : \Pi_1 (\M / \N) \too \M \times_\N \M
\fullstop
\end{eqn}

The comparison functors $\op{ab}$ between the homotopy and homology groupoids of the individual fibres of $f$ assemble into a canonical comparison functor
\begin{eqntag}
\label{261117.162910.422}
	\op{ab} : \Pi_1 (\M / \N) \too \rm{H}_1 (\M / \N)
\qtext{sending}
	[\gamma]_\rm{homotopy} \mapstoo [\gamma]_\rm{homology}
\fullstop
\end{eqntag}
It restricts to the identity on objects and commutes with the groupoid anchor maps and the natural projections to $\N$.

\enlargethispage{10pt}

\begin{proposition}[holomorphic structure]
\label{261124.192451.929}
The groupoids $\Pi_1 (\M / \N)$ and $\rm{H}_1 (\M / \N)$ carry natural structures of possibly non-Hausdorff holomorphic Lie groupoids of dimension $2 + \dim \N$.

Furthermore, for each $\G = \Pi_1 (\M / \N), \rm{H}_1 (\M / \N)$, the anchor map $(s_\G, t_\G) : \G \to \M \times_\N \M$ is a local biholomorphism onto the open complex submanifold
\begin{eqn}
	\C_{\M / \N} 
	\coleq 
	\set[\big]{ (m_1,m_2) \in \M \times_\N \M ~\big|~ \textup{$m_1,m_2$ lie in the same connected component of a fibre of $f$}}
.
\end{eqn}
The natural projections $Q_\G : \G \to \N$ are holomorphic submersions, and for every $n \in \N$ there are canonical isomorphisms of holomorphic Lie groupoids
\begin{eqn}
	Q_\Pi^{-1} (n) \cong \Pi_1 (\M_n)
\qqtext{and}
	Q_\rm{H}^{-1} (n) \cong \rm{H}_1 (\M_n)
\fullstop
\end{eqn}
\end{proposition}

The proof of this proposition is considerably more sophisticated than its absolute analogue \autoref{261124.164640.788} because the covering-space models used in the absolute case are unavailable for a general submersion.
Instead, we construct local charts on the groupoid by continuing the finitely many simplices of a chain into neighbouring fibres, compatibly along their common faces.
Although the submersion $f$ need not be locally trivial, the finiteness of singular chains allows us to construct such continuations using only local submersion charts.
The following lemma establishes the basic mechanism underlying this construction.

\begin{lemma}[local continuation of singular simplices]
\label{261124.194311.741}
Let $\K$ be a finite simplicial complex, let $\K_0 \subset \K$ be a possibly empty subcomplex, and let $\sigma : \K \to \M_n$ be a continuous map.
Let $\B$ be a complex manifold equipped with a holomorphic map $h : \B \to \N$, and fix a point $b_0 \in \B$ such that $h (b_0) = n$.
Suppose we are given a continuous map $\Phi_0 : \K_0 \times \B \to \M$ satisfying
\begin{eqn}
	f (\Phi_0(p,b)) = h(b)
\qtext{and}
	\Phi_0(p,b_0) = \sigma(p)
\end{eqn}
for all $p \in \K_0$ and $b \in \B$, and such that $\Phi_0(p, -) : \B \to \M$ is holomorphic for every $p \in \K_0$.
Then there exist an open neighbourhood $\V \subset \B$ of $b_0$ and a continuous map
\begin{eqn}
	\Phi : \K \times \V \too \M
\end{eqn}
with the following properties:
\begin{enumerate}
	\item $f (\Phi(p,b)) = h(b)$ for all $(p,b) \in \K \times \V$;
	\item $\Phi(p,b_0) = \sigma(p)$ for all $p \in \K$;
	\item $\Phi(p, -) : \V \to \M$ is holomorphic for every $p \in \K$;
	\item $\Phi |_{\K_0 \times \V} = \Phi_0 |_{\K_0 \times \V}$.
\end{enumerate}
\end{lemma}

\begin{proof}
Choose a covering of $\M_n$ by holomorphic submersion charts of $f$, and subdivide $\K$ sufficiently finely so that the image under $\sigma$ of every simplex of $\K$ is contained in one of these charts.
Note that such a subdivision induces a subdivision of $\K_0$, so that $\K_0$ remains a subcomplex of $\K$.
Starting with the prescribed continuation $\Phi_0$ on $\K_0$, we construct the map $\Phi$ inductively over the successive skeleta of $\K$.

\caps{Continuation of vertices.}
For every vertex $v \in \K_0$, we put $\Phi (v,b) \coleq \Phi_0 (v,b)$.
For every vertex $v \notin \K_0$, choose a local holomorphic section $a_v$ of $f$ defined over a neighbourhood of $n$ and satisfying $a_v (n) = \sigma (v)$, and put $\Phi (v,b) \coleq a_v (h(b))$.
Since $\K$ has only finitely many vertices, all these maps are defined over a common open neighbourhood $\V \subset \B$ of $b_0$.
Together with the prescribed continuation $\Phi_0$, this defines $\Phi$ on the union of $\K_0$ and the zero-skeleton of $\K$ with all the required properties.

\caps{Continuation of simplices.}
Suppose inductively that $\Phi$ has been constructed on the union of $\K_0$ and the $(k-1)$-skeleton of $\K$, and let $\Delta$ be any $k$-simplex of $\K$ not contained in $\K_0$.
Choose a holomorphic submersion chart $\U \subset \M$ containing $\sigma (\Delta)$, with coordinates
\begin{eqn}
	(z,f) : \U \iso \DD \times \W
\end{eqn}
where $\DD \subset \CC$ is an open disc and $\W \subset \N$ is an open neighbourhood of $n$.
After shrinking $\V$ if necessary, we may assume that $h (\V) \subset \W$ and $\Phi (\del \Delta \times \V) \subset \U$.

In the vertical coordinate $z$, consider the continuous functions
\begin{eqn}
	u : \Delta \too \DD
\qtext{and}
	\eta : \del \Delta \times \V \too \CC
\end{eqn}
given by
\begin{eqn}
	u(p) \coleq z (\sigma(p))
\qtext{and}
	\eta(p,b) \coleq z (\Phi(p,b)) - u(p)
\fullstop
\end{eqn}
By the inductive hypothesis, $\eta(p, -)$ is holomorphic for every $p \in \del \Delta$, and $\eta(p,b_0) = 0$ for every $p \in \del \Delta$.

We extend $\eta$ from $\del \Delta \times \V$ to $\Delta \times \V$ as follows.
Let $p_\Delta$ denote the barycentre of $\Delta$.
Every point $p \in \Delta \setminus \set{p_\Delta}$ can be written uniquely in the form
\begin{eqn}
	p = (1-r)p_\Delta + rq
\qtext{where}
	q \in \del \Delta
\qtext{and}
	r \in (0, 1]
\fullstop
\end{eqn}
Define the extension $\tilde{\eta} : \Delta \times \V \to \CC$ by
\begin{eqn}
	\tilde{\eta}(p,b) \coleq
	\begin{cases}
		r \eta(q,b) & \text{if $p \neq p_\Delta$} \\
		0 & \text{if $p = p_\Delta$}
	\end{cases}
\fullstop
\end{eqn}
By construction, $\tilde{\eta}$ is continuous, agrees with $\eta$ on $\del \Delta \times \V$, and is holomorphic in its second argument for every fixed value of its first argument.
Moreover, $\tilde{\eta}(p,b_0) = 0$ for every $p \in \Delta$.

We now extend $\Phi$ to $\Delta \times \V$ by putting
\begin{eqn}
	\Phi(p,b) \coleq (z,f)^{-1} \big( u(p) + \tilde{\eta}(p,b), h(b) \big)
\fullstop
\end{eqn}
Since $u(\Delta)$ is a compact subset of $\DD$ and $\tilde{\eta}(-, b)$ converges uniformly to zero as $b \to b_0$, this formula is well-defined after possibly shrinking $\V$ further.
It agrees with the previously constructed map on $\del \Delta \times \V$ and satisfies all the required properties on $\Delta \times \V$.
Furthermore, since $\K_0$ is a subcomplex and $\Delta$ is not contained in $\K_0$, the intersection $\Delta \cap \K_0$ is contained in $\del \Delta$.
Consequently, this extension preserves the prescribed continuation on $\K_0$.

Since $\K$ contains only finitely many $k$-simplices, we may carry out this construction on all the $k$-simplices not contained in $\K_0$ over a common neighbourhood $\V$ of $b_0$.
The resulting maps agree on their common faces and with the prescribed continuation on $\K_0$, and therefore assemble into a continuous map on the union of $\K_0$ and the $k$-skeleton of $\K$.
Induction over $k$ completes the construction of $\Phi$.
\end{proof}

The preceding lemma allows us to continue simultaneously any finite collection of singular simplices whilst preserving their face relations.
Indeed, enlarge the collection to include all faces of its constituent singular simplices, and proceed inductively by dimension.
First, continue all the singular $0$-simplices by choosing local holomorphic sections of $f$ through the corresponding points of $\M_n$.
Now suppose that all singular simplices of dimension less than $k$ have been continued compatibly with their face relations, and consider a singular $k$-simplex $\sigma : \Delta^k \to \M_n$ in the collection.
The continuations of its faces together define a continuation of the restriction $\sigma |_{\del \Delta^k}$.
Applying \autoref{261124.194311.741} with $\K = \Delta^k$ and $\K_0 = \del \Delta^k$, we extend this continuation to the entire simplex.
Since the collection of singular simplices is finite, all these continuations may be taken over a common neighbourhood of $n \in \N$.
By construction, continuation commutes with the boundary operator on the singular chains generated by this collection.
In particular, any finite collection of singular chains together with their boundary relations admits a simultaneous local continuation to nearby fibres.

We will also use the following elementary observation concerning paths.
Suppose that $\gamma$ is a path in $\M_n$, and choose a subdivision of $\gamma$ into finitely many subpaths contained in holomorphic submersion charts with convex vertical coordinate discs.
Any two sufficiently close continuations of $\gamma$ into the same nearby fibre are homotopic after correcting for the possible differences between their endpoints.
Indeed, at each subdivision point one may join the corresponding points of the two continued paths by a short path in a vertical coordinate disc contained in the intersection of the adjacent submersion charts.
Within each submersion chart, the resulting two subpaths and the paths joining their endpoints bound a homotopy, since the vertical coordinate disc is simply connected.
Concatenating these homotopies establishes the assertion.
For closed loops, the analogous construction gives a free homotopy between the two continued loops.

\paragraph*{Local continuation of paths and chains}
Fix a chain class $[c] \in \rm{H}_1 (\M / \N)$ with source $m_1$ and target $m_2$, and put $n \coleq Q ([c])$.
By the results of the absolute case, we may choose a representative of $[c]$ consisting of a path $\gamma$ from $m_1$ to $m_2$ together with finitely many closed loops $\delta_1, \ldots, \delta_r$ in $\M_n$:
\begin{eqn}
	[c] = [\gamma + \delta_1 + \cdots + \delta_r]
\fullstop
\end{eqn}
The loops $\delta_i$ need not belong to the same connected component of $\M_n$ as the path $\gamma$.

Choose holomorphic submersion charts $\U_1, \U_2 \subset \M$ about $m_1,m_2$, respectively, whose intersections with the nearby fibres are coordinate discs.
Apply \autoref{261124.194311.741} to the finite collection of paths $\gamma, \delta_1, \ldots, \delta_r$, taking the parameter space to be a neighbourhood $\V$ of $(m_1,m_2)$ in $\U_1 \times_\N \U_2$.
We prescribe the continuations of the initial and final points of $\gamma$ to be the first and second projections from $\V$ to $\M$, respectively, and require the initial and final points of each loop $\delta_i$ to have the same continuation.

In this way, for every pair of nearby prescribed endpoints $(m'_1, m'_2) \in \V$, we obtain a path $\gamma_{m'_1, m'_2}$ from $m'_1$ to $m'_2$ in $\M_{n'}$ together with closed loops $\delta_{i, m'_1, m'_2}$ in $\M_{n'}$, where $n' \coleq f (m'_1) = f (m'_2)$.
The resulting chain class
\begin{eqn}
	[c_{m'_1, m'_2}] \coleq [\gamma_{m'_1, m'_2} + \delta_{1, m'_1, m'_2} + \cdots + \delta_{r, m'_1, m'_2}]
\end{eqn}
defines a local section of the groupoid anchor map:
\begin{eqn}
	\V \inj \rm{H}_1 (\M / \N)
\qtext{sending}
	(m'_1, m'_2) \mapstoo [c_{m'_1, m'_2}]
\fullstop
\end{eqn}
We call this construction the \dfn{local continuation} of the chain class $[c]$.

The germ of this local section at $(m_1,m_2)$ is independent of all the choices involved in its construction.
Indeed, two continuations of the same collection of paths and loops are sufficiently close to one another for all $(m'_1, m'_2)$ sufficiently close to $(m_1,m_2)$.
By the preceding observation, the two continued paths with prescribed endpoints are homotopic relative to their endpoints, and the corresponding continued loops are freely homotopic.
Consequently, the two continued chains determine the same chain class.

Now suppose that $c$ and $c'$ are two representatives of the same chain class, so that $c-c' = \del C$ for some finite singular $2$-chain $C$ in $\M_n$.
The representatives $c, c'$ and the bounding chain $C$ form a finite diagram of singular simplices whose face identifications account for the equality $c-c' = \del C$.
By the observation following \autoref{261124.194311.741}, we may continue this entire diagram over a neighbourhood of $n \in \N$, obtaining chains $c(n'), c'(n'), C(n')$ satisfying
\begin{eqn}
	c(n') - c'(n') = \del C(n')
\fullstop
\end{eqn}
The transported endpoints of $c(n')$ and $c'(n')$ agree by construction.
To obtain chains with the prescribed endpoints $(m'_1, m'_2)$, we add to both chains the same short endpoint paths contained in the corresponding vertical coordinate discs.
The resulting chains therefore remain homologous.
By independence of the choice of continuation of each path and loop, their classes agree with those obtained by continuing $c$ and $c'$ separately.
This establishes independence of the choice of representative.

The local continuation of a fixed-endpoint homotopy class of paths in the fibrewise fundamental groupoid is constructed in exactly the same way, except that there are no additional closed loops.
Independence of the choice of representative follows by continuing a finite triangulation of a homotopy between the two representatives.
The paths traced by the endpoints of the homotopy remain in the corresponding vertical coordinate discs, so they may be accounted for by the same short endpoint corrections.

\begin{proof}[Proof of \autoref{261124.192451.929}.]
We give the argument for the first homology groupoid, the corresponding argument for the fundamental groupoid being analogous.

\caps{Topology and holomorphic structure.}
The images of the local continuation maps constructed above form a basis for a topology on $\rm{H}_1 (\M / \N)$.
Indeed, each local continuation map is injective, since it is a section of the groupoid anchor map.
Note also that the germ of a local continuation map at any point of its domain is itself a germ of local continuation of the corresponding chain class.
Indeed, the continued paths and loops may be regarded as the initial representatives for the continuation construction centred at that point.
Furthermore, whenever the images of two such maps intersect at a chain class, the independence of choices established above implies that the two maps agree on a sufficiently small neighbourhood of its prescribed endpoints.
Consequently, the intersection of two such images is again a union of such images.

We equip every such basic open subset with the complex structure induced by its identification, via the anchor map, with the corresponding open subset of $\M \times_\N \M$.
On overlaps of these local charts, the transition maps are restrictions of the identity map of $\M \times_\N \M$.
Thus, these charts define a natural, possibly non-Hausdorff, complex structure on $\rm{H}_1 (\M / \N)$ with respect to which the groupoid anchor map is a local biholomorphism.

\caps{Second-countability.}
Let $\P_f$ denote the space of all continuous paths in $\M$ contained entirely in a single fibre of $f$, equipped with the compact-open topology.
It is second-countable, being a subspace of the second-countable space of continuous maps $[0,1] \to \M$.
Every chain class in $\rm{H}_1 (\M / \N)$ can be represented by a path between its prescribed endpoints together with finitely many closed loops in the same fibre of $f$.
The space of all such tuples of paths and loops is a subspace of the countable disjoint union
\begin{eqn}
	\Coprod_{r \geq 0} \P_f^{r+1}
\end{eqn}
and is therefore second-countable.

The natural surjection from this space of representatives to $\rm{H}_1 (\M / \N)$ is continuous and open.
Indeed, by the observation concerning sufficiently close paths and loops, any tuple sufficiently close to a given tuple determines a chain class belonging to the local continuation chart of the chain class represented by the latter tuple.
This proves continuity.
On the other hand, \autoref{261124.194311.741} gives, through every tuple of representatives, a continuous local family of representatives parametrised by a neighbourhood of the prescribed endpoints in $\M \times_\N \M$.
After shrinking the parameter neighbourhood, this family lies in any prescribed open neighbourhood of the original tuple.
The image of this family in $\rm{H}_1 (\M / \N)$ is an open local continuation chart, which proves openness.
Thus, $\rm{H}_1 (\M / \N)$ is second-countable as an open quotient of a second-countable space.

\caps{Holomorphic groupoid structure.}
In the local anchor coordinates, the source and target maps are simply the projections from $\M \times_\N \M$ onto its first and second factors, respectively.
They are holomorphic submersions because $f$ is a holomorphic submersion.

Local continuation is compatible with the groupoid operations: a continuation of a constant path represents an identity arrow if its two endpoints remain equal, reversing a continued path or chain represents the continuation of the inverse arrow, and concatenation of continued paths or addition of continued chains represents the continuation of the composite arrow.
Consequently, the unit, inverse, and composition maps are continuous.
In the corresponding local anchor coordinates, these maps are respectively given by the diagonal map, the transposition of the two factors, and the map $(m_1,m_2,m_3) \mapsto (m_1,m_3)$ on the triple fibre product $\M \times_\N \M \times_\N \M$.
In particular, all these maps are holomorphic.

The image of the anchor map is precisely $\C_{\M / \N}$, by the criterion for the existence of a chain class between two prescribed points in an individual fibre.
Since the anchor map is a local biholomorphism, its image is open.
Furthermore, $\dim_\CC (\M \times_\N \M) = 2 + \dim \N$, so the arrow space of the groupoid also has dimension $2 + \dim \N$.

Finally, the projection $Q = f \circ s = f \circ t$ is a holomorphic submersion.
Restricting the local continuation charts to $Q^{-1} (n)$ amounts to fixing the parameter $n$ and varying the two endpoints within $\M_n$.
These are precisely the local holomorphic charts of the absolute first homology groupoid $\rm{H}_1 (\M_n)$ constructed in the proof of \autoref{261124.164640.788}.
\end{proof}

\begin{proposition}[source fibres]
\label{261204.155741.415}
If $m \in \M_n$ and $\M_n^0 \subset \M_n$ is the connected component containing $m$, then there are canonical identifications of source fibres
\begin{eqn}
	s_\Pi^{-1} (m) \cong \tilde{\M}_n^0
\qqtext{and}
	s_\rm{H}^{-1} (m) \cong (\tilde{\M}_n^0)^\rm{ab} \times \H_1 (\M_n \setminus \M_n^0; \ZZ)
\fullstop
\end{eqn}
Here, $\tilde{\M}_n^0$ and $(\tilde{\M}_n^0)^\rm{ab}$ denote respectively the universal cover and the universal abelian cover of $\M_n^0$ based at $m$, and the first homology group in the second factor is regarded as a discrete space.
In particular, there is a canonical identification
\begin{eqn}
	\pi_0 \big( s_\rm{H}^{-1} (m) \big) \cong \H_1 (\M_n \setminus \M_n^0; \ZZ)
\end{eqn}
under which the connected component containing the identity arrow corresponds to the zero homology class.
The restrictions of the target maps to the connected components of the source fibres are respectively the universal covering map and the universal abelian covering map of $\M_n^0$.
\end{proposition}

\begin{proof}
Since $Q = f \circ s$, the source fibre over $m \in \M_n$ is contained entirely in $Q^{-1} (n)$.
By the preceding Proposition, the holomorphic Lie groupoid $Q^{-1} (n)$ is canonically identified with the corresponding absolute groupoid of the curve $\M_n$.
The assertion therefore follows immediately from \autoref{261124.165132.066}.
\end{proof}

Thus, the fibrewise fundamental groupoid is always source-connected and source-simply-connected, whereas the fibrewise first homology groupoid need not be either.
Note also that although the fibrewise groupoids may be non-Hausdorff, every fibre of their source and target maps, as well as every fibre of their projections to $\N$, is Hausdorff.

\begin{proposition}[comparison functor]
\label{261130.145538.956}
The comparison functor $\op{ab} : \Pi_1 (\M / \N) \to \rm{H}_1 (\M / \N)$ is holomorphic and a local biholomorphism on arrows.
Its image is precisely the source-connected subgroupoid $\rm{H}_1^\rm{sc} (\M / \N)$, which is an open holomorphic Lie subgroupoid of $\rm{H}_1 (\M / \N)$ canonically identified with the abelianisation of $\Pi_1 (\M / \N)$.
Thus, we have canonical holomorphic functors
\begin{eqn}
	\Pi_1 (\M / \N) \too \Pi_1 (\M / \N)^\rm{ab} \cong \rm{H}_1^\rm{sc} (\M / \N) \injj \rm{H}_1 (\M / \N)
\fullstop
\end{eqn}
Both the quotient and the inclusion functors are local biholomorphisms on arrows and restrict to the identity on objects.

Furthermore, on each source fibre over $m \in \M_n$, the comparison functor $\op{ab}$ is identified with the composition
\begin{eqn}
	\tilde{\M}_n^0 \too (\tilde{\M}_n^0)^\rm{ab} \injj (\tilde{\M}_n^0)^\rm{ab} \times \H_1 (\M_n \setminus \M_n^0; \ZZ)
\end{eqn}
where the first map is the canonical projection and the second map is the inclusion into the connected component labelled by the zero homology class.
Its restriction to the isotropy group at $m$ is identified with the composition
\begin{eqn}
	\pi_1 (\M_n^0, m) \too \pi_1 (\M_n^0, m)^\rm{ab} \cong \H_1 (\M_n^0; \ZZ) \injj \H_1 (\M_n; \ZZ)
\end{eqn}
of the abelianisation homomorphism and the canonical inclusion.
\end{proposition}

\begin{proof}
Since a path is in particular a singular $1$-chain, local continuation of path classes is compatible with local continuation of their corresponding chain classes.
Consequently, the comparison functor is locally the identity in the anchor coordinates of the two groupoids, so it is holomorphic and a local biholomorphism on arrows.

The identification of its image with the source-connected subgroupoid and with the abelianisation of the fibrewise fundamental groupoid follows by applying \autoref{261124.165419.237} to each fibre of $f$.
Furthermore, its image is open since the comparison functor is a local biholomorphism.
The description of its restrictions to the source fibres and the isotropy groups likewise follows from the corresponding descriptions in the absolute case.
\end{proof}

In particular, the comparison functor is surjective if and only if the first homology groupoid of every fibre of $f$ is source-connected.
Equivalently, for every $n \in \N$, either $\M_n$ is connected or $\H_1 (\M_n; \ZZ) = 0$.

All three groupoids $\Pi_1 (\M / \N)$, $\rm{H}_1^\rm{sc} (\M / \N)$, and $\rm{H}_1 (\M / \N)$ are integrations of the relative holomorphic tangent Lie algebroid $\cal{T}_{\M / \N}$.
Indeed, their groupoid anchor maps are local biholomorphisms to $\M \times_\N \M$, so their Lie algebroids are canonically identified with $\cal{T}_{\M / \N}$, equipped with its natural inclusion into $\cal{T}_\M$ and the usual Lie bracket of vertical vector fields.
The fibrewise fundamental groupoid $\Pi_1 (\M / \N)$ is its source-simply-connected integration.

\paragraph*{Differences between the absolute and fibrewise groupoids}
Unlike in the absolute case, the fibrewise groupoids need not be Hausdorff, their groupoid anchor maps need not be covering maps onto their images, and the images of their anchor maps need not be closed.
Furthermore, the source-connected subgroupoid of the fibrewise first homology groupoid, although always open, need not be closed.
We illustrate these phenomena with two elementary examples.

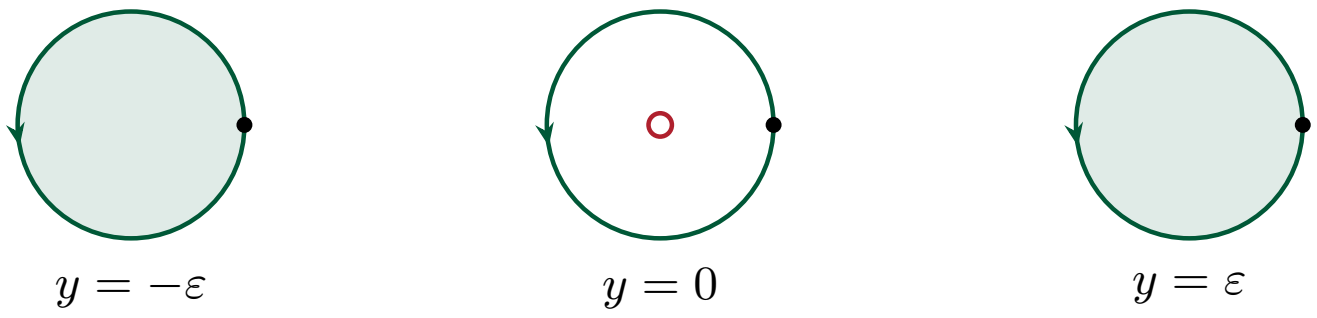
\begin{figure}[htbp]
\centering
\begin{tikzpicture}[font=\small]
  \fill[gcgreen!12] (0, 0) circle (0.75);
  \draw[gc contour] (0.75, 0) arc (0:360:0.75);
  \fill[black] (0.75, 0) circle (1.5pt);
  \node at (0, -1.08) {$y = -\epsilon$};

  \draw[gc contour] (4.25, 0) arc (0:360:0.75);
  \draw[gc puncture] (3.5, 0) circle (2.2pt);
  \fill[black] (4.25, 0) circle (1.5pt);
  \node at (3.5, -1.08) {$y = 0$};

  \fill[gcgreen!12] (7, 0) circle (0.75);
  \draw[gc contour] (7.75, 0) arc (0:360:0.75);
  \fill[black] (7.75, 0) circle (1.5pt);
  \node at (7, -1.08) {$y = \epsilon$};
\end{tikzpicture}
\caption{The loop $\gamma_y$ in three fibres of $\CC^2 \setminus \set{(0, 0)} \to \CC$, with $\epsilon > 0$.
For $y \neq 0$ it bounds the shaded disc.
At $y = 0$ it winds around the missing point.}
\label{261203.163525.199}
\end{figure}

\begin{example}[non-Hausdorff fibrewise groupoids]
\label{261124.202119.314}
Consider the holomorphic submersion
\begin{eqn}
	f : \M \coleq \CC^2 \setminus \set{(0,0)} \too \CC
\qtext{sending}
	(x,y) \mapstoo y
\fullstop
\end{eqn}
Its fibre over $0$ is $\CC^\times$, whereas its fibres over all other points are copies of $\CC$.
Consider the family of loops
\begin{eqn}
	\gamma_y (t) \coleq (e^{2\pi i t}, y)
\qtext{for}
	t \in [0,1]
\fullstop
\end{eqn}
The homotopy and homology classes of $\gamma_0$ are nontrivial, whereas those of $\gamma_y$ are trivial for every $y \neq 0$.
The unit circle in the $x$-coordinate is the same in every panel of \autoref{261203.163525.199}, but the centre of the disc it bounds in each nearby fibre is missing from the fibre over $0$.
Consequently, in either $\Pi_1 (\M / \CC)$ or $\rm{H}_1 (\M / \CC)$, the class of $\gamma_0$ and the identity arrow at $(1,0)$ are distinct arrows which cannot be separated by disjoint open neighbourhoods.
Thus, neither fibrewise groupoid is Hausdorff, even though every fibre of $f$ is connected.

Furthermore, the groupoid anchor maps are not covering maps onto their images, since the cardinalities of their fibres are not locally constant.
\end{example}

\begin{example}[disconnection of fibres]
\label{261124.202128.128}
Consider the holomorphic submersion
\begin{eqn}
	f : \M \coleq \CC^2 \setminus \set{u+v = 0} \too \CC
\qtext{sending}
	(u,v) \mapstoo uv
\fullstop
\end{eqn}
Note that $\M \cong \CC \times \CC^\times$ and hence $\M$ is Stein.

The fibre over $0$ is the disjoint union of two connected components:
\begin{eqn}
	\M_0 = \M_0^+ \sqcup \M_0^-
\qtext{where}
	\M_0^+ \coleq \CC^\times \times \set{0}
\qqtext{and}
	\M_0^- \coleq \set{0} \times \CC^\times
\fullstop
\end{eqn}
For every $z \neq 0$, the projection onto the first coordinate identifies the fibre $\M_z$ with
\begin{eqn}
	\CC^\times \setminus \set{u \in \CC^\times ~\big|~ u^2 + z = 0}
\end{eqn}
which is a connected Riemann surface obtained from the complex plane by removing three points.

Let $\DD \subset \CC$ be the open unit disc centred at $0$, and consider the two holomorphic sections of $f$ over $\DD$ given by
\begin{eqn}
	a(z) \coleq (1,z)
\qtext{and}
	b(z) \coleq (z,1)
\fullstop
\end{eqn}

\caps{The image of the anchor map.}
For every $z \in \DD \setminus \set{0}$, the pair $(a(z), b(z))$ belongs to $\C_{\M / \CC}$, whereas $(a(0), b(0))$ does not.
Thus, the common image $\C_{\M / \CC}$ of the groupoid anchor maps is not closed in $\M \times_\CC \M$.

\caps{The source-connected subgroupoid.}
Consider the family of $1$-cycles
\begin{eqn}
	\delta_z (t) \coleq (z e^{-2\pi i t}, e^{2\pi i t})
\qtext{for}
	z \in \DD
\qqtext{and}
	t \in [0,1]
\fullstop
\end{eqn}
Regard the homology class of $\delta_z$ as an isotropy arrow at $a(z)$ in the first homology groupoid of $\M_z$.
For every $z \neq 0$, this arrow belongs to the source-connected subgroupoid $\rm{H}_1^\rm{sc} (\M / \CC)$ since $\M_z$ is connected.
However, for $z = 0$, the cycle $\delta_0$ is supported in $\M_0^-$ and represents a nontrivial homology class therein, whilst its prescribed source and target $a(0)$ belong to $\M_0^+$.
Consequently, the corresponding arrow does not belong to the source-connected subgroupoid.

Since the family of arrows determined by $\delta_z$ is a local continuation of the arrow determined by $\delta_0$, the latter belongs to the closure of $\rm{H}_1^\rm{sc} (\M / \CC)$ in $\rm{H}_1 (\M / \CC)$.
Thus, the source-connected subgroupoid is not closed.

\caps{The covering property of the anchor maps.}
Consider the isotropy groups of the two fibrewise groupoids at the points $a(z)$ for $z \in \DD$.
For the fundamental groupoid, these isotropy groups are given by
\begin{eqn}
	\pi_1 (\M_z, a(z)) \cong
	\begin{cases}
		F_3 & \text{if $z \neq 0$} \\
		\ZZ & \text{if $z = 0$}
	\end{cases}
\fullstop{,}
\end{eqn}
where $F_3$ denotes the free group on three generators.
For the first homology groupoid, the corresponding isotropy groups are given by
\begin{eqn}
	\H_1 (\M_z; \ZZ) \cong
	\begin{cases}
		\ZZ^3 & \text{if $z \neq 0$} \\
		\ZZ^2 & \text{if $z = 0$}
	\end{cases}
\fullstop
\end{eqn}

If either of the groupoid anchor maps were a covering map onto its image, then its pullback along the holomorphic map
\begin{eqn}
	\DD \too \C_{\M / \CC}
\qtext{sending}
	z \mapstoo (a(z), a(z))
\end{eqn}
would be a covering map over $\DD$.
Since the groupoid operations are continuous, the resulting family of isotropy groups would form a local system of groups over $\DD$.
In particular, all its fibres would be isomorphic as groups, contradicting the above descriptions of the isotropy groups.
Thus, neither of the groupoid anchor maps is a covering map onto its image.
\end{example}

\enlargethispage{10pt}

The preceding example illustrates an important distinction between the absolute and fibrewise theories.
Whilst the additional arrows of the unrestricted first homology groupoid of an individual curve may appear extraneous from the point of view of integration along paths, in parameter families they may arise as limits of arrows represented by paths.
In particular, restricting the fibrewise first homology groupoid to its source-connected subgroupoid may discard homological information retained under local continuation.
It is also worth emphasising that these phenomena occur even when the total space $\M$ is Stein.

\subsection{Relative Central Charge}
\label{261204.155800.042}

Let $f : \M \to \N$ be a holomorphic submersion of complex manifolds of relative dimension one, and denote by $\Omega^1_{\M / \N}$ its relative holomorphic cotangent bundle.
Let $\d_{\M / \N}$ be the relative de Rham differential.
Recall that any relative holomorphic one-form $\omega \in \H^0 (\M, \Omega^1_{\M / \N})$ restricts to a holomorphic one-form $\omega_n$ on every fibre $\M_n$ of $f$.
Since the fibres of $f$ are complex curves, every such restriction $\omega_n$ is closed.

Every relative holomorphic one-form $\omega$ admits local holomorphic primitives.
Indeed, in a holomorphic submersion chart with coordinates $(z, n')$, where $z$ is the vertical coordinate, we may write $\omega = h(z, n') \d_{\M / \N} z$ for some holomorphic function $h$.
After shrinking the chart so that its intersections with the fibres are coordinate discs, there exists a holomorphic function $F(z, n')$ satisfying $\d_{\M / \N} F = \omega$.
Such a function $F$ is unique up to the addition of a holomorphic function pulled back from the base.

In particular, the integral of $\omega_n$ along a continuous path $\gamma : [0,1] \to \M_n$ may be defined entirely in terms of local holomorphic primitives as in \autoref{261124.190117.541}.
Indeed, choose a subdivision $0 = t_0 < t_1 < \cdots < t_r = 1$ such that each subpath $\gamma |_{[t_{i-1}, t_i]}$ is contained in an open subset $\U_i \subset \M$ on which $\omega$ admits a relative holomorphic primitive $F_i$.
Then we put
\begin{eqn}
	\int_\gamma \omega_n \coleq \sum_{i = 1}^r \big( F_i (\gamma(t_i)) - F_i (\gamma(t_{i-1})) \big)
\fullstop
\end{eqn}
This expression is independent of the choices of subdivision and local primitives, and agrees with the usual integral whenever the latter is defined.
Extending this construction by linearity gives the integral of $\omega_n$ along any finite singular $1$-chain in $\M_n$.

Furthermore, the integral of $\omega_n$ along the boundary of any singular $2$-chain in $\M_n$ vanishes.
Indeed, after sufficiently many simplicial subdivisions, the image of every constituent $2$-simplex is contained in an open subset on which $\omega_n$ admits a holomorphic primitive.
The integral along the boundary of each such simplex vanishes by cancellation of the values of the primitive at its vertices.
Adding these identities and cancelling the contributions of the internal edges proves the assertion.

\begin{definition}[central charge]
\label{261117.163419.869}
Given any relative holomorphic one-form $\omega \in \H^0 (\M, \Omega^1_{\M / \N})$, we define its \dfn{relative central charge}, or simply \dfn{central charge}, to be the function on the fibrewise first homology groupoid $\rm{H}_1 (\M / \N) \rightrightarrows \M$ given by
\begin{eqn}
	Z_\omega : \rm{H}_1 (\M / \N) \too \CC
\qtext{sending}
	[c] \mapstoo \int_c \omega_n
\qqtext{where}
	n \coleq Q ([c])
\fullstop
\end{eqn}
\end{definition}

\begin{proposition}
\label{261117.163426.766}
For any relative holomorphic one-form $\omega \in \H^0 (\M, \Omega^1_{\M / \N})$, its central charge $Z_\omega$ is a well-defined holomorphic groupoid $1$-cocycle.
Its relative differential is the multiplicative relative holomorphic one-form
\begin{eqn}
	\Theta_\omega \coleq \d_{\G / \N} Z_\omega = t^\ast \omega - s^\ast \omega
\fullstop{,}
\end{eqn}
where $\d_{\G / \N}$ is the relative de Rham differential for $Q : \G = \rm{H}_1 (\M / \N) \to \N$.
Its absolute differential $\d{Z_\omega}$ is a multiplicative holomorphic one-form on $\G$ whose image under the canonical projection $\Omega^1_\G \to \Omega^1_{\G / \N}$ is the relative one-form $\Theta_\omega$.

In fact, $\omega$ also defines a holomorphic groupoid $1$-cocycle $\tilde{Z}_\omega$ on the fibrewise fundamental groupoid,
\begin{eqn}
	\tilde{Z}_\omega : \Pi_1 (\M / \N) \too \CC
\qtext{given by}
	[\gamma] \mapstoo \int_\gamma \omega_n
\qqtext{where}
	n \coleq Q ([\gamma])
\fullstop{,}
\end{eqn}
which factors through the relative central charge $Z_\omega$ on the first homology groupoid via the comparison functor $\op{ab} : \Pi_1 (\M / \N) \to \rm{H}_1 (\M / \N)$:
\begin{eqn}
	\tilde{Z}_\omega = \op{ab}^\ast Z_\omega
\fullstop
\end{eqn}
In particular, for every $n \in \N$, the restrictions of $Z_\omega$ and $\tilde{Z}_\omega$ to the fibres of $Q$ over $n$ are precisely the central charges of $\omega_n$ on the corresponding absolute groupoids of $\M_n$.
\end{proposition}

\begin{proof}
Well-definedness follows from the preceding observation that the integral along the boundary of any singular $2$-chain in an individual fibre vanishes.
The cocycle identity follows immediately from the definition of the groupoid composition law by addition of chains.

To prove holomorphicity, fix a chain class $[c] \in \rm{H}_1 (\M / \N)$ with prescribed endpoints $m_1,m_2 \in \M_n$.
Choose a representative of $[c]$ consisting of a path $\gamma$ from $m_1$ to $m_2$ together with finitely many closed loops $\delta_1, \ldots, \delta_r$ in $\M_n$.
Subdivide each of these paths and loops into finitely many subpaths, each contained in a holomorphic submersion chart on which $\omega$ admits a relative holomorphic primitive.

Consider the local continuation chart of $[c]$ parametrised by a neighbourhood $\V$ of $(m_1,m_2)$ in $\M \times_\N \M$, constructed using \autoref{261124.194311.741}.
By construction, every subdivision point of every path and loop varies holomorphically with the prescribed endpoints $(m'_1, m'_2) \in \V$.
Moreover, after shrinking $\V$, each continued subpath remains in the corresponding holomorphic submersion chart.
If $F$ is the relative holomorphic primitive of $\omega$ on this chart, then the integral along the continued subpath is simply
\begin{eqn}
	F \big( p_2 (m'_1, m'_2) \big) - F \big( p_1 (m'_1, m'_2) \big)
\end{eqn}
where $p_1,p_2 : \V \to \M$ are the holomorphic maps describing the continuations of its two subdivision points.
Thus, the integral along each subpath depends holomorphically on $(m'_1, m'_2)$.
Adding these finitely many contributions proves that the central charge $Z_\omega$ is holomorphic in the local continuation charts.

Restricting the differential of $Z_\omega$ to the fibres of $Q$ and applying the differential identity of \autoref{261116.181133.102} yields
\begin{eqn}
	\d_{\G / \N} Z_\omega = t^\ast \omega - s^\ast \omega
\fullstop
\end{eqn}
Taking the relative and absolute differentials of the cocycle identity yields the multiplicativity identities
\begin{eqn}
	m^\ast \Theta_\omega = \pr_1^\ast \Theta_\omega + \pr_2^\ast \Theta_\omega
\qqtext{and}
	m^\ast \d{Z_\omega} = \pr_1^\ast \d{Z_\omega} + \pr_2^\ast \d{Z_\omega}
\fullstop
\end{eqn}
Here, the first identity is an identity of relative one-forms on the space of composable arrows over $\N$, whilst the second is an identity of absolute one-forms.

Finally, the factorisation $\tilde{Z}_\omega = \op{ab}^\ast Z_\omega$ and the identification of the restrictions of $Z_\omega$ and $\tilde{Z}_\omega$ to the fibres of $Q$ with the corresponding absolute central charges follow immediately from their defining formulas.
\end{proof}

\paragraph*{Relative and absolute differentials}
It is important to distinguish the relative differential $\Theta_\omega$ of the central charge from its absolute differential $\d{Z_\omega}$.
The former describes the variation of the central charge with respect to the endpoints of a chain within a fixed fibre, whilst the latter also describes its variation with respect to the parameter in the base.
The relative differential $\Theta_\omega$ is the pullback along the groupoid anchor map of the relative one-form
\begin{eqn}
	\pr_2^\ast \omega - \pr_1^\ast \omega
	\in \H^0 (\M \times_\N \M, \Omega^1_{(\M \times_\N \M) / \N})
\fullstop
\end{eqn}
In particular, it is insensitive to the homological information of the chain.
Thus the relative differential $\Theta_\omega$ is determined by the endpoints of the chain, whilst the absolute differential $\d Z_\omega$ can also detect the variation of periods from one fibre to another.

\paragraph*{Central charge on source and target fibres}
As in the absolute case, the restriction of the multiplicative relative one-form $\Theta_\omega$ to any source fibre $s^{-1} (m)$ over a point $m \in \M_n$ is simply the pullback of $\omega_n$ along the target projection:
\begin{eqn}
	\Theta_\omega |_{s^{-1} (m)} = \d{\big( Z_\omega |_{s^{-1} (m)} \big)} = (t|_{s^{-1} (m)})^\ast \omega_n
\fullstop
\end{eqn}
Similarly, its restriction to any target fibre is the negative of the pullback of $\omega_n$ along the source projection:
\begin{eqn}
	\Theta_\omega |_{t^{-1} (m)} = \d{\big( Z_\omega |_{t^{-1} (m)} \big)} = -(s|_{t^{-1} (m)})^\ast \omega_n
\fullstop
\end{eqn}
Consequently, if $\omega$ is nowhere vanishing as a relative one-form, then the restrictions of the central charge to every source fibre and every target fibre are local biholomorphisms to $\CC$.

\begin{corollary}
\label{261204.155820.873}
If $\omega \in \H^0 (\M, \Omega^1_{\M / \N})$ is nowhere vanishing, then both maps
\begin{eqn}
	(s, Z_\omega), (t, Z_\omega) : \rm{H}_1 (\M / \N) \too \M \times \CC
\end{eqn}
are local biholomorphisms.
\end{corollary}

\begin{proof}
Since $s$ and $t$ are holomorphic submersions of relative dimension one, it suffices to show that the differential of $Z_\omega$ is nonvanishing along the tangent spaces to their respective fibres.
This follows immediately from the preceding differential identities, the fact that the restrictions of the source and target maps to the fibres of one another are local biholomorphisms, and the assumption that $\omega$ is nowhere vanishing.
The assertion then follows from the holomorphic inverse function theorem.
\end{proof}

Thus, a nowhere vanishing relative holomorphic one-form on $\M$ provides natural local holomorphic coordinates on the fibrewise first homology groupoid, in which one of the two endpoint coordinates is replaced by the central charge.

\paragraph*{Periods of the relative central charge}
For every point $m \in \M_n$, the restriction of the central charge $Z_\omega$ to the isotropy group at $m$ is precisely the period homomorphism
\begin{eqn}
	P_{\omega,n} : \H_1 (\M_n; \ZZ) \too \CC
\qtext{sending}
	[c] \mapstoo \oint_c \omega_n
\fullstop
\end{eqn}
Denote the subgroup of periods of $\omega_n$ by $\Lambda_{\omega,n} \coleq \image (P_{\omega,n}) \subset \CC$.
As in the absolute case, for any pair of points $m_1,m_2$ belonging to the same connected component of $\M_n$, we have
\begin{eqn}
	Z_\omega \big( \rm{H}_1 (\M_n) (m_1,m_2) \big) = Z_\omega ([c_0]) + \Lambda_{\omega,n}
\end{eqn}
where $[c_0]$ is any reference chain class from $m_1$ to $m_2$ in $\M_n$.
The nonempty fibres of this restriction of the central charge are torsors for $\ker (P_{\omega,n})$.

Unlike in the absolute case, both the homology groups $\H_1 (\M_n; \ZZ)$ and the subgroups of periods $\Lambda_{\omega,n}$ may vary with the parameter $n \in \N$.
In particular, the homology groups of the fibres of $f$ need not form a local system on $\N$.
Nevertheless, every individual homology class admits a local continuation, and its period varies holomorphically under this continuation.

More precisely, let $[\delta_n] \in \H_1 (\M_n; \ZZ)$ be any homology class, and denote by $[\delta_{n'}]$ its local continuation to the nearby fibres $\M_{n'}$.
Then the function
\begin{eqn}
	n' \mapstoo P_{\omega, n'} ([\delta_{n'}]) = \oint_{\delta_{n'}} \omega_{n'}
\end{eqn}
is holomorphic.
Indeed, choose any local holomorphic section $a$ of $f$ over a neighbourhood of $n \in \N$ and regard each continued homology class $[\delta_{n'}]$ as an isotropy arrow at $a(n')$.
These arrows constitute a holomorphic local continuation in $\rm{H}_1 (\M / \N)$, and their periods are precisely their central charges.

\paragraph*{Variation of periods and differentials}
Translation of a chain class $[c]$ in $\M_n$ by a homology class $[\delta_n] \in \H_1 (\M_n; \ZZ)$ changes its central charge by the corresponding period:
\begin{eqn}
	Z_\omega ([c] + [\delta_n]) = Z_\omega ([c]) + P_{\omega,n} ([\delta_n])
\fullstop
\end{eqn}
Consequently, as in the absolute case, translation by a homology class does not change the relative differential of the central charge.

However, in the relative setting, this need not be true of the absolute differential.
Indeed, let $[\delta_{n'}]$ be a local continuation of $[\delta_n]$ over a neighbourhood $\V \subset \N$ of $n$, and denote the corresponding holomorphic period function by
\begin{eqn}
	p_\delta : \V \too \CC
\qtext{given by}
	n' \mapstoo P_{\omega, n'} ([\delta_{n'}])
\fullstop
\end{eqn}
Translation by the locally continued homology class defines a holomorphic automorphism of the arrow space over $\V$:
\begin{eqn}
	T_\delta : Q^{-1} (\V) \too Q^{-1} (\V)
\qtext{sending}
	[c] \mapstoo [c] + [\delta_{Q([c])}]
\fullstop
\end{eqn}
It commutes with the source and target maps, and satisfies
\begin{eqn}
	T_\delta^\ast Z_\omega = Z_\omega + Q^\ast p_\delta
\fullstop
\end{eqn}
Taking the relative and absolute differentials of this identity gives respectively
\begin{eqn}
	T_\delta^\ast \Theta_\omega = \Theta_\omega
\qqtext{and}
	T_\delta^\ast \d{Z_\omega} = \d{Z_\omega} + Q^\ast \d{p_\delta}
\fullstop
\end{eqn}
Thus, although the relative differential of the central charge is invariant under translation by locally continued homology classes, the absolute differential is invariant precisely when the corresponding periods are locally constant.

\paragraph*{Periods in disconnected fibres}
As in the absolute case, the central charge on the unrestricted fibrewise first homology groupoid accounts for the periods of $\omega_n$ along cycles supported in all connected components of $\M_n$, rather than only in the component containing the prescribed endpoints of a chain.

More precisely, if the prescribed endpoints of a chain $[c]$ belong to the same connected component $\M_n^0 \subset \M_n$, then under the canonical decomposition
\begin{eqn}
	[c] = ([c_0], [\delta]) \in \rm{H}_1 (\M_n^0) (m_1,m_2) \times \H_1 (\M_n \setminus \M_n^0; \ZZ)
\end{eqn}
we have
\begin{eqn}
	Z_\omega ([c]) = Z_{\omega_n|_{\M_n^0}} ([c_0]) + \oint_\delta \omega_n
\fullstop
\end{eqn}
However, unlike in the absolute case, the distinction between these two types of period contributions need not be preserved under continuation in the parameter space.
Indeed, as illustrated in \autoref{261124.202128.128}, a cycle supported in the connected component containing the prescribed endpoints of a chain in one fibre may, upon continuation to another fibre, become supported in a different connected component.

\begin{example}
Let us return to the holomorphic submersion $f : \M \to \CC$ of \autoref{261124.202128.128}, where $\M = \CC^2 \setminus \set{u+v = 0}$ and $f(u,v) = uv$.
Consider the relative holomorphic one-form $\omega$ on $\M$ defined by
\begin{eqn}
	\omega \coleq
	\begin{cases}
		u^{-1} \d_{\M / \CC} u & \text{on $\set{ u \neq 0 }$} \\
		-v^{-1} \d_{\M / \CC} v & \text{on $\set{ v \neq 0 }$}
	\end{cases}
\fullstop
\end{eqn}
These two expressions agree on their common domain, since $\d_{\M / \CC} (uv) = 0$.

Recall the holomorphic section $a(z) = (1,z)$ of $f$ and the family of cycles $\delta_z$ given by
\begin{eqn}
	\delta_z (t) = (z e^{-2\pi i t}, e^{2\pi i t})
\qtext{for}
	t \in [0,1]
\fullstop
\end{eqn}
Regarded as an isotropy arrow at $a(z)$, the class of $\delta_z$ has central charge
\begin{eqn}
	Z_\omega ([\delta_z]) = -2\pi i
\end{eqn}
for every $z \in \DD$.
For $z \neq 0$, the class of $\delta_z$ admits a representative given by a loop based at $a(z)$.
However, for $z = 0$, the cycle $\delta_0$ is supported in the connected component $\M_0^-$, whilst $a(0)$ belongs to the connected component $\M_0^+$.

Thus, the nonzero period of a locally continued cycle persists even when that cycle becomes supported in a connected component entirely unrelated to the prescribed endpoints.
The unrestricted fibrewise first homology groupoid retains this continued arrow and its central charge, whereas its source-connected subgroupoid does not contain the limiting arrow.
\end{example}

\subsection{The Hausdorff Property for Fibrewise Groupoids}
\label{261116.190638.662}

In general, the fibrewise first homology and homotopy groupoids of $f : \M \to \N$ are holomorphic Lie groupoids whose arrow manifolds may well be non-Hausdorff; see \autoref{261124.202119.314}.
However, if the total space $\M$ is Stein --- which is the situation that will be relevant to our main construction in \ref{261110.172550.596} --- then it turns out that these groupoids are in fact Hausdorff.

\begin{theorem}[Hausdorff property for fibrewise groupoids]
\label{261110.122004.935}
Let $f : \M \to \N$ be a holomorphic submersion between complex manifolds of relative dimension one, and suppose that $\M$ is a Stein manifold.
Then both groupoids $\Pi_1 (\M / \N)$ and $\rm{H}_1 (\M / \N)$ are Hausdorff holomorphic Lie groupoids.
Moreover, global holomorphic functions separate the points of each arrow manifold.
\end{theorem}

The proof of this theorem relies on the following three lemmas.
The first one gives us the ability to lift any prescribed periods in a given fibre to a global relative holomorphic one-form.

\begin{lemma}[extension from a fibre and prescription of periods]
\label{261117.164923.473}
Under the hypotheses of \autoref{261110.122004.935}, every fibre of $f$ is a possibly disconnected union of noncompact Riemann surfaces, and the restriction map
\begin{eqn}
	\H^0 (\M, \Omega^1_{\M / \N})
	\too
	\H^0 (\M_n, \Omega^1_{\M_n})
\end{eqn}
is surjective for all $n \in \N$.
On each fibre, the periods of a holomorphic one-form may be prescribed by an arbitrary homomorphism $\H_1 (\M_n; \ZZ) \to \CC$.
Consequently, any such prescription is realised by the restriction of a global relative holomorphic one-form on $\M$.
\end{lemma}

\begin{proof}
The proof rests on three classical facts.
First, closed complex submanifolds of Stein manifolds are Stein.
Second, every complex-valued period homomorphism on a Stein curve is realised by a holomorphic one-form.
And third, Cartan's Theorem B ensures that holomorphic relative one-forms on a fibre extend to global relative one-forms on the total space.

Each fibre $\M_n$ is a closed complex submanifold of the Stein manifold $\M$, hence is itself Stein.
Its connected components are therefore noncompact Riemann surfaces with free fundamental groups and free abelian first homology groups.
The holomorphic Poincare sequence on the fibre is exact:
\begin{eqn}
	0
	\too
	\underline{\CC}_{\M_n}
	\too
	\cal{O}_{\M_n}
	\overset{\d}{\too}
	\Omega^1_{\M_n}
	\too
	0
\fullstop
\end{eqn}
Since $\H^1 (\M_n, \cal{O}_{\M_n}) = 0$, its cohomology sequence gives a surjection
\begin{eqn}
	\H^0 (\M_n, \Omega^1_{\M_n})
	\too
	\H^1 (\M_n, \CC)
	\cong
	\Hom \big( \H_1 (\M_n; \ZZ), \CC \big)
\fullstop
\end{eqn}
This is the period map; see also~\cite[Theorem~28.6]{Forster1981}.

Let $\iota : \M_n \inj \M$ be the inclusion, and let $\cal{I}$ be its ideal sheaf.
Since $f$ is a submersion, the relative cotangent bundle restricts to the cotangent bundle of the fibre, and there is a short exact sequence
\begin{eqn}
	0
	\too
	\cal{I} \Omega^1_{\M / \N}
	\too
	\Omega^1_{\M / \N}
	\too
	\iota_\ast \Omega^1_{\M_n}
	\too
	0
\fullstop
\end{eqn}
Cartan's Theorem B gives
\begin{eqn}
	\H^1 (\M, \cal{I} \Omega^1_{\M / \N}) = 0
\fullstop
\end{eqn}
The resulting restriction map is surjective; see~\cite{GrauertRemmert1979}.
A form on one fibre component may first be extended by zero to the remaining components, then extended to $\M$.
\end{proof}

The other two lemmas concern Chen's iterated integrals~\cite{Chen1977}.
They are only needed for the fundamental groupoid in order to distinguish homotopy classes which cannot be distinguished by ordinary periods.

Let $\omega_1, \ldots, \omega_r$ be global relative holomorphic one-forms on $\M$.
Iterated integrals are easiest to define for a piecewise smooth fibrewise path $\gamma$.
If we write $\gamma^\ast \omega_i = a_i(t) \d{t}$, then for any nonempty word $i_1 \cdots i_n$ on letters $\set{1, \ldots, r}$, define the corresponding \dfn{iterated integral} over $\gamma$ by
\begin{eqntag}
\label{261123.120759.638}
	\int_\gamma \omega_{i_1} \cdots \omega_{i_n}
	\coleq
	\int_{0 \leq t_1 \leq \cdots \leq t_n \leq 1}
		a_{i_1} (t_1) \cdots a_{i_n} (t_n) \d{t_1} \cdots \d{t_n}
\fullstop
\end{eqntag}
For the empty word, the iterated integral is set to equal $1$.

More generally, just as ordinary integrals along continuous paths may be defined in terms of local holomorphic primitives, iterated integrals may be defined in terms of local holomorphic solutions of a differential equation.
Consider the algebra of formal power series in abstract noncommuting variables $\CC \langle\!\langle T_1, \ldots, T_r \rangle\!\rangle$ with augmentation ideal $\frak{m}$ generated by $T_1, \ldots, T_r$.
Consider the following formal relative holomorphic one-form and the associated relative differential equation:
\begin{eqntag}
\label{261124.222419.643}
	\Omega \coleq \sum_{i = 1}^r \omega_i T_i
\qqtext{and}
	\d_{\M / \N} P = P \Omega
\fullstop
\end{eqntag}
All constructions involving formal power series are understood coefficientwise, or equivalently modulo every power of the augmentation ideal $\frak{m}$.

Since the fibres of $f$ have dimension one, this differential equation is integrable.
In fact, writing a formal solution $P$ with values in $1 + \frak{m}$ in the form
\begin{eqn}
	P = 1 + \sum_{k = 1}^\infty \sum_{i_1, \ldots, i_k = 1}^r P_{i_1 \cdots i_k} T_{i_1} \cdots T_{i_k}
\end{eqn}
the differential equation \eqref{261124.222419.643} is equivalent to the following system of differential equations for its coefficients:
\begin{eqn}
	\d_{\M / \N} P_{i_1 \cdots i_k}
	=
	P_{i_1 \cdots i_{k-1}} \omega_{i_k}
\fullstop{,}
\end{eqn}
where the coefficient corresponding to the empty word is set to equal $1$.
Thus, on any holomorphic submersion chart $\U \cong \DD \times \W$, the equation \eqref{261124.222419.643} may be solved recursively in the total degree of the formal variables by successively taking relative holomorphic primitives.
For any fixed $z_0 \in \DD$, there is a unique holomorphic solution with values in $1 + \frak{m}$ satisfying the initial condition $P(z_0, n') = 1$ for all $n' \in \W$.

Now let $\gamma : [0,1] \to \M_n$ be an arbitrary continuous path in a fibre of $f$.
Choose a subdivision $0 = t_0 < t_1 < \cdots < t_k = 1$ such that the image of every subpath $\gamma|_{[t_{i-1}, t_i]}$ is contained in a holomorphic submersion chart $\U_i$ on which \eqref{261124.222419.643} admits a holomorphic solution $P_i$ with values in $1 + \frak{m}$.
We define the \dfn{transport series} along $\gamma$ by
\begin{eqn}
	P(\gamma) \coleq \prod_{i = 1}^k \Big( P_i(\gamma(t_{i-1}))^{-1} P_i(\gamma(t_i)) \Big)
\fullstop
\end{eqn}
The factors are ordered from left to right in increasing order of $i$.
We define the \dfn{iterated integrals} of $\omega_1, \ldots, \omega_r$ along the continuous path $\gamma$ to be the coefficients of this formal power series:
\begin{eqntag}
\label{i261124.221131.401}
	P (\gamma) = 1 + \sum_{k = 1}^\infty \sum_{i_1, \ldots, i_k = 1}^r
	\bigg( \int_\gamma \omega_{i_1} \cdots \omega_{i_k} \bigg)
	T_{i_1} \cdots T_{i_k}
	\in \CC \langle\!\langle T_1, \ldots, T_r \rangle\!\rangle
\fullstop
\end{eqntag}
As before, the iterated integral corresponding to the empty word is set to equal $1$.

Concretely, suppose that the entire path $\gamma$ is contained in a single vertical coordinate disc, and let $x = \gamma(0)$ and $y = \gamma(1)$.
We may normalise the restriction of the local solution $P$ to this disc by requiring that $P(x) = 1$, so that $P(\gamma) = P(y)$.
In terms of the coefficients of this normalised solution, the first few iterated integrals are simply
\begin{eqns}
	P_i(y) &= \int_\gamma \omega_i
	\fullstop{,}
	\\
	P_{ij}(y) &= \int_\gamma \omega_i \omega_j = \int_\gamma P_i \omega_j
	\fullstop{,}
	\\
	P_{ijk}(y) &= \int_\gamma \omega_i \omega_j \omega_k = \int_\gamma P_{ij} \omega_k
	\fullstop
\end{eqns}
More generally, the iterated integral corresponding to any nonempty word $i_1 \cdots i_k$ is given recursively by
\begin{eqn}
	\int_\gamma \omega_{i_1} \cdots \omega_{i_k}
	=
	\int_\gamma P_{i_1 \cdots i_{k-1}} \omega_{i_k}
\fullstop
\end{eqn}
The integrals on the right-hand sides are ordinary integrals of holomorphic one-forms along continuous paths, understood in the sense of \autoref{261124.190117.541}.
In particular, when $\gamma$ is piecewise differentiable, this recursive construction recovers the classical iterated integrals \eqref{261123.120759.638}, by successive integration over the ordered parameters.

\begin{lemma}[transport series]
\label{261124.215503.224}
The transport series $P(\gamma)$ is independent of the choice of subdivision and local solutions, and depends only on the fibrewise fixed-endpoint homotopy class of $\gamma$.
Furthermore, for any two composable fibrewise paths $\gamma_1, \gamma_2$, we have
\begin{eqn}
	P(\gamma_2 \circ \gamma_1) = P(\gamma_1) P(\gamma_2)
\fullstop
\end{eqn}
In other words, $P$ defines a groupoid antihomomorphism
\begin{eqn}
	P : \Pi_1 (\M / \N) \too 1 + \frak{m}
\end{eqn}
where $1 + \frak{m}$ is regarded as a multiplicative groupoid with a single object.
\end{lemma}

\begin{proof}
We first establish independence of the choice of local solutions.
Suppose that $P$ and $P'$ are two local solutions of \eqref{261124.222419.643} with values in $1 + \frak{m}$.
Then, on their common domain of definition, we have
\begin{eqn}
	\d_{\M / \N} (P'P^{-1})
	=
	P'\Omega P^{-1} - P'\Omega P^{-1}
	=
	0
\fullstop
\end{eqn}
Consequently, $P'P^{-1}$ is constant on every connected component of the intersection of their common domain with a fibre of $f$.
In particular, if $x,y$ belong to the same such connected component, then
\begin{eqn}
	P(x)^{-1} P(y) = P'(x)^{-1} P'(y)
\fullstop
\end{eqn}
This establishes independence of the choice of local solutions.

Furthermore, for any three points $x, y, z$ belonging to a vertical coordinate disc on which $P$ is defined, we have
\begin{eqn}
	\big( P(x)^{-1} P(y) \big) \big( P(y)^{-1} P(z) \big) = P(x)^{-1} P(z)
\fullstop
\end{eqn}
Consequently, the transport series is unchanged under refinement of the subdivision of $\gamma$.
Since any two subdivisions admit a common refinement, it follows that the transport series is independent of all the choices involved in its construction.

Next, we establish invariance under fixed-endpoint homotopy.
Let $\gamma_0, \gamma_1 : [0,1] \to \M_n$ be two paths with the same endpoints, and let $H : [0,1]^2 \to \M_n$ be a fixed-endpoint homotopy between them.
Subdivide the parameter square $[0,1]^2$ into sufficiently small rectangles so that the image under $H$ of each rectangle is contained in a holomorphic submersion chart on which \eqref{261124.222419.643} admits a local solution.
For each such rectangle, the transport series along its lower and right edges equals the transport series along its left and upper edges, since both are given by $P(x)^{-1} P(y)$, where $x$ and $y$ are the images of its lower-left and upper-right vertices, respectively.
Applying this identity successively to the rectangles of the subdivision, we conclude that the transport series along the lower and right edges of the entire parameter square equals the transport series along its left and upper edges.
Since the homotopy fixes the endpoints, its restriction to each of the two vertical edges is a constant path, whose transport series is equal to $1$.
It follows that $P(\gamma_0) = P(\gamma_1)$.

Finally, the concatenation identity follows immediately from the definition of the transport series by choosing subdivisions of $\gamma_1$ and $\gamma_2$ and taking their concatenation as the subdivision of $\gamma_2 \circ \gamma_1$.
In particular, the transport series of a constant path is equal to $1$, and the transport series of the reverse path $\gamma^{-1}$ is equal to $P(\gamma)^{-1}$.
Thus, $P$ defines a groupoid antihomomorphism from $\Pi_1 (\M / \N)$ to $1 + \frak{m}$.
\end{proof}

For a piecewise differentiable path, the transport series constructed above agrees with the generating series of the classical iterated integrals \eqref{261123.120759.638} because the latter satisfy the same differential equation along each subpath and the same concatenation identity.

\begin{lemma}[iterated integrals]
\label{261123.124111.515}
For every word $i_1 \cdots i_k$, the corresponding iterated integral of the one-forms $\omega_1, \ldots, \omega_r$ is invariant under fibrewise fixed-endpoint homotopy and defines a holomorphic function on the fibrewise fundamental groupoid:
\begin{eqn}
	\Pi_1 (\M / \N) \too \CC
\qtext{sending}
	[\gamma] \mapstoo \int_\gamma \omega_{i_1} \cdots \omega_{i_k}
\fullstop
\end{eqn}
Furthermore, for any two composable fibrewise paths $\gamma_1, \gamma_2$, the iterated integrals satisfy the following factorisation identity:
\begin{eqn}
	\int_{\gamma_2 \circ \gamma_1} \omega_{i_1} \cdots \omega_{i_k}
	=
	\sum_{j = 0}^k
	\bigg(\int_{\gamma_1} \omega_{i_1} \cdots \omega_{i_j} \bigg)
	\bigg(\int_{\gamma_2} \omega_{i_{j+1}} \cdots \omega_{i_k} \bigg)
\fullstop
\end{eqn}
\end{lemma}

\begin{proof}
Since the iterated integrals are precisely the coefficients of the transport series, their invariance under fixed-endpoint homotopy follows immediately from \autoref{261124.215503.224}.

To prove holomorphicity, fix a path class $[\gamma] \in \Pi_1 (\M / \N)$ with endpoints $m_1,m_2 \in \M_n$.
Choose a subdivision $0 = t_0 < t_1 < \cdots < t_\ell = 1$ such that the image of every subpath $\gamma|_{[t_{i-1}, t_i]}$ is contained in a holomorphic submersion chart $\U_i$ on which \eqref{261124.222419.643} admits a holomorphic solution $P_i$ with values in $1 + \frak{m}$.

Consider a local continuation chart of $[\gamma]$ parametrised by a neighbourhood $\V$ of $(m_1,m_2)$ in $\M \times_\N \M$, constructed using \autoref{261124.194311.741}.
For every $i = 0, \ldots, \ell$, the corresponding subdivision point of the continued path varies holomorphically with the prescribed endpoints, giving rise to a holomorphic map
\begin{eqn}
	p_i : \V \too \M
\qtext{given by}
	p_i (m'_1, m'_2) \coleq \gamma_{m'_1, m'_2}(t_i)
\fullstop
\end{eqn}
Moreover, after shrinking $\V$, the image of every continued subpath remains in the corresponding submersion chart $\U_i$.
Consequently, in this local continuation chart the transport series takes the form
\begin{eqn}
	P(\gamma_{m'_1, m'_2})
	=
	\prod_{i = 1}^\ell
	\Big(
		P_i(p_{i-1}(m'_1, m'_2))^{-1}
		P_i(p_i(m'_1, m'_2))
	\Big)
\fullstop
\end{eqn}
Every coefficient of each factor is a holomorphic function on $\V$, since multiplication and inversion of formal power series with constant term $1$ are defined coefficientwise by polynomial operations on their coefficients.
The same therefore holds for every coefficient of the product.
Thus, every iterated integral defines a holomorphic function on $\Pi_1 (\M / \N)$.

Finally, by \autoref{261124.215503.224}, the transport series satisfies the concatenation identity
\begin{eqn}
	P(\gamma_2 \circ \gamma_1) = P(\gamma_1) P(\gamma_2)
\fullstop
\end{eqn}
Comparing the coefficients of the monomial $T_{i_1} \cdots T_{i_k}$ on both sides yields the stated factorisation identity.
\end{proof}

Observe that the iterated integrals corresponding to words of length one are precisely the holomorphic groupoid $1$-cocycles $\tilde{Z}_{\omega_i}$ introduced in \autoref{261117.163426.766}.
In particular, they factor through the comparison functor $\op{ab} : \Pi_1 (\M / \N) \to \rm{H}_1 (\M / \N)$.
In contrast, iterated integrals corresponding to longer words need not factor through this functor.
As we will see in the proof of \autoref{261110.122004.935}, the collection of all iterated integrals of global relative holomorphic one-forms distinguishes any two distinct homotopy classes of paths with the same endpoints.

\begin{proof}[Proof of \autoref{261110.122004.935}.]
The holomorphic Lie groupoid structures on $\Pi_1 (\M / \N)$ and $\rm{H}_1 (\M / \N)$ were established in \autoref{261124.192451.929}.
It remains to show that global holomorphic functions separate the points of their arrow manifolds, from which the Hausdorff property will follow immediately.

\caps{Separation of arrows with different endpoints.}
Since $\M$ is Stein, any two distinct points of $\M$ can be separated by a global holomorphic function.
Consequently, if two arrows in either groupoid have different sources or different targets, they can be separated by the pullback of a global holomorphic function on $\M$ along the source or target map, respectively.
Thus, it remains to separate distinct arrows with the same prescribed endpoints.

\caps{Separation of homology classes.}
Let $[c_1]$ and $[c_2]$ be two distinct arrows in $\rm{H}_1 (\M / \N)$ with the same endpoints $a,b \in \M_n$.
Their difference defines a nonzero homology class
\begin{eqn}
	\eta \coleq [c_1 - c_2] \in \H_1 (\M_n; \ZZ)
\fullstop
\end{eqn}
Since $\M_n$ is a Stein curve, its first homology group is free abelian.
In particular, there exists a homomorphism
\begin{eqn}
	\chi : \H_1 (\M_n; \ZZ) \too \CC
\qtext{such that}
	\chi (\eta) \neq 0
\fullstop
\end{eqn}
By \autoref{261117.164923.473}, we may realise $\chi$ as the period homomorphism of the restriction to $\M_n$ of a global relative holomorphic one-form $\omega$ on $\M$:
\begin{eqn}
	P_{\omega,n} = \chi
\fullstop
\end{eqn}
Consequently, the corresponding relative central charge $Z_\omega$ satisfies
\begin{eqn}
	Z_\omega ([c_1]) - Z_\omega ([c_2])
	=
	P_{\omega,n} (\eta)
	=
	\chi (\eta)
	\neq 0
\fullstop
\end{eqn}
Since $Z_\omega$ is a global holomorphic function on $\rm{H}_1 (\M / \N)$ by \autoref{261117.163426.766}, this establishes holomorphic separability of the fibrewise first homology groupoid.

\caps{Separation of homotopy classes.}
Let $[\gamma_1]$ and $[\gamma_2]$ be two distinct arrows in $\Pi_1 (\M / \N)$ with the same endpoints $a,b \in \M_n$, and let $\Z \subset \M_n$ be the connected component containing these endpoints.
The loop obtained by concatenating $\gamma_1$ with the reverse of $\gamma_2$ represents a nontrivial element
\begin{eqn}
	\lambda \coleq [\gamma_2^{-1} \circ \gamma_1] \in \pi_1 (\Z, a)
\fullstop
\end{eqn}
Since $\Z$ is a noncompact Riemann surface, its fundamental group is free.
Choose a free basis for $\pi_1 (\Z, a)$, and let $\delta_1, \ldots, \delta_r$ be the finitely many generators of this basis which occur in the reduced word representing $\lambda$.
In particular, the subgroup
\begin{eqn}
	\H \coleq \langle \delta_1, \ldots, \delta_r \rangle \subset \pi_1 (\Z, a)
\end{eqn}
is a free group of rank $r$ containing $\lambda$.

The homology classes $[\delta_1], \ldots, [\delta_r]$ form part of a basis for the free abelian group $\H_1 (\Z; \ZZ)$ and hence also for $\H_1 (\M_n; \ZZ)$.
Thus, by \autoref{261117.164923.473}, we may choose global relative holomorphic one-forms $\omega_1, \ldots, \omega_r$ on $\M$ whose restrictions to $\M_n$ satisfy the period normalisation
\begin{eqn}
	\int_{\delta_i} \omega_j = \delta_{ij}
\qtext{for all}
	1 \leq i,j \leq r
\fullstop
\end{eqn}

Consider $\CC \langle\!\langle T_1, \ldots, T_r \rangle\!\rangle$ with augmentation ideal $\frak{m}$ as before, and consider the transport series $P(\gamma)$ of the relative holomorphic one-forms $\omega_1, \ldots, \omega_r$ defined by \eqref{i261124.221131.401}.
By \autoref{261124.215503.224}, this series defines a groupoid antihomomorphism
\begin{eqn}
	P : \Pi_1 (\M / \N) \too 1 + \frak{m}
\fullstop
\end{eqn}
Consequently, its inverse $\tilde{P}(\gamma) \coleq P(\gamma)^{-1}$ defines a groupoid homomorphism
\begin{eqn}
	\tilde{P} : \Pi_1 (\M / \N) \too 1 + \frak{m}
\fullstop
\end{eqn}
In particular, restricting $\tilde{P}$ to the isotropy group at $a$ and further to its subgroup $\H$, we obtain a group homomorphism
\begin{eqn}
	\tilde{P}|_\H : \H \too 1 + \frak{m}
\fullstop
\end{eqn}
We claim that this homomorphism is injective.

Indeed, by the prescribed period normalisation, the linear terms of the transport series of each generator $\delta_i$ are given by
\begin{eqn}
	P(\delta_i)
	\equiv
	1 + \sum_{j = 1}^r \bigg( \int_{\delta_i} \omega_j \bigg) T_j
	=
	1 + T_i
	\mod \frak{m}^2
\fullstop
\end{eqn}
Consequently,
\begin{eqn}
	\tilde{P}(\delta_i) \equiv 1 - T_i \mod \frak{m}^2
\fullstop
\end{eqn}
It follows that the substitution
\begin{eqn}
	T_i \mapstoo \tilde{P}(\delta_i) - 1
\end{eqn}
defines an automorphism $\Phi$ of the algebra $\CC \langle\!\langle T_1, \ldots, T_r \rangle\!\rangle$ of noncommutative formal power series.
Indeed, the substitution preserves the augmentation filtration and has invertible linear part $T_i \mapsto -T_i$, so its inverse may be constructed recursively in the total degree of the formal variables.

Recall that the classical Magnus embedding of the free group $\H$ is the injective group homomorphism
\begin{eqn}
	\mu : \H \inj 1 + \frak{m}
\qtext{given by}
	\delta_i \mapstoo 1 + T_i
\fullstop
\end{eqn}
See~\cite{Magnus1935}.
By construction, the composition of $\mu$ with the restriction of $\Phi$ to $1 + \frak{m}$ agrees with $\tilde{P}$ on every generator $\delta_i$ of $\H$.
Thus,
\begin{eqn}
	\tilde{P}|_\H = \Phi \circ \mu
\fullstop
\end{eqn}
In particular, $\tilde{P}|_\H$ is injective, as claimed.

Since $\lambda \in \H$ is nontrivial, it follows that $\tilde{P}(\lambda) \neq 1$ and hence $P(\lambda) \neq 1$.
On the other hand, the antihomomorphism property of the transport series gives
\begin{eqn}
	P(\lambda)
	=
	P(\gamma_2^{-1} \circ \gamma_1)
	=
	P(\gamma_1) P(\gamma_2)^{-1}
\fullstop
\end{eqn}
Consequently, $P(\gamma_1) \neq P(\gamma_2)$.
Comparing the coefficients of these two formal power series, we conclude that there exists a nonempty word $i_1 \cdots i_k$ such that
\begin{eqn}
	\int_{\gamma_1} \omega_{i_1} \cdots \omega_{i_k}
	\neq
	\int_{\gamma_2} \omega_{i_1} \cdots \omega_{i_k}
\fullstop
\end{eqn}
By \autoref{261123.124111.515}, the corresponding iterated integral defines a global holomorphic function on $\Pi_1 (\M / \N)$ separating the two arrows $[\gamma_1]$ and $[\gamma_2]$.

This completes the proof of holomorphic separability of both fibrewise groupoids, and hence both of their arrow manifolds are Hausdorff.
\end{proof}

\begin{remark}
In fact, the proof of \autoref{261110.122004.935} identifies explicit collections of global holomorphic functions which separate the points of the two fibrewise groupoids.
For the first homology groupoid, it suffices to consider the pullbacks of global holomorphic functions on $\M$ along the source and target maps together with the relative central charges $Z_\omega$ of all global relative holomorphic one-forms $\omega$ on $\M$.
For the fundamental groupoid, one must in general supplement the pullbacks of global holomorphic functions on $\M$ with iterated integrals of global relative holomorphic one-forms of arbitrary length.

Thus, ordinary integrals of relative holomorphic one-forms suffice to recover the homology class of a chain between two prescribed endpoints, whereas iterated integrals suffice to recover the homotopy class of a path between them.
\end{remark}

\begin{remark}
\label{261110.142348.965}
The proof of \autoref{261110.122004.935} uses only the Stein property of $\M$ and the fact that $f$ has one-dimensional fibres.
For related results on families of universal covers of leaves of holomorphic foliations on Stein manifolds, see~\cite[Theorem~1.1 and its proof]{Ilyashenko1998}.
\end{remark}

Finally, we emphasise that the Stein hypothesis in \autoref{261110.122004.935} does not eliminate all the differences between the absolute and fibrewise groupoids.
Indeed, as demonstrated by \autoref{261124.202128.128}, even when the total space $\M$ is Stein, the groupoid anchor maps need not be covering maps onto their images, their images need not be closed, and the source-connected subgroupoid of the fibrewise first homology groupoid need not be closed.

\clearpage
\bibliographystyle{src/declare-bibliography}
\bibliography{src/bibliography}

\end{document}